\documentclass[11pt,a4paper]{amsart}
\usepackage[margin=27mm]{geometry}
\usepackage[T1]{fontenc}
\usepackage{lmodern}
\usepackage{tikz}
\usetikzlibrary{arrows.meta}
\definecolor{yyInk}{HTML}{152F46}
\definecolor{yyGrey}{HTML}{526A7F}
\definecolor{yySea}{HTML}{007872}
\definecolor{yyTeal}{HTML}{319C95}
\definecolor{yyRed}{HTML}{A33324}
\definecolor{yyBlue}{HTML}{19568B}
\definecolor{yyCoral}{HTML}{F28A6D}
\definecolor{yySky}{HTML}{79B1EA}
\definecolor{yyViolet}{HTML}{733B9F}
\definecolor{yyLilac}{HTML}{B494D9}
\definecolor{yyStrip}{HTML}{E0F4EF}
\usepackage{amsmath,amssymb,mathtools,graphicx}
\usepackage[expansion=false]{microtype}
\ifdefined\pdfgentounicode
  \input{glyphtounicode}
  \IfFileExists{glyphtounicode-cmex.tex}{\input{glyphtounicode-cmex}}{}
\fi
\usepackage[hidelinks]{hyperref}
\hypersetup{pdftitle={Sadovskii dipoles and arbitrarily fast vorticity gradient growth},
  pdfauthor={Manuel del Pino, Monica Musso, Juncheng Wei},
  bookmarksnumbered=true,bookmarksdepth=2}
\allowdisplaybreaks[2]
\newtheorem{theorem}{Theorem}[section]
\newtheorem{proposition}[theorem]{Proposition}
\newtheorem{lemma}[theorem]{Lemma}
\newtheorem{corollary}[theorem]{Corollary}
\theoremstyle{remark}

\numberwithin{equation}{section}
\newcommand{\Hp}{\mathbb R^2_+}
\newcommand{\R}{\mathbb R}
\newcommand{\dd}{\,\mathrm d}
\newcommand{\eps}{\varepsilon}
\newcommand{\calD}{\mathcal D}
\newcommand{\calB}{\mathcal B}
\newcommand{\one}{\mathbf 1}
\newcommand{\norm}[1]{\|#1\|}
\newcommand{\pa}{\partial}
\newcommand{\phiin}{\phi_{\mathrm{in}}}
\newcommand{\phiout}{\phi_{\mathrm{out}}}
\newcommand{\hin}{h_{\mathrm{in}}}
\newcommand{\hout}{h_{\mathrm{out}}}
\newcommand{\chiin}{\chi_{\mathrm{in}}}
\newcommand{\Cin}{\mathcal C_{\mathrm{in}}}
\newcommand{\Rout}{R_{\mathrm{out}}}
\newcommand{\wev}{w_{\mathrm{ev}}}
\newcommand{\calP}{\mathcal P}
\newcommand{\supp}{\operatorname{supp}}

\title[Sadovskii dipoles and vorticity gradient growth]
{Sadovskii dipoles and arbitrarily fast vorticity gradient growth}
\author[M. del Pino]{Manuel del Pino}
\address{Department of Mathematical Sciences, University of Bath, Bath BA2 7AY, United Kingdom}
\email{mdp59@bath.ac.uk}
\author[M. Musso]{Monica Musso}
\address{Department of Mathematical Sciences, University of Bath, Bath BA2 7AY, United Kingdom}
\email{mm2683@bath.ac.uk}
\author[J. Wei]{Juncheng Wei}
\address{Department of Mathematics, The Chinese University of Hong Kong, Shatin, Hong Kong}
\email{wei@math.cuhk.edu.hk}

\begin{document}
\begin{abstract}
Let $F$ be any increasing function on $[0,\infty)$. We find a
smooth solution of the incompressible Euler equations in $\R^2$
with vorticity bounded by one such that, for all sufficiently large $t$,
\[
                     \norm{\nabla_x\omega(t)}_\infty\ge F(t).
\]
We may take for instance $F(t)=\exp(\exp(\exp t))$. In this
example $\int_{\R^2}|\omega(t,x)|\dd x=+\infty$ and the
Biot--Savart integral is absolutely convergent at every point.
For $\omega(t)\in L^1(\R^2)\cap L^\infty(\R^2)$ and bounded
initial gradient one has the classical double exponential
upper bound. In this class we obtain a solution of finite
energy with growth faster than $\exp(t^\alpha)$ for every
$\alpha<1$. In both examples we perturb infinitely many smooth
traveling vortex pairs close to the Sadovskii patch. For just
one pair, with initial vorticity of compact support, we use
the nondegeneracy of the patch and an inner--outer gluing
argument to describe the motion of the head and the thinning
of the wake. We prove in this case that
$\norm{\nabla_x\omega(t)}_\infty/t\to+\infty$.
\end{abstract}
\maketitle

\section{Introduction}\label{sec:intro}

How fast can the gradient of a bounded vorticity grow in a
two-dimensional ideal flow? We consider this question in the
whole plane. Let $u=(u_1,u_2)$ be the velocity field of the
fluid and let $\omega=\pa_{x_1}u_2-\pa_{x_2}u_1$ be its vorticity.
Writing $K(x)=(-x_2,x_1)/(2\pi |x|^2)$ we consider the Euler
equations in the form
\begin{equation}\label{euler}
 \pa_t\omega+u\cdot\nabla\omega=0,\qquad
 u(t,x)=\int_{\R^2}K(x-y)\omega(t,y)\dd y,
 \qquad x\in\R^2,\quad t>0 .
\end{equation}
We shall always require absolute convergence of the integral in \eqref{euler}.

Let $\omega_0(x)=\omega(0,x)$ be the initial vorticity and let $\norm{\cdot}_p$ stand for the
norm in $L^p(\R^2)$. Since $\omega$ is transported by an area-preserving
flow, $\norm{\omega(t)}_p=\norm{\omega_0}_p$ for $1\le p\le\infty$. Suppose that
$\omega_0\in L^1(\R^2)\cap L^\infty(\R^2)$ and $\nabla\omega_0$ is bounded.
We recall the well-known estimate
\begin{equation}\label{classical}
 \log\bigl(e+\norm{\nabla_x\omega(t)}_\infty\bigr)\le C_0 e^{C_1t},
\end{equation}
for certain positive constants $C_0,C_1$ depending on the initial data, see
for instance \cite{MB,CZ}. It is useful for our purposes to see where the
assumption $\omega_0\in L^1(\R^2)$ is used. In fact, for any $0<\delta<1$ we
have, with $C$ an absolute constant,
\[
 |\nabla u(t,x)|\le C\left(\delta\norm{\nabla_x\omega(t)}_\infty+
 (1+|\log\delta|)\norm{\omega_0}_\infty+
 \int_{|x-y|>1}\frac{|\omega(t,y)|}{|x-y|^2}\dd y\right).
\]
Indeed in the ball of radius $\delta$ we subtract $\omega(t,x)$ from
$\omega(t,y)$ in the singular integral. Taking
$\delta=(e+\norm{\nabla_x\omega(t)}_\infty)^{-1}$ and bounding the last integral
by $\norm{\omega_0}_1$ we get at most logarithmic growth of $\norm{\nabla
u(t)}_\infty$ in $\norm{\nabla_x\omega(t)}_\infty$. Estimate
\eqref{classical} follows at once by differentiating the
transport equation along trajectories.

A question which arises naturally is whether one can actually have double
exponential growth. In the disk this was established by Kiselev and
\v{S}ver\'ak \cite{KS} and in the half-plane by Zlato\v{s} \cite{ZHalf}. We
refer to \cite{Denisov09,Denisov15,ZTorus} for results on the torus. In a
recent paper Chen and Zhang \cite[Theorem~1.2]{CZ} have found a solution of
\eqref{euler} with $\norm{\omega_0}_\infty\le1$ and
\[
 \norm{\nabla_x\omega(t)}_\infty\ge \exp(c\,e^{t/\pi})
 \quad\hbox{for all large } t .
\]
In their example $\int_{\R^2}|\omega_0|=+\infty$. Observe that even though
the last integral in the above estimate for $|\nabla u(t,x)|$ is finite at
each $x$ in view of \eqref{euler}, we have no uniform bound on it as
$|x|\to\infty$.

\subsection{Solutions with prescribed growth}

Our first result is that in this latter situation we can prescribe an
arbitrarily large lower bound for the growth. We denote by $p$ the pressure
and by $D^j$ the derivatives of order $j$ in the space variables.

\begin{theorem}\label{prescribed}
Let $F\colon[0,\infty)\to[1,\infty)$ be finite and nondecreasing.
There is a smooth solution $(u,\omega,p)$ of the Euler equations
on $[0,\infty)\times\R^2$, with vorticity odd in $x_2$ and
nonnegative for $x_2>0$ at every $t\ge0$, such that
\begin{equation}\label{anyrate}
 \norm{\nabla_x\omega(t)}_\infty\ge F(t)
 \qquad\text{for all sufficiently large }t .
\end{equation}
For every $t\ge0$,
\begin{equation}\label{massenergy}
 \norm{\omega(t)}_\infty\le1,\qquad
 \int_{\R^2}|\omega(t,x)|\dd x
 =\int_{\R^2}|u(t,x)|^2\dd x=\infty .
\end{equation}
The integral in \eqref{euler} converges absolutely at every
$(t,x)$. For each $S>0$ and each integer $j\ge1$,
\begin{equation}\label{regularity}
 \sup_{0\le t\le S}\norm{D^j\omega(t)}_\infty<\infty,\qquad
 |u(t,x)|\le C_S\log(2+|x|)\quad(0\le t\le S).
\end{equation}
Given any nondecreasing $H\colon[0,\infty)\to[1,\infty)$ with
$H(r)\to\infty$ as $r\to\infty$, the solution can be chosen so that
for every $S>0$ we also have $|u(t,x)|\le C_{S,H}H(|x|)$ on $0\le t\le S$.
\end{theorem}

For instance, we may take
\[
                F(t)=\exp(\exp(\exp t)).
\]
We can also take, for $t\ge1$, the exponential iterated $[t]$ times
at $t$, where $[t]$ is the integer part of $t$, and $F(t)=1$ for
$t<1$. We get in this way one solution with growth faster than
any fixed iteration of the exponential. In fact to prescribe a
lower bound we need only assume that $F$ is bounded on bounded
intervals, since we may replace $F(t)$ by $\sup_{0\le s\le t}F(s)$.

We follow the idea in \cite{CZ} of choosing the initial vorticity of
the form
\[
           \omega_0(x)=\sum_{j=1}^\infty \omega_{0j}(x-d_je_1),
           \qquad e_1=(1,0),
\]
where each $\omega_{0j}$ has compact support. There are two
choices to be made here. The first is that of a vorticity
$\omega_{0j}$ which, taken by itself, will give
\eqref{anyrate} in a given interval $[T_{j-1},T_j]$.
Once this is done, the choice of the distances between supports
which allows us to keep the estimate for the actual solution
can be made by adapting the argument of \cite{CZ}.

\begin{figure}[tbp]
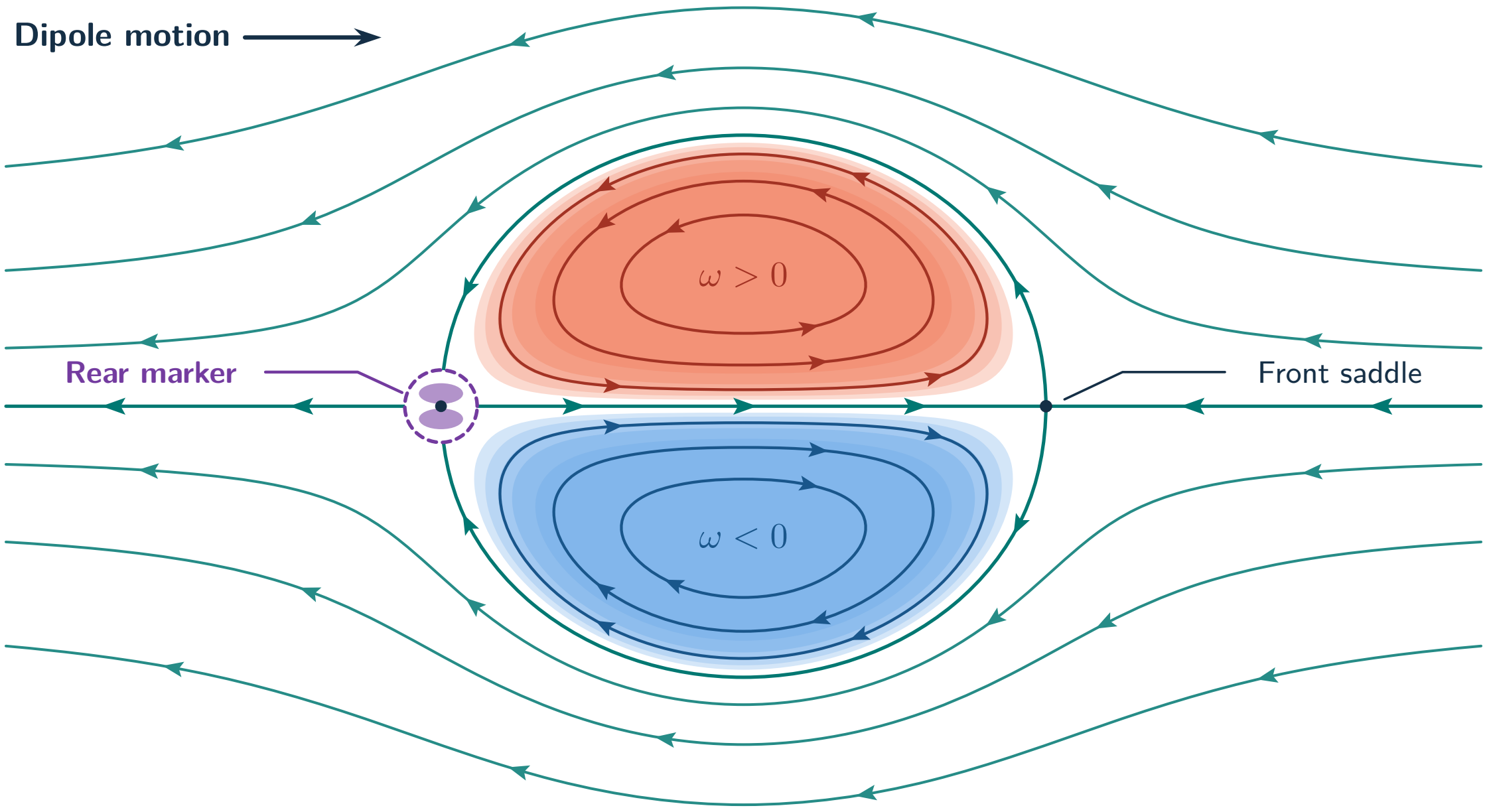

 \centering
 \resizebox{.96\linewidth}{!}{%
%
 }
 \caption{Computed streamlines in the frame of a smooth dipole
 traveling to the right. On the axis the fluid moves to the right
 between the two stagnation points and to the left outside them.
 The dashed circle shows where we place the marker at the rear.}
 \label{fig:flow}
\end{figure}

In the example of double exponential growth of \cite{CZ} one
perturbs a regularization of the periodic solution of Bahouri
and Chemin \cite{BC}. We shall perturb a translating pair of
vortices. To see the reason for this choice let us look at the
flow near the rear stagnation point in a frame traveling with the
pair (Figure~\ref{fig:flow}). With this point as origin the linearized equations of
motion are, for some $\lambda>0$,
\[
           \dot X=\lambda X,\qquad \dot Y=-\lambda Y .
\]
Let $m_0$ be a smooth function of small support about the origin
with $(m_0)_Y(0,0)=1$. Transport of $m_0$ by the above velocity
gives
\[
  m(t,X,Y)=m_0(e^{-\lambda t}X,e^{\lambda t}Y),\qquad
  m_Y(t,0,0)=e^{\lambda t}.
\]
We take a pair with zero vorticity near the rear point and add a
small multiple of $m_0$ to its initial vorticity. We call this
perturbation the marker.

The marker itself induces a velocity field. We must therefore estimate
how much it changes the motion of the pair and the growth of the
vertical derivative.

The interesting fact is that we can make $\lambda$ as large as we wish by taking our pair
sufficiently close to the Sadovskii patch. The price we pay for
this is a large initial vorticity gradient, even though the
vorticity is bounded by one. We can, however, dilate each dipole by a factor
$r$, as large as we please. This divides the initial gradient by $r$ and
leaves $\lambda$ unchanged.

\subsection{Solutions of finite energy}

The dilation we have just used multiplies the integral of
$|\omega_0|$ by $r^2$. If we want this integral to be finite we
proceed quite differently. We take one smooth pair and use copies
of it with radii and amplitudes approaching zero. We have then to
allow for the fact that multiplying the vorticity by a small number
$a$ changes $e^{\lambda t}$ into $e^{a\lambda t}$.

For $t>1$ let $\log_*t$ be the least integer $k$ for which the
logarithm iterated $k$ times at $t$ is at most one. For a solution
of finite energy with smooth integrable initial vorticity, Chen
and Zhang \cite[Theorem~1.1]{CZ} obtained
\[
 \lim_{t\to\infty}
 \frac{\log_*t}{t}\log\norm{\nabla_x\omega(t)}_\infty=+\infty .
\]
They can also make $\log\norm{\nabla_x\omega(t)}_\infty$ grow faster
than a prescribed sublinear function along a sequence of times,
choosing the initial data depending on that function.

Let us describe the estimate we get for all large $t$. We set
\begin{equation}\label{logscale}
        L(t)=2+\log_*t,\qquad
        B(s)=s^{1/\log\log s}\quad\hbox{for $s$ large}.
\end{equation}

\begin{theorem}\label{finiteenergy}
There exists a smooth solution of \eqref{euler} of finite
kinetic energy with
\[
      \omega_0\in L^1(\R^2)\cap H^m(\R^2),\qquad
      u(0,\cdot)\in H^m(\R^2)\qquad\hbox{for all }m\ge0 ,
\]
such that for some $c>0$ and all sufficiently large $t$
\begin{equation}\label{finiterate}
       \log\norm{\nabla_x\omega(t)}_\infty
                     \ge c\,\frac{t}{L(t)}\,B(L(t)).
\end{equation}
The initial vorticity is odd in $x_2$ and has noncompact
support. It consists of separated, scaled copies of
perturbations of a fixed smooth Sadovskii dipole.
\end{theorem}

Notice that the right hand side of \eqref{finiterate}, while
$o(t)$, grows faster than $t^\alpha$ for any $0<\alpha<1$. To compare with
\cite{CZ}, the particular choice of parameters in formulas (4.16), (4.22) of
that paper yields the factor $\exp(\sqrt{\log L(t)})$ in front of $t/L(t)$.
The larger factor $B(L(t))$ in \eqref{finiterate} is due to the
choice of the amplitudes and radii in Section~\ref{sec:finite-assembly} below,
which could also be made for the regularized Lamb dipoles of \cite{CZ}.

\subsection{A single dipole}

Let us now take just one of the pairs used in the proof of
Theorem~\ref{finiteenergy}. We begin by describing the traveling
wave which we perturb.

We write $Z=(X,Y)$ for the coordinates in the moving frame,
$Y=x_2$, and $\Hp$ for the half-plane $Y>0$. We identify a
vorticity $g$ on $\Hp$ with its odd extension in $Y$. If $Gg$
is its stream function with zero Dirichlet data on $Y=0$, the
corresponding velocity $u[g]$ in $\Hp$ is given by
\[
       u[g]=\nabla^\perp Gg,\qquad
       \nabla^\perp=(\pa_Y,-\pa_X),\qquad -\Delta Gg=g .
\]
The Sadovskii pair consists of two patches of vorticities $1$ and
$-1$ with a segment of the $X$-axis as common boundary. We fix
one of the exact normalized profiles given by Theorem~1 of
\cite{DMW} in the class defined by (1.6) of that paper.
The existence of a profile in this class and the exclusion of a second
nonpositive even direction in the linearized problem rely in part on
rigorous interval estimates in \cite{DMW}. The common
segment is $[-1,1]$ and we denote by $S$ the characteristic
function of the upper patch $\calP$. If $W_S$ is the speed
of the pair in the direction $e_1$, $S$ satisfies in $\Hp$
\[
      S=\mathbf 1_{\{GS-W_SY>0\}} .
\]
See \cite{Sadovskii,ST} for the original description and numerical
work, \cite{HT,CJS,ACJSW,HTvar} for existence and properties of
traveling vortex pairs and \cite{DMW} for nondegeneracy of this patch.

We replace the step function on the right by a smooth approximation
of it shifted to the right by a small number $\eta>0$. Let
\begin{equation}\label{profile}
 F_\eta(s)=
 \begin{cases}
  e^{-\eta^2/s^2},&s>0,\\
  0,&s\le0 .
 \end{cases}
\end{equation}
In Proposition~\ref{regularization} we construct a smooth
vorticity $Q_\eta$ of compact support translating with speed
$W_\eta$ such that
\[
       Q_\eta=F_\eta(\Psi_\eta-\eta),\qquad
       \Psi_\eta=GQ_\eta-W_\eta Y .
\]
As $\eta\to0$, $Q_\eta\to S$ in $L^1(\Hp)$ and $W_\eta\to W_S$. The
subtraction of $\eta$ in the argument of $F_\eta$ leaves a small region free
of vorticity around the rear stagnation point, which we denote by
$z_{r,\eta}$. We have $z_{r,\eta}\to(-1,0)$ as $\eta\to 0$.

In order to describe the pair near this point we set
$R_\eta=\left(\eta/\log(e/\eta)\right)^{1/2}$. In
Proposition~\ref{rearscale} and Corollary~\ref{rescaledcore}
we prove that, locally uniformly for $(\xi,\zeta)\in\overline{\Hp}$,
\[
 Q_\eta(z_{r,\eta}+R_\eta(\xi,\zeta))\ \longrightarrow\
 F_1\left(\frac{\xi\zeta}{2\pi}-1\right),\qquad
 \frac{\operatorname{dist}(z_{r,\eta},\supp Q_\eta)}{R_\eta}
       \ \longrightarrow\ 2\sqrt\pi .
\]
The number $2\sqrt\pi$ is just the distance of the origin to
the hyperbola $\xi\zeta=2\pi$. At the front we have the same
description by symmetry. For the strain we get
\[
 \lambda_{r,\eta}=\pa_X u_1[Q_\eta](z_{r,\eta})
       =\frac1{2\pi}\left(\log \frac1\eta
                            +\log\log \frac e\eta\right)+O(1).
\]

Hereafter we fix $\eta$ small, and choose a smooth function $M$,
odd in $Y$, with support in small neighborhoods of the two stagnation
points contained in $\{|\Psi_\eta|<\eta/4\}$. We take
\[
            \int_{\Hp}M=0,\qquad M_Y(z_{r,\eta})=1,
\]
see Lemma~\ref{saddle} for the choice of $M$. Our initial
vorticity will be
\begin{equation}\label{data}
          \omega_0=Q_\eta+\eps M,\qquad 0<\eps\ll1.
\end{equation}
We find in Proposition~\ref{amplification} a particle
$q_\eps(t)$ on the horizontal axis for which
\[
 \log \frac{\pa_Y\omega(t,q_\eps(t))}{\eps}
 =\lambda_{r,\eta}t+O_\eta(\eps(1+t+t^2)),\qquad
             0\le t\le c_\eta\eps^{-1/2}.
\]
Notice in particular that to reach a large time $T$ with a bounded
error in the exponent we may take $\eps=c_\eta^2/T^2$. The size of
the perturbation in the corresponding result for the Lamb dipole
\cite[Proposition~4.1]{CZ} is of order $(1+T)^{-6}$.

Suppose now that we leave $\eps$ fixed and let $t\to\infty$. We can follow an
entire arc on which the initial vorticity has a fixed positive value. One
point of the arc stays near the dipole while another is left behind. We call
the part traveling with the dipole the head and the part left behind the wake.
After translation the core vorticity in the head stays within
$O_\eta(\sqrt\eps)$ of $Q_\eta$ in $L^1\cap L^2$. Far behind the head the arc
crosses a strip of width comparable to $t$ in which the mean vertical
thickness of a fixed superlevel set of the vorticity is $o(1/t)$. By
estimating the amount of vorticity which leaves the head in successive
intervals of time we obtain the following result.

\begin{theorem}\label{singlepair}
For each sufficiently small $\eta>0$ and all sufficiently
small $\eps>0$ depending on $\eta$, the solution with
initial datum \eqref{data} has finite kinetic energy and
smooth compactly supported vorticity at each finite time.
For $1<p\le\infty$ and integers $k\ge1$, set
\[
 B_{p,k}=\inf_{2^k\le t\le2^{k+1}}
           \frac{\norm{\pa_Y\omega(t)}_{L^p(\R^2)}}{t}.
\]
Then, for some $k_0$,
\begin{equation}\label{dyadic}
 \lim_{t\to\infty}\frac{\norm{\pa_Y\omega(t)}_{L^p(\R^2)}}{t}
   =\infty,\qquad
 \sum_{k\ge k_0}B_{p,k}^{-1/(1-1/p)}<\infty .
\end{equation}
For $p=1$ we have $\norm{\pa_Y\omega(t)}_1\ge ct$ for
all large $t$. Given $A>0$, the set of integers $k$
for which
\[
 \norm{\pa_Y\omega(t)}_\infty\ge At\log t
 \quad\text{for every }t\in[2^k,2^{k+1}]
\]
has natural density one. Moreover,
\begin{equation}\label{limsup}
 \limsup_{k\to\infty}\ \inf_{2^k\le t\le2^{k+1}}
 \frac{\norm{\pa_Y\omega(t)}_\infty}{t\log t\,\log\log t}
 =\infty .
\end{equation}
\end{theorem}

Abe and Choi \cite{AC} established the orbital stability of the Lamb dipole.
Using this fact Choi and Jeong \cite{CJ} obtained linear growth of the
gradient for compactly supported vorticities. More recently Jeong, Yao and
Zhou \cite[Theorem~1.5]{JYZ} have constructed perturbations of the Lamb dipole
such that
\[
 \int_1^\infty\frac{\dd t}{\norm{\nabla_x\omega(t)}_\infty}<+\infty,
 \qquad
 \limsup_{t\to\infty}\frac{\norm{\nabla_x\omega(t)}_\infty}{t\log t}=+\infty .
\]
To see the relation with Theorem~\ref{singlepair} observe that
\[
 \int_{2^k}^{2^{k+1}}\frac{\dd t}{\norm{\nabla_x\omega(t)}_\infty}
 \le \frac1{B_{\infty,k}}\int_{2^k}^{2^{k+1}}\frac{\dd t}{t}
 =\frac{\log 2}{B_{\infty,k}} .
\]
The point of \eqref{dyadic} is that the series obtained
by adding the larger quantities on the right still converges.
Thus even at the time in each interval when
$\norm{\pa_Y\omega(t)}_\infty/t$ is smallest, this quotient goes
to infinity. On a sequence of entire intervals we can divide
it further by $\log t\log\log t$, as in \eqref{limsup}.

It would be interesting to know whether for a fixed $\eps$ the
exponential growth near the rear point continues indefinitely.
In Appendix~\ref{sec:criterion} we give a sufficient condition
involving only the vorticity which stays close to this point.

\section{Sketch of proof}\label{sec:sketch}

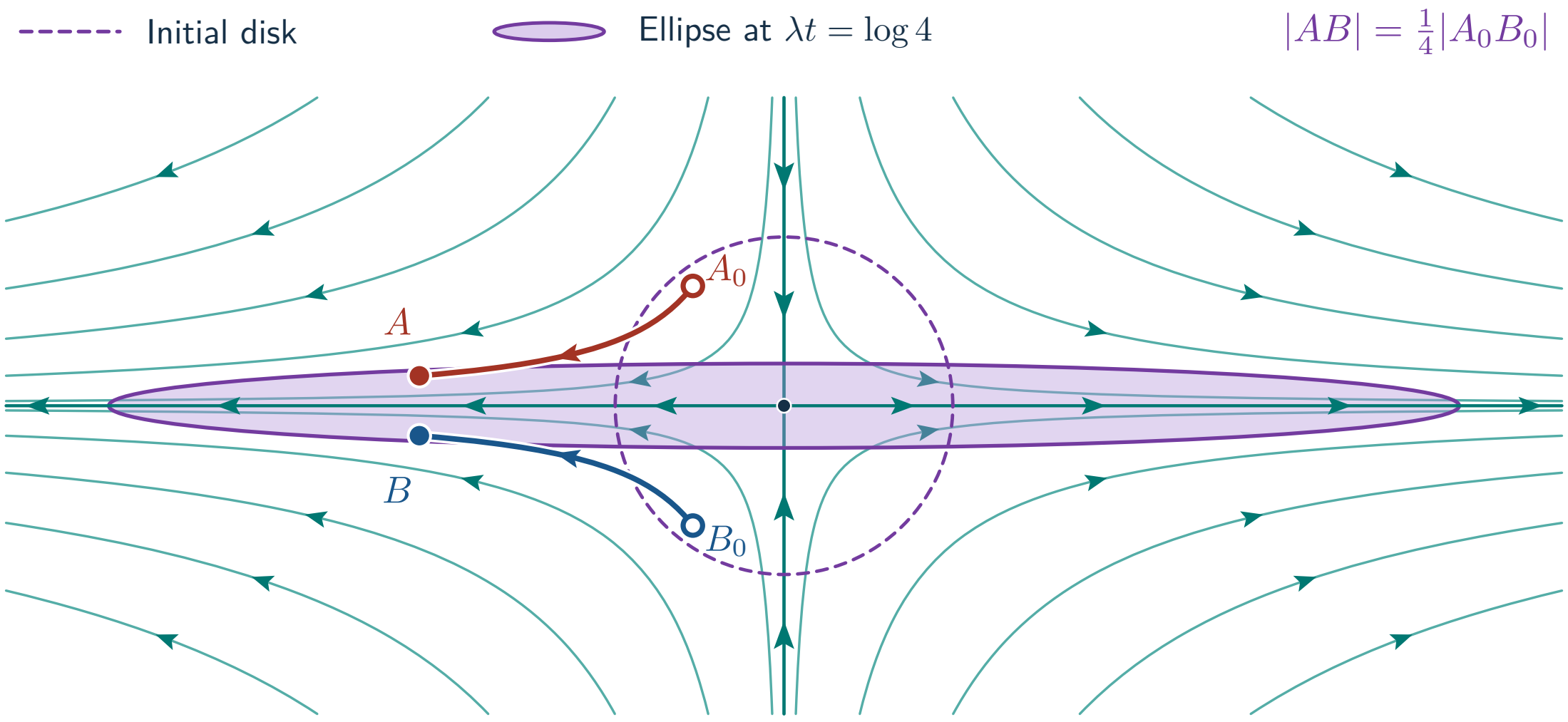
\begin{figure}[tbp]
 \centering
 \resizebox{.96\linewidth}{!}{%
\begin{tikzpicture}[x=1bp,y=1bp,line join=round,line cap=round,
  every node/.style={inner sep=0pt,text=yyInk,font=\sffamily\fontsize{9.5}{11}\selectfont}]
\path[use as bounding box] (0,0) rectangle (440,200);
\draw[yyTeal!83,line width=.66bp] (216.78,7)
    .. controls (216.35,18.16) and (215.82,29.33) .. (214.64,40.44)
    .. controls (214.05,45.99) and (213.31,51.54) .. (212.04,56.98)
    .. controls (210.77,62.42) and (208.95,67.86) .. (205.53,72.28)
    .. controls (202.11,76.7) and (197.06,79.61) .. (191.78,81.4)
    .. controls (186.49,83.2) and (180.95,84.17) .. (175.42,84.92)
    .. controls (164.35,86.43) and (153.18,87.03) .. (142.02,87.53)
    .. controls (119.7,88.52) and (97.36,88.84) .. (75.02,89.13)
    .. controls (52.68,89.42) and (30.34,89.59) .. (8,89.72);
\fill[yySea] (177.67,84.65) -- (183.08,81.35) -- (182.32,83.82) -- (183.88,85.88) -- cycle;
\draw[yyTeal!83,line width=.66bp] (199.34,7)
    .. controls (197.11,16.08) and (194.23,25.07) .. (189.9,33.36)
    .. controls (185.57,41.65) and (179.58,49.12) .. (172.12,54.76)
    .. controls (164.66,60.41) and (155.99,64.3) .. (147.1,67.2)
    .. controls (138.21,70.1) and (129.04,72.09) .. (119.82,73.68)
    .. controls (101.38,76.87) and (82.71,78.54) .. (64.05,79.87)
    .. controls (45.39,81.21) and (26.7,82.09) .. (8,82.82);
\fill[yySea] (131.94,71.32) -- (137.14,67.7) -- (136.53,70.22) -- (138.22,72.18) -- cycle;
\draw[yyTeal!83,line width=.66bp] (173.9,7)
    .. controls (170.17,13.8) and (165.71,20.22) .. (160.48,25.95)
    .. controls (155.24,31.67) and (149.23,36.67) .. (142.72,40.89)
    .. controls (129.7,49.34) and (114.92,54.72) .. (99.93,58.75)
    .. controls (84.95,62.77) and (69.63,65.47) .. (54.27,67.64)
    .. controls (38.9,69.8) and (23.46,71.4) .. (8,72.73);
\fill[yySea] (89.44,61.36) -- (94.65,57.75) -- (94.03,60.26) -- (95.71,62.23) -- cycle;
\draw[yyTeal!83,line width=.66bp] (139.39,7)
    .. controls (131.09,15.65) and (121.42,22.94) .. (111,28.88)
    .. controls (100.58,34.82) and (89.46,39.46) .. (78.1,43.28)
    .. controls (55.37,50.93) and (31.71,55.49) .. (8,59.06);
\fill[yySea] (74.91,44.35) -- (79.77,40.29) -- (79.38,42.85) -- (81.24,44.65) -- cycle;
\draw[yyTeal!83,line width=.66bp] (92.79,7)
    .. controls (80.04,15.42) and (66.16,22.04) .. (51.87,27.44)
    .. controls (37.58,32.84) and (22.86,37.06) .. (8,40.6);
\fill[yySea] (48.73,28.63) -- (53.43,24.39) -- (53.14,26.96) -- (55.06,28.7) -- cycle;
\draw[yyTeal!83,line width=.66bp] (216.78,175)
    .. controls (216.35,163.84) and (215.82,152.67) .. (214.64,141.56)
    .. controls (214.05,136.01) and (213.31,130.46) .. (212.04,125.02)
    .. controls (210.77,119.58) and (208.95,114.14) .. (205.53,109.72)
    .. controls (202.11,105.3) and (197.06,102.39) .. (191.78,100.6)
    .. controls (186.49,98.8) and (180.95,97.83) .. (175.42,97.08)
    .. controls (164.35,95.57) and (153.18,94.97) .. (142.02,94.47)
    .. controls (119.7,93.48) and (97.36,93.16) .. (75.02,92.87)
    .. controls (52.68,92.58) and (30.34,92.41) .. (8,92.28);
\fill[yySea] (177.67,97.35) -- (183.88,96.12) -- (182.32,98.18) -- (183.08,100.65) -- cycle;
\draw[yyTeal!83,line width=.66bp] (199.34,175)
    .. controls (197.11,165.92) and (194.23,156.93) .. (189.9,148.64)
    .. controls (185.57,140.35) and (179.58,132.88) .. (172.12,127.24)
    .. controls (164.66,121.59) and (155.99,117.7) .. (147.1,114.8)
    .. controls (138.21,111.9) and (129.04,109.91) .. (119.82,108.32)
    .. controls (101.38,105.13) and (82.71,103.46) .. (64.05,102.13)
    .. controls (45.39,100.79) and (26.7,99.91) .. (8,99.18);
\fill[yySea] (131.94,110.68) -- (138.22,109.82) -- (136.53,111.78) -- (137.14,114.3) -- cycle;
\draw[yyTeal!83,line width=.66bp] (173.9,175)
    .. controls (170.17,168.2) and (165.71,161.78) .. (160.48,156.05)
    .. controls (155.24,150.33) and (149.23,145.33) .. (142.72,141.11)
    .. controls (129.7,132.66) and (114.92,127.28) .. (99.93,123.25)
    .. controls (84.95,119.23) and (69.63,116.53) .. (54.27,114.36)
    .. controls (38.9,112.2) and (23.46,110.6) .. (8,109.27);
\fill[yySea] (89.44,120.64) -- (95.71,119.77) -- (94.03,121.74) -- (94.65,124.25) -- cycle;
\draw[yyTeal!83,line width=.66bp] (139.39,175)
    .. controls (131.09,166.35) and (121.42,159.06) .. (111,153.12)
    .. controls (100.58,147.18) and (89.46,142.54) .. (78.1,138.72)
    .. controls (55.37,131.07) and (31.71,126.51) .. (8,122.94);
\fill[yySea] (74.91,137.65) -- (81.24,137.35) -- (79.38,139.15) -- (79.77,141.71) -- cycle;
\draw[yyTeal!83,line width=.66bp] (92.79,175)
    .. controls (80.04,166.58) and (66.16,159.96) .. (51.87,154.56)
    .. controls (37.58,149.16) and (22.86,144.94) .. (8,141.4);
\fill[yySea] (48.73,153.37) -- (55.06,153.3) -- (53.14,155.04) -- (53.43,157.61) -- cycle;
\draw[yyTeal!83,line width=.66bp] (223.22,7)
    .. controls (223.65,18.16) and (224.18,29.33) .. (225.36,40.44)
    .. controls (225.95,45.99) and (226.69,51.54) .. (227.96,56.98)
    .. controls (229.23,62.42) and (231.05,67.86) .. (234.47,72.28)
    .. controls (237.89,76.7) and (242.94,79.61) .. (248.22,81.4)
    .. controls (253.51,83.2) and (259.05,84.17) .. (264.58,84.92)
    .. controls (275.65,86.43) and (286.82,87.03) .. (297.98,87.53)
    .. controls (320.3,88.52) and (342.64,88.84) .. (364.98,89.13)
    .. controls (387.32,89.42) and (409.66,89.59) .. (432,89.72);
\fill[yySea] (262.33,84.65) -- (256.12,85.88) -- (257.68,83.82) -- (256.92,81.35) -- cycle;
\draw[yyTeal!83,line width=.66bp] (240.66,7)
    .. controls (242.89,16.08) and (245.77,25.07) .. (250.1,33.36)
    .. controls (254.43,41.65) and (260.42,49.12) .. (267.88,54.76)
    .. controls (275.34,60.41) and (284.01,64.3) .. (292.9,67.2)
    .. controls (301.79,70.1) and (310.96,72.09) .. (320.18,73.68)
    .. controls (338.62,76.87) and (357.29,78.54) .. (375.95,79.87)
    .. controls (394.61,81.21) and (413.3,82.09) .. (432,82.82);
\fill[yySea] (308.06,71.32) -- (301.78,72.18) -- (303.47,70.22) -- (302.86,67.7) -- cycle;
\draw[yyTeal!83,line width=.66bp] (266.1,7)
    .. controls (269.83,13.8) and (274.29,20.22) .. (279.52,25.95)
    .. controls (284.76,31.67) and (290.77,36.67) .. (297.28,40.89)
    .. controls (310.3,49.34) and (325.08,54.72) .. (340.07,58.75)
    .. controls (355.05,62.77) and (370.37,65.47) .. (385.73,67.64)
    .. controls (401.1,69.8) and (416.54,71.4) .. (432,72.73);
\fill[yySea] (350.56,61.36) -- (344.29,62.23) -- (345.97,60.26) -- (345.35,57.75) -- cycle;
\draw[yyTeal!83,line width=.66bp] (300.61,7)
    .. controls (308.91,15.65) and (318.58,22.94) .. (329,28.88)
    .. controls (339.42,34.82) and (350.54,39.46) .. (361.9,43.28)
    .. controls (384.63,50.93) and (408.29,55.49) .. (432,59.06);
\fill[yySea] (365.09,44.35) -- (358.76,44.65) -- (360.62,42.85) -- (360.23,40.29) -- cycle;
\draw[yyTeal!83,line width=.66bp] (347.21,7)
    .. controls (359.96,15.42) and (373.84,22.04) .. (388.13,27.44)
    .. controls (402.42,32.84) and (417.14,37.06) .. (432,40.6);
\fill[yySea] (391.27,28.63) -- (384.94,28.7) -- (386.86,26.96) -- (386.57,24.39) -- cycle;
\draw[yyTeal!83,line width=.66bp] (223.22,175)
    .. controls (223.65,163.84) and (224.18,152.67) .. (225.36,141.56)
    .. controls (225.95,136.01) and (226.69,130.46) .. (227.96,125.02)
    .. controls (229.23,119.58) and (231.05,114.14) .. (234.47,109.72)
    .. controls (237.89,105.3) and (242.94,102.39) .. (248.22,100.6)
    .. controls (253.51,98.8) and (259.05,97.83) .. (264.58,97.08)
    .. controls (275.65,95.57) and (286.82,94.97) .. (297.98,94.47)
    .. controls (320.3,93.48) and (342.64,93.16) .. (364.98,92.87)
    .. controls (387.32,92.58) and (409.66,92.41) .. (432,92.28);
\fill[yySea] (262.33,97.35) -- (256.92,100.65) -- (257.68,98.18) -- (256.12,96.12) -- cycle;
\draw[yyTeal!83,line width=.66bp] (240.66,175)
    .. controls (242.89,165.92) and (245.77,156.93) .. (250.1,148.64)
    .. controls (254.43,140.35) and (260.42,132.88) .. (267.88,127.24)
    .. controls (275.34,121.59) and (284.01,117.7) .. (292.9,114.8)
    .. controls (301.79,111.9) and (310.96,109.91) .. (320.18,108.32)
    .. controls (338.62,105.13) and (357.29,103.46) .. (375.95,102.13)
    .. controls (394.61,100.79) and (413.3,99.91) .. (432,99.18);
\fill[yySea] (308.06,110.68) -- (302.86,114.3) -- (303.47,111.78) -- (301.78,109.82) -- cycle;
\draw[yyTeal!83,line width=.66bp] (266.1,175)
    .. controls (269.83,168.2) and (274.29,161.78) .. (279.52,156.05)
    .. controls (284.76,150.33) and (290.77,145.33) .. (297.28,141.11)
    .. controls (310.3,132.66) and (325.08,127.28) .. (340.07,123.25)
    .. controls (355.05,119.23) and (370.37,116.53) .. (385.73,114.36)
    .. controls (401.1,112.2) and (416.54,110.6) .. (432,109.27);
\fill[yySea] (350.56,120.64) -- (345.35,124.25) -- (345.97,121.74) -- (344.29,119.77) -- cycle;
\draw[yyTeal!83,line width=.66bp] (300.61,175)
    .. controls (308.91,166.35) and (318.58,159.06) .. (329,153.12)
    .. controls (339.42,147.18) and (350.54,142.54) .. (361.9,138.72)
    .. controls (384.63,131.07) and (408.29,126.51) .. (432,122.94);
\fill[yySea] (365.09,137.65) -- (360.23,141.71) -- (360.62,139.15) -- (358.76,137.35) -- cycle;
\draw[yyTeal!83,line width=.66bp] (347.21,175)
    .. controls (359.96,166.58) and (373.84,159.96) .. (388.13,154.56)
    .. controls (402.42,149.16) and (417.14,144.94) .. (432,141.4);
\fill[yySea] (391.27,153.37) -- (386.57,157.61) -- (386.86,155.04) -- (384.94,153.3) -- cycle;
\draw[yySea,line width=0.9bp] (220,7) -- (220,175);
\fill[yySea] (220,32.39) -- (217.2,24.69) -- (220,26.23) -- (222.8,24.69) -- cycle;
\fill[yySea] (220,67.39) -- (217.2,59.69) -- (220,61.23) -- (222.8,59.69) -- cycle;
\fill[yySea] (220,149.61) -- (222.8,157.31) -- (220,155.77) -- (217.2,157.31) -- cycle;
\fill[yySea] (220,114.61) -- (222.8,122.31) -- (220,120.77) -- (217.2,122.31) -- cycle;
\draw[yyViolet,line width=1.02bp,fill=yyLilac,fill opacity=.39] (220,91) ellipse[x radius=184bp,y radius=11.5bp];
\draw[yySea,line width=0.85bp] (8,91) -- (432,91);
\fill[yySea] (13.24,91) -- (19.84,88.55) -- (18.52,91) -- (19.84,93.45) -- cycle;
\fill[yySea] (65.24,91) -- (71.84,88.55) -- (70.52,91) -- (71.84,93.45) -- cycle;
\fill[yySea] (132.24,91) -- (138.84,88.55) -- (137.52,91) -- (138.84,93.45) -- cycle;
\fill[yySea] (184.24,91) -- (190.84,88.55) -- (189.52,91) -- (190.84,93.45) -- cycle;
\fill[yySea] (255.76,91) -- (249.16,93.45) -- (250.48,91) -- (249.16,88.55) -- cycle;
\fill[yySea] (307.76,91) -- (301.16,93.45) -- (302.48,91) -- (301.16,88.55) -- cycle;
\fill[yySea] (374.76,91) -- (368.16,93.45) -- (369.48,91) -- (368.16,88.55) -- cycle;
\fill[yySea] (426.76,91) -- (420.16,93.45) -- (421.48,91) -- (420.16,88.55) -- cycle;
\draw[yyViolet,line width=0.92bp,dash pattern=on 3bp off 2.25bp] (220,91) circle[radius=46bp];
\draw[draw=white,fill=yyInk,line width=.5bp] (220,91) circle[radius=1.9bp];
\draw[white,line width=2.92bp] (195.16,123.66)
    .. controls (191.09,118.31) and (185.64,114.09) .. (179.62,111.09)
    .. controls (173.61,108.1) and (167.12,106.15) .. (160.56,104.65)
    .. controls (154.01,103.15) and (147.36,102.09) .. (140.7,101.23)
    .. controls (134.03,100.37) and (127.34,99.72) .. (120.64,99.17);
\draw[yyRed,line width=1.5bp] (195.16,123.66)
    .. controls (191.09,118.31) and (185.64,114.09) .. (179.62,111.09)
    .. controls (173.61,108.1) and (167.12,106.15) .. (160.56,104.65)
    .. controls (154.01,103.15) and (147.36,102.09) .. (140.7,101.23)
    .. controls (134.03,100.37) and (127.34,99.72) .. (120.64,99.17);
\fill[yyRed] (157.69,103.97) -- (164.7,103) -- (162.83,105.18) -- (163.53,107.97) -- cycle;
\draw[yyRed,line width=1.4bp,fill=white] (195.16,123.66) circle[radius=2.65bp];
\draw[white,line width=0.8bp,fill=yyRed] (120.64,99.16) circle[radius=3.05bp];
\node[anchor=center,text=yyRed,font=\sffamily\fontsize{10}{11.6}\selectfont] at (204.36,127.86) {$A_0$};
\node[anchor=center,text=yyRed,font=\sffamily\fontsize{10.3}{11.9}\selectfont,fill=white,inner sep=.65bp] at (114.64,113.91) {$A$};
\draw[white,line width=2.92bp] (195.16,58.34)
    .. controls (191.09,63.69) and (185.64,67.91) .. (179.62,70.91)
    .. controls (173.61,73.9) and (167.12,75.85) .. (160.56,77.35)
    .. controls (154.01,78.85) and (147.36,79.91) .. (140.7,80.77)
    .. controls (134.03,81.63) and (127.34,82.28) .. (120.64,82.83);
\draw[yyBlue,line width=1.5bp] (195.16,58.34)
    .. controls (191.09,63.69) and (185.64,67.91) .. (179.62,70.91)
    .. controls (173.61,73.9) and (167.12,75.85) .. (160.56,77.35)
    .. controls (154.01,78.85) and (147.36,79.91) .. (140.7,80.77)
    .. controls (134.03,81.63) and (127.34,82.28) .. (120.64,82.83);
\fill[yyBlue] (157.69,78.03) -- (163.53,74.03) -- (162.83,76.82) -- (164.7,79) -- cycle;
\draw[yyBlue,line width=1.4bp,fill=white] (195.16,58.34) circle[radius=2.65bp];
\draw[white,line width=0.8bp,fill=yyBlue] (120.64,82.84) circle[radius=3.05bp];
\node[anchor=center,text=yyBlue,font=\sffamily\fontsize{10}{11.6}\selectfont] at (204.36,54.14) {$B_0$};
\node[anchor=center,text=yyBlue,font=\sffamily\fontsize{10.3}{11.9}\selectfont,fill=white,inner sep=.65bp] at (114.64,68.09) {$B$};
\draw[yyViolet,line width=1bp,dash pattern=on 3bp off 2.25bp] (12,193) -- (39,193);
\node[anchor=west,text=yyInk,font=\sffamily\fontsize{9.6}{11.2}\selectfont] at (46,193) {Initial disk};
\draw[yyViolet,line width=0.95bp,fill=yyLilac!47] (156,193) ellipse[x radius=15bp,y radius=2.4bp];
\node[anchor=west,text=yyInk,font=\sffamily\fontsize{9.6}{11.2}\selectfont] at (180,193) {Ellipse at $\lambda t=\log 4$};
\node[anchor=east,text=yyViolet,font=\sffamily\fontsize{10.4}{12}\selectfont] at (429,193) {$|AB|=\tfrac14|A_0B_0|$};
\end{tikzpicture}%
 }
 \caption{The linearized flow at the rear stagnation point.
 At $\lambda t=\log 4$ the disk bounded by the dashed circle has
 become an ellipse of the same area, four times as wide and one
 fourth as high. The particles initially at $A_0$ and $B_0$ have
 moved to $A$ and $B$.}
 \label{fig:marker}
\end{figure}

In Figure~\ref{fig:marker} we follow two particles of the marker
under the linearized flow. As they approach the axis, the difference
of their vorticities stays the same. To measure this effect for the
solution with initial datum \eqref{data}, let us take a particle
$q(t)$ on the axis $x_2=0$. Since the vorticity
is odd in $x_2$ we have on this axis $u_2=\pa_{x_1}\omega=0$.
In particular the particle stays on the axis. Differentiating the
first equation in \eqref{euler} in $Y=x_2$ and using
$\pa_Yu_2=-\pa_{x_1}u_1$ we obtain
\begin{equation}\label{axis}
       \frac{d}{dt}\pa_Y\omega(t,q(t))
       =\pa_{x_1}u_1(t,q(t))\,\pa_Y\omega(t,q(t)).
\end{equation}
Which particle should we take? At the rear point $z_{r,\eta}$ we
have $\pa_Y\omega_0=\eps$ and we know that
$\pa_{x_1}u_1$ is large and positive there. For this very
reason it is difficult to follow the particle starting at
$z_{r,\eta}$. To see this, suppose that its horizontal displacement
$z$ from the moving rear point satisfied simply
\[
             z'=\lambda z+\eps,\qquad \lambda=\lambda_{r,\eta}.
\]
If $z(0)=0$ we have $z(t)=\eps(e^{\lambda t}-1)/\lambda$.
If on the other hand we impose $z(T)=0$ we get
\[
             z(t)=-\frac{\eps}{\lambda}
                         (1-e^{-\lambda(T-t)}),\qquad 0\le t\le T .
\]
This is why we prescribe the position of our particle at the
final time. We need to estimate the error in the velocity near
this point and to determine the position of the moving pair.

\medskip
\noindent{\it 1. The role of nondegeneracy.}
We use the result in \cite{DMW} both in finding the traveling
waves and in estimating their deformation. Let us put
\[
       E(f)=\frac12\int_{\Hp}fGf,\qquad I(f)=\int_{\Hp}Yf ,
\]
the energy and impulse of the upper lobe. In what follows we
omit $\Hp$ in integrals over this set. If $0\le f\le 1$,
$I(f)=I(S)$ and $\Psi_S=GS-W_SY$, we have
\[
 E(S)-E(f)=\int( S-f)\Psi_S-E(f-S)
          =\int|f-S|\,|\Psi_S|-E(f-S),
\]
since $\calP=\{\Psi_S>0\}$.

Let us recall how the nondegeneracy result of \cite{DMW} enters
this identity. In the case of another patch obtained by a normal
displacement $d$ of the free boundary of $\calP$, supported
away from the endpoints, the two terms in the last expression
for $E(S)-E(f)$ are to second order
\[
   \frac12\int_{\pa\calP}|\nabla\Psi_S|d^2\,ds
   \quad\hbox{and}\quad E(d\,ds),
\]
respectively. Here $ds$ is arc length, we extend $d$ by zero on the
axis and we use the same notation for the Green energy of a measure.
For even displacements preserving the impulse to first order the
estimate in \cite[\S\,8.2]{DMW} saves a fixed fraction of the first
term on taking the difference. For odd displacements we have to
fix translations, as we explain in Lemma~\ref{arcgap}.

What should we take for $d$ if $f$ is not a patch? Fix a point
on the arc and let $y$ denote distance along the normal, counted
positive outwards. On a short segment of this normal $S$ is one
for $y<0$ and zero for $y>0$. If we move the boundary by $d$,
the change in the integral of $S$ on the segment is precisely
$d$. Conversely let us put
\[
             d=\int(f-S)\,dy .
\]
Among all such $f$ the one giving the least first moment of
$|f-S|$ is just the step function with jump at $d$. Indeed,
writing $\one_D$ for the characteristic function of $D$, we have
\[
 \int |y|\,|f-S|\,dy
 =\int y(f-S)\,dy
 =\frac{d^2}2+\int(y-d)(f-\one_{\{y<d\}})\,dy\ge\frac{d^2}2 .
\]
The integrand in the last integral is nonnegative on either
side of $d$. In Section~\ref{sec:patch} we use this observation
in a limiting argument. There is a difficulty at the endpoints
of the arc where the weight $|\nabla\Psi_S|$ vanishes. It is
important here that we also have vanishing of the Green function
on the axis.

We find $Q_\eta$ in Section~\ref{sec:core} by maximizing a small
perturbation of $E$. Let us indicate why its strain becomes large.
As seen from the rear point the patch is very nearly a quadrant.
If it were exactly a quadrant, each horizontal layer at height
$b$ and of thickness $db$, together with its reflection, would
give for the strain at the vertex
\[
          \frac2\pi\int_0^\infty\frac{Xb}{(X^2+b^2)^2}\,dX\,db
                       =\frac{db}{\pi b}.
\]
It is the lower limit of integration in $b$ which we have to
find for $Q_\eta$. At distance of order $R$ from both sides of
the quadrant the stream function is of order $R^2\log(1/R)$.
Equating this quantity to $\eta$ suggests the length $R_\eta$
of the introduction. In fact for $b_0>0$ small and fixed we get
\[
          \lambda_{r,\eta}=\frac1\pi\int_{R_\eta}^{b_0}\frac{db}b
                           +O(1).
\]
To go one term further we need to know the shape of the dipole
at distances of order $R_\eta$. This is the use we make of the
limiting profile in Corollary~\ref{rescaledcore}.

\medskip
\noindent{\it 2. The inner--outer gluing.}
Let us write $\omega=f+m$ where $f$ and $m$ are transported by
$u[\omega]$ with initial values $Q_\eta$ and $\eps M$, respectively. We have
\[
 \frac{d}{dt}I(f)=\int f u_2[m],\qquad
 \frac{d}{dt}I(f+m)=0 .
\]
If we were to compare $f$ with $Q_\eta$ translated we would
in general be comparing two functions of different impulses.
We use instead the wave $Q_I$ of impulse $I=I(f)$ which we
construct in Proposition~\ref{waves}. Here we need again
the nondegeneracy of the patch, this time to prove coercivity
of the quadratic form at $Q_\eta$, see
Section~\ref{sec:smooth-coercivity}.

Let $a(t)$ be the horizontal translation of the wave and $W_I$
its speed for a fixed $I$. In coordinates moving with $a(t)$ put
$h=f-Q_I$. The stream function of the velocity in these coordinates
differs from $GQ_I-W_IY$ by
\[
         \phi=G(h+m)+(W_I-a'(t))Y .
\]
We use an inner--outer gluing procedure as in \cite{DDMW,DDMP}.
In a bounded region containing the core, but separated from the
marker, we solve $-\Delta\phiin=\hin$ with zero
Dirichlet boundary condition. Here $\hin$ is obtained by
cutting off $h$ near the core. Choose a second cutoff
$\chiin$ equal to one on the support of $\hin$ and
vanishing near the boundary of this region. Then for
$\hout=h-\hin$ we can write
\[
 \begin{aligned}
   \phi&=\chiin\phiin+\phiout,\\
   \phiout&=(W_I-a'(t))Y+G(m+\hout)
       +G\big(2\nabla\chiin\cdot\nabla\phiin
                  +\phiin\Delta\chiin\big).
 \end{aligned}
\]
Observe that the last term is precisely
$G\hin-\chiin\phiin$. In particular, even
though the cutoff vanishes on the marker, the marker is acted
upon by the full velocity of $\hin$. In turn it is
$\nabla^\perp\phiout$ which carries the effect of $m$
into the equation for $\hin$, see
Proposition~\ref{gluing}.

To estimate $h$ we take the difference $\calD_I(f)$ of the
perturbed energies at $Q_I$ and at $f$, defined in
Section~\ref{sec:smooth-coercivity}.
We have $\calD_I(f)=0$ at $t=0$ and, by \eqref{modulation},
\[
  \frac{d}{dt}\calD_I(f)=-\int f u[m]\cdot\nabla (Gf-W_I Y).
\]
We could easily bound the right hand side by $C_\eta\eps$, since
$\norm{u[m]}_\infty\le C\eps$. There is however a cancellation which
gives a much better estimate. In fact, writing
$\Psi_I=GQ_I-W_IY$, we have $\int Q_I u[m]\cdot\nabla\Psi_I=0$
since $Q_I$ is a function of $\Psi_I$ and $u[m]$ is divergence free.
We are thus left with
\[
 -\int h u[m]\cdot\nabla\Psi_I-\int f u[m]\cdot\nabla Gh .
\]
By Lemma~\ref{coercivity} the sum of $\norm{h}_1$, $\norm{h}_2$ and
$\norm{\nabla Gh}_2$ is bounded by $C_\eta\sqrt{\calD_I(f)}$. It
follows that
\[
  \left|\frac{d}{dt}\calD_I(f)\right|
    \le C_\eta\eps\sqrt{\calD_I(f)},\qquad
  \sqrt{\calD_I(f)}\le C_\eta\eps t .
\]
Why is this gain important? The amount of $f$ which can reach the
region between the wave and the marker is bounded by a constant
times $\calD_I(f)$. For the velocity there we have to take the
square root of this bound. Including also the change in speed
of the pair we get an error bounded by $C_\eta\eps(1+t)$.

Along a trajectory of the wave $\Psi_\eta$ does not change. Thus
on a trajectory of the perturbed flow the change in $\Psi_\eta$
while crossing this region would be at most
\[
             C_\eta\eps\int_0^t(1+s)\,ds<\frac{\eta}8
             \quad\hbox{if } t\le c_\eta\eps^{-1/2}
\]
for $c_\eta$ sufficiently small. This prevents the crossing, so
that on the marker we may differentiate the velocity of the core
under the integral sign. The derivative of the
velocity of the marker itself requires some care since we
expect $\nabla m$ to be very large. The logarithm in the
estimate for the velocity gradient in Section~\ref{sec:intro}
allows us a factor of order $1+t$ for this derivative. Adding
the two contributions we find, on the particle chosen above,
\[
         \pa_{x_1}u_1(t,q(t))=\lambda_{r,\eta}
                                        +O_\eta(\eps(1+t)).
\]
Integration of \eqref{axis} gives the assertion of
Proposition~\ref{amplification}.

\medskip
\noindent{\it 3. The vorticity left behind by the dipole.}
For a fixed $\eps$ the above argument gives no information
as $t\to\infty$. Let us place ourselves in the frame of the
dipole. Far to its left a particle moves to the left with speed
close to $W_\eta$. We use here an idea in the construction of
colliding vortex rings in \cite[\S\,6.1]{DJMW}. We fix $R$
large and label a particle crossing the line $X=-R$ by the time
$s$ at which it crosses, which we call its release time. If
$X(t)$ is its first coordinate, for certain constants $0<c<C$
we have
\[
            c(t-s)\le -R-X(t)\le C(t-s),\qquad t\ge s .
\]
Thus a released particle can never come back. We refer to the
parts of the vorticity to the left and to the right of this
line as the wake and the head, respectively.

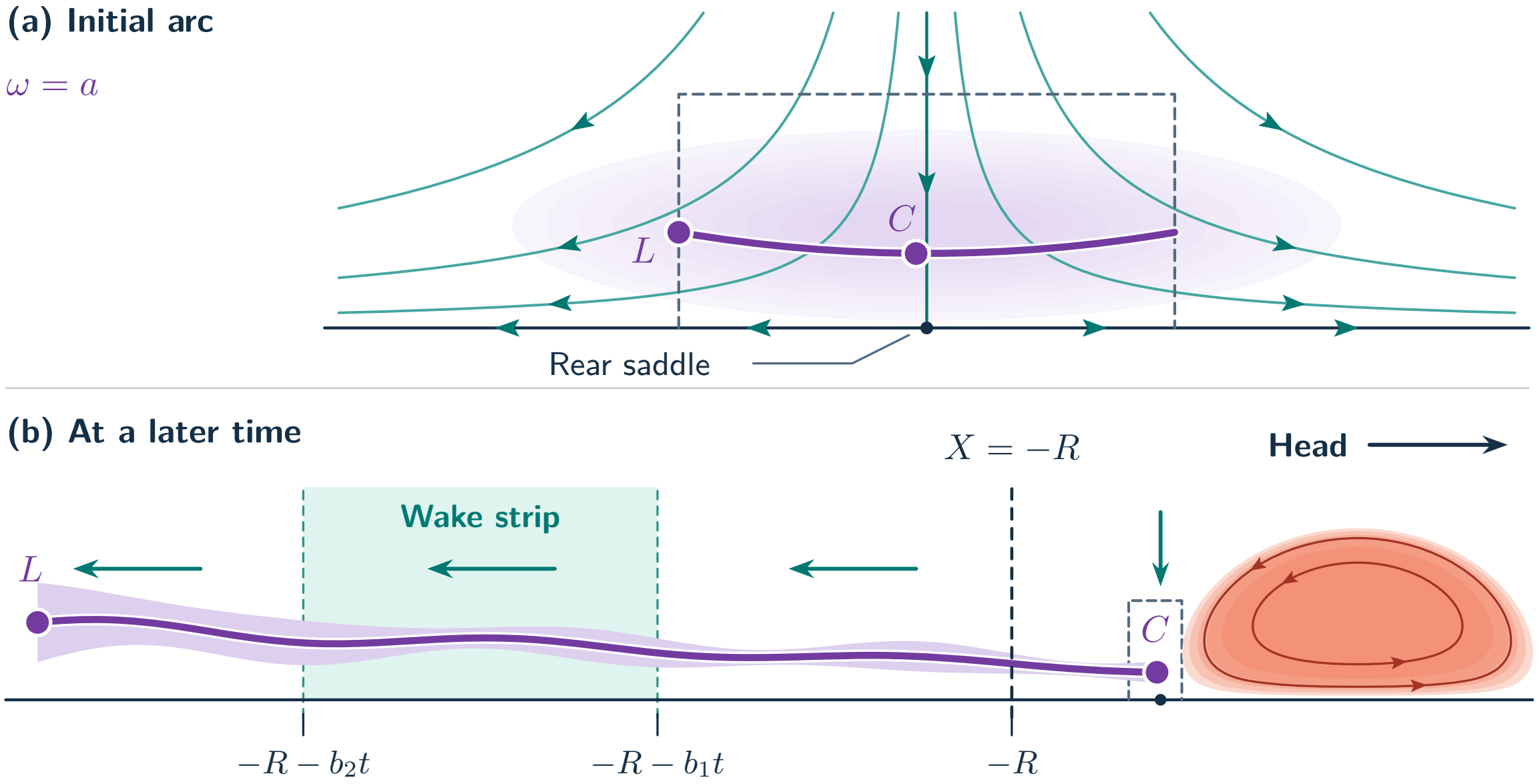
\begin{figure}[tbp]
 \centering
 \resizebox{.99\linewidth}{!}{%
\begin{tikzpicture}[x=1bp,y=1bp,line join=round,line cap=round,
  every node/.style={inner sep=0pt,text=yyInk,font=\sffamily\fontsize{9.5}{11}\selectfont}]
\path[use as bounding box] (0,0) rectangle (440,224);
\node[anchor=west,text=yyInk,font=\sffamily\bfseries\fontsize{9.7}{11.3}\selectfont] at (5,215) {(a)   Initial arc};
\node[anchor=west,text=yyViolet,font=\sffamily\fontsize{10.4}{12}\selectfont] at (5,197) {$\omega=a$};
\draw[yyGrey!35,line width=0.45bp] (5,112) -- (435,112);
\draw[draw=none,fill=yyLilac!10] (265,158) ellipse[x radius=117bp,y radius=27bp];
\draw[draw=none,fill=yyLilac!13] (265,158) ellipse[x radius=107.55bp,y radius=24.75bp];
\draw[draw=none,fill=yyLilac!16] (265,158) ellipse[x radius=98.1bp,y radius=22.5bp];
\draw[draw=none,fill=yyLilac!19] (265,158) ellipse[x radius=88.65bp,y radius=20.25bp];
\draw[draw=none,fill=yyLilac!22] (265,158) ellipse[x radius=79.2bp,y radius=18bp];
\draw[draw=none,fill=yyLilac!25] (265,158) ellipse[x radius=69.75bp,y radius=15.75bp];
\draw[draw=none,fill=yyLilac!28] (265,158) ellipse[x radius=60.3bp,y radius=13.5bp];
\draw[draw=none,fill=yyLilac!31] (265,158) ellipse[x radius=50.85bp,y radius=11.25bp];
\draw[draw=none,fill=yyLilac!34] (265,158) ellipse[x radius=41.4bp,y radius=9bp];
\draw[draw=none,fill=yyLilac!37] (265,158) ellipse[x radius=31.95bp,y radius=6.75bp];
\draw[yyTeal!90,line width=0.74bp] (257.02,218)
    .. controls (256.24,209.3) and (255.27,200.6) .. (253.73,192)
    .. controls (252.19,183.4) and (250.16,174.79) .. (246.29,166.95)
    .. controls (244.36,163.03) and (241.92,159.35) .. (238.89,156.2)
    .. controls (235.87,153.04) and (232.28,150.46) .. (228.42,148.41)
    .. controls (220.7,144.31) and (212.1,142.16) .. (203.51,140.55)
    .. controls (186.34,137.32) and (168.84,136.21) .. (151.39,135.25)
    .. controls (133.94,134.29) and (116.47,133.73) .. (99,133.28);
\fill[yySea] (158.1,135.63) -- (164.84,133.73) -- (163.37,135.98) -- (164.53,138.42) -- cycle;
\draw[yyTeal!90,line width=0.74bp] (238.6,218)
    .. controls (234.53,204.31) and (228.66,190.87) .. (219.13,180.23)
    .. controls (214.37,174.91) and (208.75,170.38) .. (202.64,166.69)
    .. controls (196.53,162.99) and (189.96,160.1) .. (183.22,157.74)
    .. controls (169.75,153) and (155.67,150.21) .. (141.55,148.04)
    .. controls (127.44,145.86) and (113.23,144.37) .. (99,143.16);
\fill[yySea] (160.62,151.48) -- (167.58,150.68) -- (165.76,152.67) -- (166.51,155.26) -- cycle;
\draw[yyTeal!90,line width=0.74bp] (201.97,218)
    .. controls (196.19,209.85) and (189.31,202.48) .. (181.54,196.21)
    .. controls (173.76,189.95) and (165.13,184.78) .. (156.1,180.51)
    .. controls (138.04,171.97) and (118.57,166.78) .. (99,162.8);
\fill[yySea] (164.51,184.76) -- (171.38,186.11) -- (169.05,187.46) -- (168.99,190.15) -- cycle;
\draw[yyTeal!90,line width=0.74bp] (272.98,218)
    .. controls (273.76,209.3) and (274.73,200.6) .. (276.27,192)
    .. controls (277.81,183.4) and (279.84,174.79) .. (283.71,166.95)
    .. controls (285.64,163.03) and (288.08,159.35) .. (291.11,156.2)
    .. controls (294.13,153.04) and (297.72,150.46) .. (301.58,148.41)
    .. controls (309.3,144.31) and (317.9,142.16) .. (326.49,140.55)
    .. controls (343.66,137.32) and (361.16,136.21) .. (378.61,135.25)
    .. controls (396.06,134.29) and (413.53,133.73) .. (431,133.28);
\fill[yySea] (371.9,135.63) -- (365.47,138.42) -- (366.63,135.98) -- (365.16,133.73) -- cycle;
\draw[yyTeal!90,line width=0.74bp] (291.4,218)
    .. controls (295.47,204.31) and (301.34,190.87) .. (310.87,180.23)
    .. controls (315.63,174.91) and (321.25,170.38) .. (327.36,166.69)
    .. controls (333.47,162.99) and (340.04,160.1) .. (346.78,157.74)
    .. controls (360.25,153) and (374.33,150.21) .. (388.45,148.04)
    .. controls (402.56,145.86) and (416.77,144.37) .. (431,143.16);
\fill[yySea] (369.38,151.48) -- (363.49,155.26) -- (364.24,152.67) -- (362.42,150.68) -- cycle;
\draw[yyTeal!90,line width=0.74bp] (328.03,218)
    .. controls (333.81,209.85) and (340.69,202.48) .. (348.46,196.21)
    .. controls (356.24,189.95) and (364.87,184.78) .. (373.9,180.51)
    .. controls (391.96,171.97) and (411.43,166.78) .. (431,162.8);
\fill[yySea] (365.49,184.76) -- (361.01,190.15) -- (360.95,187.46) -- (358.62,186.11) -- cycle;
\draw[yyInk,line width=0.84bp] (95,129) -- (435,129);
\fill[yySea] (214.01,129) -- (221.01,126.5) -- (219.61,129) -- (221.01,131.5) -- cycle;
\fill[yySea] (143.01,129) -- (150.01,126.5) -- (148.61,129) -- (150.01,131.5) -- cycle;
\fill[yySea] (315.99,129) -- (308.99,131.5) -- (310.39,129) -- (308.99,126.5) -- cycle;
\fill[yySea] (386.99,129) -- (379.99,131.5) -- (381.39,129) -- (379.99,126.5) -- cycle;
\draw[yySea,line width=0.83bp] (265,218) -- (265,131);
\fill[yySea] (265,199.01) -- (267.5,206.01) -- (265,204.61) -- (262.5,206.01) -- cycle;
\fill[yySea] (265,166.01) -- (267.5,173.01) -- (265,171.61) -- (262.5,173.01) -- cycle;
\draw[yyGrey,line width=0.8bp,dash pattern=on 3bp off 2bp] (195,129) -- (195,195) -- (335,195) -- (335,129);
\draw[draw=none,fill=yyInk] (265,129) circle[radius=1.8bp];
\draw[white,line width=3.3bp] (195,156)
    .. controls (241.22,148.08) and (288.78,148.08) .. (335,156);
\draw[yyViolet,line width=2bp] (195,156)
    .. controls (241.22,148.08) and (288.78,148.08) .. (335,156);
\draw[white,line width=1bp,fill=yyViolet] (195,156) circle[radius=3.7bp];
\draw[white,line width=1bp,fill=yyViolet] (262,150.01) circle[radius=3.7bp];
\node[anchor=center,text=yyViolet,font=\sffamily\fontsize{10.4}{12}\selectfont] at (185,151) {$L$};
\node[anchor=center,text=yyViolet,font=\sffamily\fontsize{10.4}{12}\selectfont] at (258,160) {$C$};
\node[anchor=west,text=yyInk,font=\sffamily\fontsize{9.3}{10.9}\selectfont] at (158,119) {Rear saddle};
\draw[yyGrey,line width=0.62bp] (216,119) -- (244,119) -- (260,127);
\node[anchor=west,text=yyInk,font=\sffamily\bfseries\fontsize{9.7}{11.3}\selectfont] at (5,99) {(b)   At a later time};
\draw[fill=yyStrip,draw=none] (89,24) rectangle (189,84);
\draw[yySea!82,line width=0.62bp,dash pattern=on 2.4bp off 2bp] (89,19) -- (89,84);
\draw[yySea!82,line width=0.62bp,dash pattern=on 2.4bp off 2bp] (189,19) -- (189,84);
\node[anchor=center,text=yySea,font=\sffamily\bfseries\fontsize{9.2}{10.8}\selectfont] at (139,75) {Wake strip};
\node[anchor=center,text=yyInk,font=\sffamily\fontsize{10.2}{11.8}\selectfont] at (289,95) {$X=-R$};
\node[anchor=west,text=yyInk,font=\sffamily\bfseries\fontsize{9.5}{11.1}\selectfont] at (361,96) {Head};
\draw[yyInk,line width=1.13bp,-{Stealth[length=7.1bp,width=5.1bp]}] (390,96) -- (429,96);
\draw[yySea,line width=1.1bp,-{Stealth[length=7.2bp,width=5.25bp]}] (60,61) -- (24,61);
\draw[yySea,line width=1.1bp,-{Stealth[length=7.2bp,width=5.25bp]}] (160,61) -- (124,61);
\draw[yySea,line width=1.1bp,-{Stealth[length=7.2bp,width=5.25bp]}] (262,61) -- (226,61);
\draw[yyInk,line width=0.84bp] (5,24) -- (436,24);
\draw[yyGrey,line width=0.78bp,dash pattern=on 2.5bp off 1.65bp] (322,24) -- (322,52) -- (337,52) -- (337,24);
\draw[yySea,line width=1.1bp,-{Stealth[length=6.8bp,width=4.7bp]}] (331,77) -- (331,56);
\draw[draw=none,fill=yyCoral!32] (386.62,72.46)
    .. controls (376.46,72.46) and (366.26,69.97) .. (357.42,64.96)
    .. controls (352.99,62.46) and (348.91,59.33) .. (345.49,55.57)
    .. controls (342.07,51.82) and (339.24,47.42) .. (337.87,42.53)
    .. controls (337.18,40.09) and (336.84,37.5) .. (337.29,34.99)
    .. controls (337.73,32.49) and (339.21,30.19) .. (341.37,28.84)
    .. controls (343.52,27.5) and (346.06,26.9) .. (348.57,26.49)
    .. controls (351.07,26.08) and (353.61,25.88) .. (356.15,25.73)
    .. controls (366.29,25.14) and (376.46,25.2) .. (386.62,25.2)
    .. controls (396.78,25.2) and (406.95,25.14) .. (417.09,25.73)
    .. controls (419.63,25.88) and (422.17,26.08) .. (424.67,26.49)
    .. controls (427.18,26.9) and (429.72,27.5) .. (431.87,28.84)
    .. controls (434.03,30.19) and (435.51,32.49) .. (435.95,34.99)
    .. controls (436.4,37.5) and (436.06,40.09) .. (435.37,42.53)
    .. controls (434,47.42) and (431.17,51.82) .. (427.75,55.57)
    .. controls (424.33,59.33) and (420.25,62.46) .. (415.82,64.96)
    .. controls (406.98,69.97) and (396.78,72.46) .. (386.62,72.46) -- cycle;
\draw[draw=none,fill=yyCoral!52] (386.62,71.64)
    .. controls (376.89,71.64) and (367.12,69.3) .. (358.62,64.58)
    .. controls (354.36,62.23) and (350.42,59.27) .. (347.11,55.7)
    .. controls (343.8,52.14) and (341.05,47.95) .. (339.78,43.25)
    .. controls (339.14,40.9) and (338.9,38.4) .. (339.43,36.03)
    .. controls (339.96,33.66) and (341.42,31.52) .. (343.44,30.15)
    .. controls (347.46,27.41) and (352.6,27.04) .. (357.45,26.65)
    .. controls (367.15,25.87) and (376.89,25.91) .. (386.62,25.91)
    .. controls (396.35,25.91) and (406.09,25.87) .. (415.79,26.65)
    .. controls (420.64,27.04) and (425.78,27.41) .. (429.8,30.15)
    .. controls (431.82,31.52) and (433.28,33.66) .. (433.81,36.03)
    .. controls (434.34,38.4) and (434.1,40.9) .. (433.46,43.25)
    .. controls (432.19,47.95) and (429.44,52.14) .. (426.13,55.7)
    .. controls (422.82,59.27) and (418.88,62.23) .. (414.62,64.58)
    .. controls (406.12,69.3) and (396.35,71.64) .. (386.62,71.64) -- cycle;
\draw[draw=none,fill=yyCoral!69] (386.62,70.56)
    .. controls (377.39,70.56) and (368.11,68.39) .. (360,63.98)
    .. controls (355.95,61.77) and (352.18,59) .. (349.01,55.65)
    .. controls (345.83,52.3) and (343.16,48.33) .. (342.01,43.86)
    .. controls (341.43,41.63) and (341.23,39.24) .. (341.82,37.01)
    .. controls (342.4,34.78) and (343.83,32.8) .. (345.73,31.48)
    .. controls (349.52,28.84) and (354.35,28.29) .. (358.94,27.82)
    .. controls (368.13,26.88) and (377.39,26.88) .. (386.62,26.88)
    .. controls (395.85,26.88) and (405.11,26.88) .. (414.3,27.82)
    .. controls (418.89,28.29) and (423.72,28.84) .. (427.51,31.48)
    .. controls (429.41,32.8) and (430.84,34.78) .. (431.42,37.01)
    .. controls (432.01,39.24) and (431.81,41.63) .. (431.23,43.86)
    .. controls (430.08,48.33) and (427.41,52.3) .. (424.23,55.65)
    .. controls (421.06,59) and (417.29,61.77) .. (413.24,63.98)
    .. controls (405.13,68.39) and (395.85,70.56) .. (386.62,70.56) -- cycle;
\draw[draw=none,fill=yyCoral!84] (386.62,69.27)
    .. controls (377.94,69.27) and (369.23,67.27) .. (361.57,63.19)
    .. controls (357.73,61.16) and (354.16,58.6) .. (351.15,55.47)
    .. controls (348.14,52.34) and (345.6,48.63) .. (344.53,44.43)
    .. controls (343.99,42.33) and (343.87,40.08) .. (344.47,38)
    .. controls (345.08,35.91) and (346.48,34.11) .. (348.26,32.87)
    .. controls (351.83,30.39) and (356.32,29.7) .. (360.62,29.17)
    .. controls (369.24,28.1) and (377.94,28.04) .. (386.62,28.04)
    .. controls (395.3,28.04) and (404,28.1) .. (412.62,29.17)
    .. controls (416.92,29.7) and (421.41,30.39) .. (424.98,32.87)
    .. controls (426.76,34.11) and (428.16,35.91) .. (428.77,38)
    .. controls (429.37,40.08) and (429.25,42.33) .. (428.71,44.43)
    .. controls (427.64,48.63) and (425.1,52.34) .. (422.09,55.47)
    .. controls (419.08,58.6) and (415.51,61.16) .. (411.67,63.19)
    .. controls (404.01,67.27) and (395.3,69.27) .. (386.62,69.27) -- cycle;
\draw[draw=none,fill=yyCoral!93] (386.62,67.11)
    .. controls (378.85,67.11) and (371.04,65.38) .. (364.12,61.83)
    .. controls (360.66,60.06) and (357.42,57.82) .. (354.69,55.06)
    .. controls (351.95,52.3) and (349.6,49) .. (348.69,45.22)
    .. controls (348.23,43.33) and (348.18,41.3) .. (348.82,39.47)
    .. controls (349.46,37.63) and (350.77,36.07) .. (352.37,34.97)
    .. controls (355.57,32.77) and (359.51,31.95) .. (363.36,31.35)
    .. controls (371.04,30.16) and (378.85,30) .. (386.62,30)
    .. controls (394.39,30) and (402.2,30.16) .. (409.88,31.35)
    .. controls (413.73,31.95) and (417.67,32.77) .. (420.87,34.97)
    .. controls (422.47,36.07) and (423.78,37.63) .. (424.42,39.47)
    .. controls (425.06,41.3) and (425.01,43.33) .. (424.55,45.22)
    .. controls (423.64,49) and (421.29,52.3) .. (418.55,55.06)
    .. controls (415.82,57.82) and (412.58,60.06) .. (409.12,61.83)
    .. controls (402.2,65.38) and (394.39,67.11) .. (386.62,67.11) -- cycle;
\draw[yyRed,line width=0.63bp] (386.62,69.65)
    .. controls (377.78,69.65) and (368.91,67.59) .. (361.12,63.42)
    .. controls (357.22,61.34) and (353.6,58.71) .. (350.54,55.53)
    .. controls (347.47,52.34) and (344.89,48.56) .. (343.8,44.27)
    .. controls (343.26,42.13) and (343.11,39.85) .. (343.71,37.72)
    .. controls (344.31,35.6) and (345.72,33.74) .. (347.54,32.48)
    .. controls (351.18,29.97) and (355.75,29.3) .. (360.14,28.78)
    .. controls (368.92,27.74) and (377.78,27.7) .. (386.62,27.7)
    .. controls (395.46,27.7) and (404.32,27.74) .. (413.1,28.78)
    .. controls (417.49,29.3) and (422.06,29.97) .. (425.7,32.48)
    .. controls (427.52,33.74) and (428.93,35.6) .. (429.53,37.72)
    .. controls (430.13,39.85) and (429.98,42.13) .. (429.44,44.27)
    .. controls (428.35,48.56) and (425.77,52.34) .. (422.7,55.53)
    .. controls (419.64,58.71) and (416.02,61.34) .. (412.12,63.42)
    .. controls (404.33,67.59) and (395.46,69.65) .. (386.62,69.65) -- cycle;
\fill[yyRed] (356.14,60.44) -- (361,61.35) -- (359.26,62.39) -- (359.09,64.4) -- cycle;
\fill[yyRed] (406.2,28.18) -- (401.52,29.76) -- (402.53,28) -- (401.69,26.16) -- cycle;
\draw[yyRed,line width=0.63bp] (386.62,62.73)
    .. controls (380.65,62.73) and (374.65,61.5) .. (369.25,58.94)
    .. controls (366.56,57.65) and (364.02,56.01) .. (361.84,53.96)
    .. controls (359.67,51.92) and (357.8,49.39) .. (357.19,46.47)
    .. controls (356.88,45) and (356.99,43.44) .. (357.58,42.07)
    .. controls (358.18,40.71) and (359.25,39.58) .. (360.47,38.72)
    .. controls (362.92,37.01) and (365.87,36.17) .. (368.79,35.55)
    .. controls (374.64,34.32) and (380.65,34.05) .. (386.62,34.05)
    .. controls (392.59,34.05) and (398.6,34.32) .. (404.45,35.55)
    .. controls (407.37,36.17) and (410.32,37.01) .. (412.77,38.72)
    .. controls (413.99,39.58) and (415.06,40.71) .. (415.66,42.07)
    .. controls (416.25,43.44) and (416.36,45) .. (416.05,46.47)
    .. controls (415.44,49.39) and (413.57,51.92) .. (411.4,53.96)
    .. controls (409.22,56.01) and (406.68,57.65) .. (403.99,58.94)
    .. controls (398.59,61.5) and (392.59,62.73) .. (386.62,62.73) -- cycle;
\fill[yyRed] (365.06,56.66) -- (369.95,57.35) -- (368.27,58.47) -- (368.19,60.49) -- cycle;
\fill[yyRed] (400.68,34.86) -- (395.92,36.18) -- (397.02,34.48) -- (396.29,32.6) -- cycle;
\draw[draw=none,fill=yyInk] (331,24) circle[radius=1.65bp];
\draw[draw=none,fill=yyLilac!45] (14,57.07)
    .. controls (27.18,55.73) and (40.16,52.94) .. (53.23,50.83)
    .. controls (66.31,48.71) and (79.48,47.29) .. (92.67,46.04)
    .. controls (105.86,44.79) and (119.1,43.98) .. (132.34,44.24)
    .. controls (145.58,44.5) and (158.87,45.28) .. (172.03,43.86)
    .. controls (185.2,42.45) and (198.14,39.14) .. (211.36,38.28)
    .. controls (217.97,37.85) and (224.61,38.06) .. (231.2,38.61)
    .. controls (237.8,39.17) and (244.38,40) .. (250.99,40.39)
    .. controls (257.6,40.77) and (264.25,40.64) .. (270.83,39.92)
    .. controls (277.41,39.19) and (283.92,37.93) .. (290.44,36.79)
    .. controls (296.97,35.65) and (303.54,34.7) .. (310.15,34.38)
    .. controls (316.77,34.06) and (323.39,34.36) .. (330,34.83) -- (330,28.73)
    .. controls (323.41,29.33) and (316.82,30.05) .. (310.22,30.54)
    .. controls (303.62,31.02) and (297,31.27) .. (290.38,31.37)
    .. controls (283.76,31.48) and (277.14,31.5) .. (270.53,31.69)
    .. controls (263.91,31.89) and (257.3,32.28) .. (250.69,32.73)
    .. controls (244.09,33.17) and (237.48,33.63) .. (230.86,33.81)
    .. controls (224.25,33.98) and (217.63,33.84) .. (211.01,33.58)
    .. controls (204.39,33.33) and (197.78,33) .. (191.16,33.1)
    .. controls (184.54,33.19) and (177.93,33.75) .. (171.37,34.65)
    .. controls (164.81,35.55) and (158.3,36.75) .. (151.73,37.57)
    .. controls (145.16,38.39) and (138.52,38.76) .. (131.91,38.4)
    .. controls (118.69,37.68) and (105.73,34.11) .. (92.49,33.77)
    .. controls (85.87,33.6) and (79.26,34.26) .. (72.73,35.36)
    .. controls (66.2,36.45) and (59.73,37.89) .. (53.16,38.75)
    .. controls (46.6,39.6) and (39.93,39.77) .. (33.36,38.96)
    .. controls (26.79,38.16) and (20.36,36.47) .. (14,34.63) -- cycle;
\draw[white,line width=3.3bp] (14,45.85)
    .. controls (20.57,46.47) and (27.18,46.82) .. (33.78,46.62)
    .. controls (40.38,46.43) and (46.96,45.71) .. (53.49,44.75)
    .. controls (60.02,43.79) and (66.52,42.62) .. (73.06,41.7)
    .. controls (79.6,40.77) and (86.18,40.12) .. (92.78,39.9)
    .. controls (105.98,39.47) and (119.16,40.87) .. (132.36,41.33)
    .. controls (138.96,41.56) and (145.57,41.52) .. (152.16,41.13)
    .. controls (158.75,40.74) and (165.32,40.02) .. (171.87,39.23)
    .. controls (178.43,38.44) and (184.98,37.6) .. (191.55,36.99)
    .. controls (198.13,36.39) and (204.73,36.03) .. (211.33,35.94)
    .. controls (224.53,35.76) and (237.73,36.61) .. (250.94,36.55)
    .. controls (264.15,36.49) and (277.32,35.33) .. (290.46,34.08)
    .. controls (303.61,32.83) and (316.79,31.91) .. (330,31.78);
\draw[yyViolet,line width=2bp] (14,45.85)
    .. controls (20.57,46.47) and (27.18,46.82) .. (33.78,46.62)
    .. controls (40.38,46.43) and (46.96,45.71) .. (53.49,44.75)
    .. controls (60.02,43.79) and (66.52,42.62) .. (73.06,41.7)
    .. controls (79.6,40.77) and (86.18,40.12) .. (92.78,39.9)
    .. controls (105.98,39.47) and (119.16,40.87) .. (132.36,41.33)
    .. controls (138.96,41.56) and (145.57,41.52) .. (152.16,41.13)
    .. controls (158.75,40.74) and (165.32,40.02) .. (171.87,39.23)
    .. controls (178.43,38.44) and (184.98,37.6) .. (191.55,36.99)
    .. controls (198.13,36.39) and (204.73,36.03) .. (211.33,35.94)
    .. controls (224.53,35.76) and (237.73,36.61) .. (250.94,36.55)
    .. controls (264.15,36.49) and (277.32,35.33) .. (290.46,34.08)
    .. controls (303.61,32.83) and (316.79,31.91) .. (330,31.78);
\draw[white,line width=1bp,fill=yyViolet] (14,45.85) circle[radius=3.7bp];
\draw[white,line width=1bp,fill=yyViolet] (330,31.78) circle[radius=3.7bp];
\node[anchor=center,text=yyViolet,font=\sffamily\fontsize{10.5}{12.1}\selectfont] at (12,61) {$L$};
\node[anchor=center,text=yyViolet,font=\sffamily\fontsize{10.5}{12.1}\selectfont] at (329.5,44) {$C$};
\draw[yyInk,line width=0.87bp,dash pattern=on 3bp off 2.6bp] (289,19) -- (289,85);
\draw[yyInk,line width=0.62bp] (89,14) -- (89,20);
\draw[yyInk,line width=0.62bp] (189,14) -- (189,20);
\draw[yyInk,line width=0.62bp] (289,14) -- (289,20);
\node[anchor=center,text=yyInk,font=\sffamily\fontsize{9.3}{10.9}\selectfont] at (89,6) {$-R-b_2t$};
\node[anchor=center,text=yyInk,font=\sffamily\fontsize{9.3}{10.9}\selectfont] at (189,6) {$-R-b_1t$};
\node[anchor=center,text=yyInk,font=\sffamily\fontsize{9.3}{10.9}\selectfont] at (289,6) {$-R$};
\end{tikzpicture}%
 }
 \caption{The violet arc has constant vorticity $a>0$. The particle
 $C$ stays near the rear stagnation point, while $L$ crosses
 $X=-R$ and falls behind. The arc meets every vertical line in
 the shaded strip. We show only the upper half-plane and exaggerate
 the thickness of the wake.}
 \label{fig:wake}
\end{figure}

We apply the energy inequality to the part of $f$ in the head.
In the functional we maximize to find $Q_\eta$ we have included
the term $-\eta\int f$. If $L$ is the mass of $f$ which has
crossed the section we thus gain $\eta L$. For $R$ large we can
absorb in this term the interaction of the wake with the core.
As a consequence $L\le C_R\eps$ and the deformation of the core
is at most $C_R\sqrt\eps$ for all time.

We can also estimate how much the vorticity already released
affects the strain on the core. Denote by $dJ(s)$ the signed
vorticity crossing the section from time $s$ to time $s+ds$ and
by $P(t,s)$ transport with the flow from $s$ to $t$. Then the
vorticity $w(t)$ in the wake and the vorticity $\wev(t)$
of all particles with finite release time satisfy
\[
   w(t)=\int_{[0,t]}P(t,s)\,dJ(s),\qquad
   \wev(t)-w(t)=\int_{(t,\infty)}P(t,s)\,dJ(s).
\]
The second one is Duhamel's formula, integrating backwards from
infinity. The first formula gives the part $Gw$
of the outer stream function due to the wake. If $d\nu(s)$ is
the absolute mass released in the upper half-plane and $Z$ is
near the core we get, by the estimate of $-R-X(t)$ above,
\[
 |\nabla u[w](t,Z)|\le C\int_{[0,t]}\frac{d\nu(s)}{(1+t-s)^2}.
\]
Integrating first with respect to $t$ from $s$ to infinity the
integral of the kernel is just one. We are left with
$C\nu([0,\infty))\le C_R\eps$, see Section~\ref{sec:global}.

Let us see why one gets more than linear growth in
Theorem~\ref{singlepair}. The two particles in Figure~\ref{fig:wake}
lie on the same level line of the marker, say $\omega=a>0$.
For all large $t$ the arc between them crosses the strip
\[
             b_1t<-R-X<b_2t,\qquad 0<b_1<b_2<c .
\]
All vorticity there has passed through the section at times $s$
satisfying
\[
       \left(1-\frac{b_2}{c}\right)t\le s\le
       \left(1-\frac{b_1}{C}\right)t .
\]
Write $[\beta t,\beta't]$ for this interval and
$d(t)=\nu([\beta t,\beta't])$. The
set where $\omega>a/2$ in the upper part of the strip has area
at most $2d(t)/a$. On some vertical line we must then go from
$a$ to $a/2$ in a distance at most $2d(t)/(a(b_2-b_1)t)$. Hence
\[
         \norm{\pa_Y\omega(t)}_\infty\ge
                  \frac{a^2(b_2-b_1)t}{4d(t)} .
\]
Using just the total mass in this argument we would get a bound
of order $t$. Here $d(t)\to0$ and in fact
$\sum_{k\ge1}\sup_{2^k\le t\le 2^{k+1}}d(t)<\infty$, since
the intervals $[\beta2^k,\beta'2^{k+1}]$ have bounded overlap.
This proves our assertion for $p=\infty$. The case of finite $p$
is treated in Section~\ref{sec:wake}.

\medskip
\noindent{\it 4. Choice of the dipoles.}
Suppose that one dipole gives the gradient estimate we want up
to a time $T_1$. How far can we go with a second dipole which is
to take over at $T_1$? For Theorem~\ref{finiteenergy} write
the vorticity of the second dipole in the form
$a\omega(at,x/\rho)$, using the same $\eta$ as for the first.
If we want the estimate up to time $T_2$ we may take
$\eps=c_\eta^2/(aT_2)^2$. By Proposition~\ref{amplification}
we get at time $T_1$ a lower bound for the gradient of the form
\[
             c\,\frac a\rho\,\frac{e^{\lambda_{r,\eta}aT_1}}
                                        {(aT_2)^2} .
\]
Thus we can afford to take $T_2$ exponentially large in $aT_1$.
On the other hand both the $L^1$ norm of the initial vorticity
and the $L^2$ norm of the initial velocity are multiplied by
$a\rho^2$. The choice of $a,\rho$ at successive steps is made
in Section~\ref{sec:finite-assembly}.

For Theorem~\ref{prescribed} we want to let $\eta\to0$. We
do not know how small $c_\eta$ then becomes. We therefore give
the marker an amplitude $A$ and a radius $h$ which we can choose
independently. Its velocity is of order $Ah$ and its initial
slope is $A/h$. A dilation by $h^{-1}$ brings the slope back
to $A$, leaving the strain unchanged.
In Section~\ref{sec:prescribed-proof} we choose $A$ so that
the derivatives are small at earlier times and the gradient
exceeds the prescribed function on the required interval.

\begin{figure}[htbp]
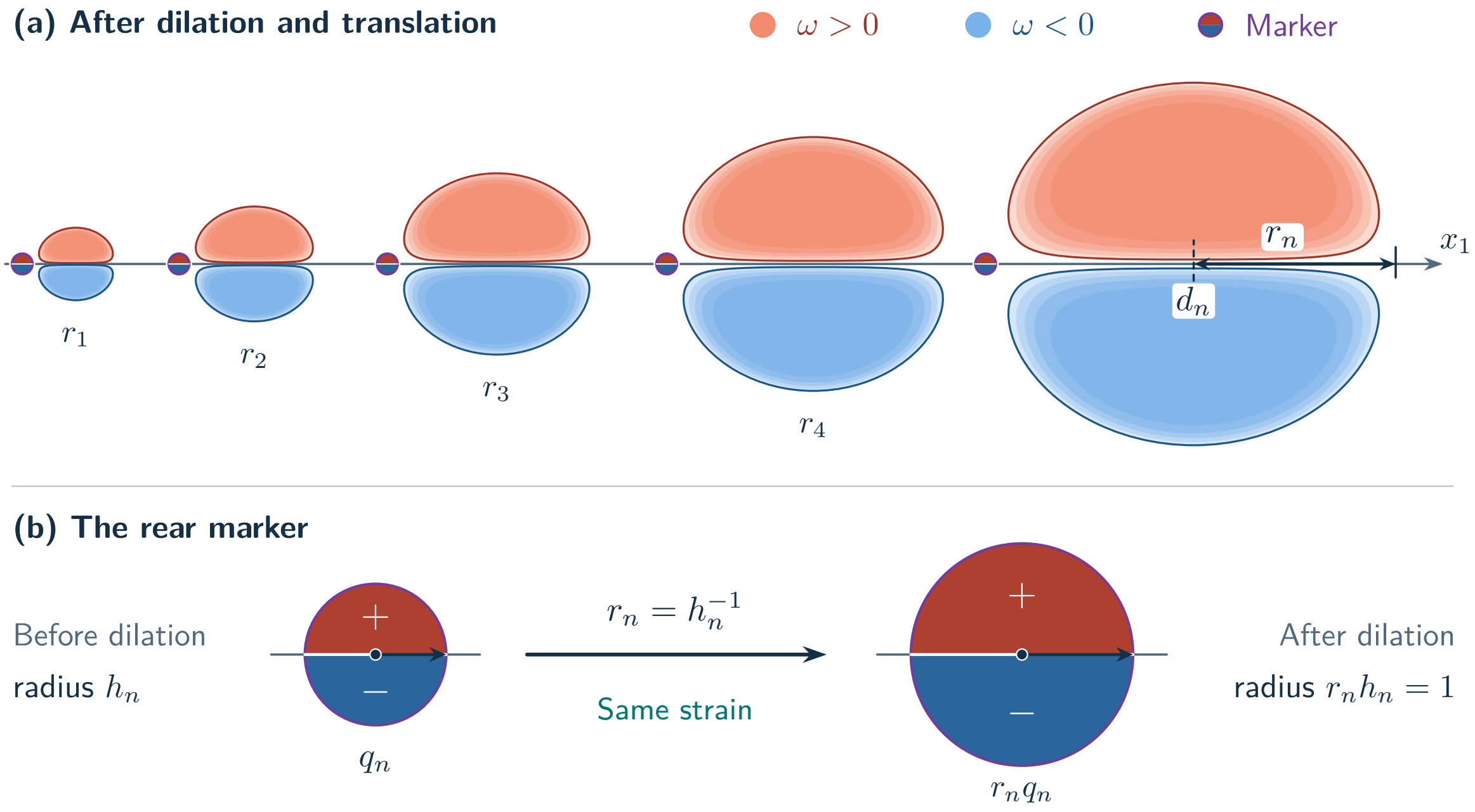

 \centering
 \resizebox{.99\linewidth}{!}{%
%
 }
 \caption{Initial data for Theorem~\ref{prescribed}. We dilate the $n$-th dipole
 by $r_n=1/h_n$ and translate its center to $(d_n,0)$. The lower
 panel shows the marker at the rear stagnation point $q_n$ before
 and after dilation alone. Its radius becomes one and the strain
 stays the same. Sizes and separations are schematic.}
 \label{fig:dipoles}
\end{figure}

It remains to choose the centers of the dipoles. The sum of the
translated solutions is of course no longer a solution. We solve
\eqref{euler} taking as initial datum the sum of finitely many
translated initial vorticities and then let their number tend to
infinity. To preserve the gradient estimates on the chosen
intervals in passing to the limit we adapt the separation argument
of Chen and Zhang \cite[Lemmas~2.3--2.4 and proof of Proposition~6.3]{CZ}.
Here the initial vorticities of the individual pairs have compact
support, but their velocities need not. For the pairs of Figure~\ref{fig:dipoles} we require in addition
that the sum of their contributions to the integral of
$|K(x-y)\omega(t,y)|$ be finite on each compact set in space and
time. This is achieved by increasing the distances if necessary.

\section{The constrained energy of the patch}\label{sec:patch}

For a vorticity $0\le f\le1$ in $\Hp$ of impulse $I(f)=I(S)$
we have seen that
\[
       E(S)-E(f)=\int_{\Hp}|\Psi_S|\,|f-S|-E(f-S).
\]
How much of the first term do we lose in subtracting the second?
We lose all of it if we take for $f$ a horizontal translate of $S$.
We shall prove that, once we fix translations, we save a definite
fraction of this term for $\norm{f-S}_1$ small.

If we were moving the free boundary of the patch a distance
$tH+O(t^2)$ along its normal, with $H$ smooth and zero near the
ends, we could compute both terms to order $t^2$ and use the
result of \cite{DMW} on the quadratic form so obtained. We want
to do this for an arbitrary $f$, possibly of unbounded support.
We shall find the function $H$ on the free boundary by taking
a weak limit, see Lemma~\ref{patchlimit}.

\subsection{The reflected potential and the boundary form}

Here and in what follows $c,C$ denote positive constants which
may change from line to line. We fix the profile $S$ and the
function $\chi$ chosen below. Constants in this section and the next
are independent of small $\eta$ unless otherwise indicated.
Once we fix $\eta$ in Section~\ref{sec:smooth-coercivity}, constants
may depend on it. In Sections~\ref{sec:patch}--\ref{sec:global}, unless
otherwise indicated, norms of densities, their Green potentials
and derivatives of either are taken over $\Hp$.
For $Z=(X,Y)$ and $Z'=(X',b)$ in $\Hp$ we
recall that the Green function of $-\Delta$ with zero boundary
condition is given by
\[
 G_H(Z,Z')=\frac1{4\pi}\log\left(1+\frac{4Yb}{|Z-Z'|^2}\right).
\]
In using this formula we shall often have a good bound on the
absolute impulse of the vorticity. Let us see what estimate for
the energy this gives. We include also the estimates for $Gg/Y$
and $u[g]$ that we shall need later.

\begin{lemma}\label{reflected}
For any signed density $g$ we have
\begin{equation}\label{energybound}
               E(g)\le C\norm{Yg}_1\norm{g}_2 .
\end{equation}
In addition
\[
 \frac{G_H(Z,Z')}{Y}\le\frac C{|Z-Z'|},\qquad
 \left\|\frac{Gg}{Y}\right\|_\infty+\norm{u[g]}_\infty
             \le C\norm{g}_1^{1/2}\norm{g}_\infty^{1/2}
\]
whenever the corresponding right hand sides are finite. If $g=0$ for $|Z|>R$, then
\[
       |Gg(Z)|\le \frac{CY}{|Z|^2}\norm{Yg}_1,\qquad |Z|\ge2R .
\]
\end{lemma}
\begin{proof}
Consider first $g$ of compact support and denote also by $g$ its
odd extension. In estimating the energy by Plancherel's formula we
have to divide $|\widehat g(\xi)|^2$ by $|\xi|^2$. For small $\xi$
we use that
\[
 |\widehat g(\xi)|=
 2\left|\int_{\Hp}e^{-iX\xi_X}\sin(Y\xi_Y)g(X,Y)\dd X\dd Y\right|
             \le 2|\xi_Y|\norm{Yg}_1,\qquad \xi=(\xi_X,\xi_Y).
\]
Thus, separating the integral at $|\xi|=a$ and taking
$a^2=\norm{g}_2/\norm{Yg}_1$ if $g\ne0$, we find
\[
 E(g)\le C\int_{\R^2}\frac{|\widehat g|^2}{|\xi|^2}\dd\xi
       \le C\left(a^2\norm{Yg}_1^2+a^{-2}\norm{g}_2^2\right)
       \le C\norm{Yg}_1\norm{g}_2 .
\]
Applying this to $|g|$ restricted to increasing balls we get finiteness
of the energy of $|g|$ in the general case, and hence we can pass to
the limit also for $g$. The same truncation gives
$\norm{\nabla Gg}_2^2=2E(g)$, since \eqref{energybound} applied
to differences makes the gradients of the truncated potentials
a Cauchy sequence in $L^2$.

Writing $r=|Z-Z'|$ we have $b\le Y+r$, so that
$4\pi G_H\le\log(1+4Y(Y+r)/r^2)=2\log(1+2Y/r)\le4Y/r$.
Since also $|\nabla_ZG_H|\le C/r$ it suffices to observe that
\[
 \int_{\Hp}\frac{|g(Z')|}{r}\dd Z'
       \le 2\pi a\norm{g}_\infty+\frac1a\norm{g}_1
\]
for any $a>0$, as we see integrating separately in $r<a$ and $r>a$.
Minimizing in $a$ we obtain the second estimate. For $|Z|\ge2R$,
$|Z'|\le R$ we use instead $G_H\le CYb/r^2\le4CYb/|Z|^2$.
\end{proof}

Denote by $\Gamma$ the part of $\pa\calP$ in $\Hp$, by
$\nu$ its exterior unit normal and by $\ell$ arclength on $\Gamma$.
By \cite[(1.6) and Proposition~1.1]{DMW} the horizontal sections
of $\calP$ are centered intervals. We write $(-a(b),a(b))$ for
the section at height $b$, taking $a(b)=0$ if it is empty.
Since $-\Delta\Psi_S=S$ and $\Psi_S$ vanishes on the arc and on
the axis, the strong minimum principle gives $\Psi_S>0$ in $\calP$.
In the connected exterior $\Hp\setminus\overline{\calP}$ the function
$\Psi_S$ is harmonic and $\Psi_S/Y\to-W_S$ uniformly at infinity
by Lemma~\ref{reflected}. Applying the maximum principle first
in large half disks and then the strong maximum principle gives
$\Psi_S<0$ throughout the exterior. On the open arc we have
\[
 q=-\pa_\nu\Psi_S>0
\]
by \cite[(1.11)]{DMW}. Moreover, by \cite[(4.13)]{DMW},
$0\le 1-a(b)\le Cb/\log(e/b)$ for small $b>0$. Since
$\Psi_S(\pm a(b),b)=0$, continuity of $\nabla GS$ gives
\[
 W_S=\int_0^1 (GS)_Y(\pm a(b),tb)\dd t
       \longrightarrow (GS)_Y(\pm1,0)\qquad(b\downarrow0).
\]

A normal displacement $H$ of $\Gamma$ changes the impulse to
first order by $\int_\Gamma YH\dd\ell$. In particular this
integral is zero for $H=\nu_1$, the displacement corresponding
to a horizontal translation. To exclude this variation choose
$\chi\in C_c^\infty(\Hp)$ odd in $X$ with
\[
                    \int_\Gamma\chi\nu_1\dd\ell\ne0 .
\]
For instance, take a nonnegative function supported near a point
of the arc where $\nu_1>0$, positive at this point, and subtract
its reflection in $X=0$. We impose the additional condition
$\int_\Gamma\chi H\dd\ell=0$.

\begin{lemma}\label{arcgap}
There exists $0<\theta=\theta(S,\chi)<1$ such that
\begin{equation}\label{patchgap}
 \int_{\Gamma^2} G_H(P,P')H(P)H(P')\dd\ell_P\dd\ell_{P'}
              \le (1-\theta)\int_\Gamma qH^2\dd\ell
\end{equation}
for all $H\in L^2(\Gamma,q\dd\ell)$ such that
$\int_\Gamma YH\dd\ell=\int_\Gamma\chi H\dd\ell=0$.
\end{lemma}
\begin{proof}
Let $G_\Gamma H$ be the restriction to $\Gamma$ of the Green
potential of $H\dd\ell$. With the notation
\[
 z=\sqrt q\,H,\qquad
 Az=z-\frac1{\sqrt q}\,G_\Gamma\left(\frac z{\sqrt q}\right)
\]
we have to show that $\langle Az,z\rangle\ge\theta\norm{z}_2^2$
in $L^2(\Gamma,\dd\ell)$ under the two conditions of the lemma.
In the notation of \cite[(1.11)--(1.13)]{DMW} we have $q=-q_f$.
By \cite[Proposition~4.2]{DMW}, $A$ is the identity minus a compact
self-adjoint operator and preserves parity in $X$. Both constraints
are continuous in $z$. Indeed $\chi$ is supported away from the
ends and, writing $\xi=-\log Y$ near either end, we have
$Y^2\dd\ell/q\le Ce^{-2\xi}\dd\xi/\xi$ by
\cite[(4.12), (4.16)--(4.17) and (4.20)]{DMW}.

For even $z$ the condition is $\langle z,Y/\sqrt q\rangle=0$.
This is precisely the fixed-impulse subspace of
\cite[\S\,8.2, (8.5)]{DMW}, where it is proved that
\[
             \langle Az,z\rangle\ge\frac1{300}\norm z_2^2 .
\]
To see how the impulse enters, the variation by dilations
$z_0=\sqrt q\,Z\cdot\nu$ satisfies
\[
 Az_0=-W_SY/\sqrt q,\qquad
 \langle Az_0,z_0\rangle=-3W_S I(S)<0
\]
by \cite[(5.15)--(5.17)]{DMW}. Thus the constraint removes this
negative direction by imposing $\langle Az_0,z\rangle=0$.

For odd $z$ the form is nonnegative with kernel spanned by
$\sqrt q\,\nu_1$, by \cite[Corollary~5.2]{DMW}. Put
\[
 e=\frac{\sqrt q\,\nu_1}{\norm{\sqrt q\,\nu_1}_2},
 \qquad b=\frac{\chi}{\sqrt q}.
\]
By compactness there is $\gamma_o>0$ such that
$\langle Av,v\rangle\ge\gamma_o\norm v_2^2$ for odd $v\perp e$.
Our condition is $z\perp b$, where $\langle b,e\rangle\ne0$.
Subtracting the projection of $e$ on $b$ in $\langle z,e\rangle$
and applying Cauchy--Schwarz we get
\[
 \norm{z-\langle z,e\rangle e}_2^2
   =\norm z_2^2-|\langle z,e\rangle|^2
   \ge\frac{|\langle b,e\rangle|^2}{\norm b_2^2}\norm z_2^2 .
\]
Since $Ae=0$, the odd estimate follows. Adding the two estimates
gives \eqref{patchgap} with
\[
 \theta=\min\left\{\frac1{300},
             \gamma_o\frac{|\langle b,e\rangle|^2}{\norm b_2^2}\right\}.
\]
\end{proof}

\subsection{Contact estimates and convergence on the free arc}

We shall need a lower bound for $|\Psi_S|$ near $(1,0)$ and
$(-1,0)$, where its gradient vanishes. For instance near $(1,0)$,
since $\Psi_S(a(Y),Y)=0$, it would be convenient to estimate
$-(\Psi_S)_X$ from below. Notice that this derivative is itself
zero on $Y=0$. We can afford to lose a factor $Y$ in this estimate,
as we see from the second part of the next lemma.

\begin{lemma}\label{contact}
For $A$ sufficiently large and all small $h>0$ the two rectangles
\[
           \mathcal C_h^\pm=\{(X,Y):0<Y<h,\ |X\mp1|<Ah\}
\]
contain the part of $\Gamma$ with $0<Y<h$, and
\begin{equation}\label{contactvelocity}
          -(\Psi_S)_X(X,Y)\ge cY\log(1/h)
                \qquad\hbox{in }\mathcal C_h^+ .
\end{equation}
For $g$ supported in either rectangle we have, writing
$M(Y)=\int_\R|g(X,Y)|\dd X$,
\begin{equation}\label{schur}
 E(g)\le C\int_0^h YM(Y)^2\dd Y,\qquad
 \int Y|g|\le Ch\left(\int_0^h YM(Y)^2\dd Y\right)^{1/2}.
\end{equation}
\end{lemma}
\begin{proof}
We take $A$ larger than the constant in $1-a(b)\le Cb$ for
small $b$, which gives the first assertion. Integrating
$\pa_X G_H=-\pa_{X'}G_H$ in $X'$ and using that for
$X>0$ the right end of each nonempty section is closer to $Z=(X,Y)$
than the left end we get, with $a=a(b)$,
\begin{align*}
 -(\Psi_S)_X(Z)
  &=\int_0^\infty\big[G_H(Z,(a,b))-G_H(Z,(-a,b))\big]\dd b\\
  &\ge\int_{C_1h}^{b_0}\big[G_H(Z,(a,b))-G_H(Z,(-a,b))\big]\dd b .
\end{align*}
Here we take $C_1\ge2$ fixed and $b_0$ small. The reason for
restricting the heights in this manner is that for
$Z\in\mathcal C_h^+$ and $C_1h<b<b_0$ we have simultaneously
\[
    |X-a|\le Ah+Cb\le C'b,\qquad X+a\ge1,\qquad 0<Y/b<1/2 .
\]
Hence $4\pi$ times the last integrand is at least
$\log(1+cY/b)-4Yb\ge c'Y/b$ on making $b_0$ smaller if
necessary. This proves \eqref{contactvelocity} and we have
the corresponding estimate at the other end by symmetry.

For \eqref{schur} observe that $2\pi G_H(Z,Z')$ is bounded
by its value $\log((Y+b)/|Y-b|)$ at $X=X'$. We can thus do
the integrals in $X,X'$ first, obtaining
\[
 4\pi E(g)\le\int_0^h\int_0^h
          \log\frac{Y+b}{|Y-b|}M(Y)M(b)\dd b\dd Y .
\]
Use $2M(Y)M(b)\le(Y/b)M(Y)^2+(b/Y)M(b)^2$. The two terms
give the same integral and on putting $b=tY$ we get
\[
 4\pi E(g)\le\int_0^h YM(Y)^2
            \left(\int_0^{h/Y}\log\frac{1+t}{|1-t|}\,\frac{\dd t}t\right)\dd Y .
\]
The inner integral is bounded even with $+\infty$ in place of
$h/Y$. The estimate for the impulse follows at once by applying
Cauchy--Schwarz to $\int_0^h YM(Y)\dd Y$.
\end{proof}

We shall have to compute the limit of the energy of vorticities
concentrating on $\Gamma$. To allow for the vanishing of $q$
at the ends let us first describe the coordinates we use on
a compact subarc $\Gamma_0$. Write $P(\ell)$ for its arclength
parametrization and choose a smooth unit vector field $e(\ell)$
transverse to the arc. For instance we can approximate its
continuous exterior normal. Solve
$\Psi_S(P(\ell)+r e(\ell))=z$ for $r=r(\ell,z)$ near $r=0$.
For $\rho>0$ sufficiently small the points
\[
      Z=P(\ell)+r(\ell,z)e(\ell),\qquad |z|<\rho ,
\]
form what we call a collar of $\Gamma_0$. This parametrization
is one-to-one by local invertibility and compactness of the
simple arc. Writing $\dd Z=J(\ell,z)\dd\ell\dd z$, we have
\[
    J(\ell,0)=\frac{|\nu\cdot e|}{|\nabla\Psi_S\cdot e|}
                    =\frac1{q(\ell)} .
\]

Let $0\le\chi_h\le1$ be a smooth cutoff, one in a neighborhood
of $\Gamma\cap\{Y\ge2h\}$ and zero for $Y<h$, supported in
the interior of such a collar, for each small $h>0$. As long
as $h$ is fixed we can allow concentration in $z$ provided we
have an $L^2$ bound in $\ell$ after integrating in $z$. We
shall use the following observation here and again in
Section~\ref{sec:smooth-coercivity}.

\begin{lemma}\label{regulararc}
Suppose $v_n\dd Z\rightharpoonup H\dd\ell$ as measures locally
in $\Hp$, with $H\in L^2(\Gamma,q\dd\ell)$, and that on each
collar over a compact subarc, $|z|<\rho$, we have
\begin{equation}\label{projection}
 M_n(\ell)=\int_{-\rho}^\rho|v_n(\ell,z)|J(\ell,z)\dd z,\qquad
                   \int M_n(\ell)^2\dd\ell\le C .
\end{equation}
The constant may depend on the collar. If
\begin{equation}\label{cuterror}
 \lim_{h\downarrow0}\limsup_{n\to\infty}
       \left[E((1-\chi_h)v_n)+\int Y(1-\chi_h)|v_n|\right]=0,
\end{equation}
then
\[
 I(v_n)\to\int_\Gamma YH\dd\ell,\qquad
 2E(v_n)\to\int_{\Gamma^2}G_H(P,P')H(P)H(P')\dd\ell_P\dd\ell_{P'} .
\]
\end{lemma}
\begin{proof}
For a moment keep $h$ fixed and replace $v_n$ by $\chi_hv_n$,
$H$ by $\chi_hH$. We can pass to the limit in the impulse
by the hypothesis of weak convergence. For the energy, since
$\int|\chi_hv_n|\le\int M_n\le C_h$, this can also be done for
any continuous kernel on the closed collar by approximating it
uniformly by sums of products of functions of $Z$ and of $Z'$.

Let us see how small an error we make by cutting off $G_H$ near
the diagonal. On the support of $\chi_h$ we have for $|Z-Z'|<\delta$
\[
 |\ell-\ell'|\le C_h\delta,\qquad
 G_H(Z,Z')\le C_h\log\frac e{|\ell-\ell'|}.
\]
Thus we can integrate first in $z,z'$. Extending $M_n$ by zero
outside the interval parametrizing $\Gamma_0$, the error in
the double integral over $|Z-Z'|<\delta$ is bounded by
\[
 C_h\int_{|r|\le C_h\delta}\log\frac e{|r|}
       \int M_n(\ell)M_n(\ell+r)\dd\ell\dd r
 \le C_h\norm{M_n}_2^2\delta\log\frac e\delta .
\]
For the integral on $\Gamma_0$ we have the very same estimate
with $|H|$ in place of $M_n$. This proves the two limits for
fixed $h$.

We now let $h\to0$. On the arc, $\chi_hH\to H$ in
$L^2(\Gamma,q\dd\ell)$, where both expressions are continuous
by the proof of Lemma~\ref{arcgap}. In the half-plane
it suffices to use \eqref{cuterror} and the triangle inequality
for $\sqrt E$.
\end{proof}

We now apply this result to multiples of $f-S$. The constant
$2$ in the estimate of the density comes from the observation
in Section~\ref{sec:sketch}. To see this, take an integrable
function $w$ on the line, $|w|\le B$, $B>0$,
and let $m_+$ and $m_-$ denote the integrals of $|w|$ on the
positive and negative half-lines. For any $a>0$ we have
\[
 \int_0^\infty z|w|\dd z\ge a m_+
            -B\int_0^a(a-z)\dd z=a m_+-\tfrac12 Ba^2 .
\]
Maximizing in $a$ and adding the corresponding inequality on
the negative half-line we obtain
\[
            m_+^2+m_-^2\le2B\int_\R|z|\,|w|\dd z .
\]
Thus $(\int|w|)^2$ is bounded by four times $B\int|z|\,|w|$.
For $(\int w)^2$ we can replace four by two if $w$ has one
sign for $z<0$ and the opposite sign for $z>0$, since then
$(\int w)^2=(m_+-m_-)^2\le m_+^2+m_-^2$. This is precisely
what happens for $w=(f-S)J$ in the coordinates of the collar.

\begin{lemma}\label{patchlimit}
Let $0\le f_n\le1$ satisfy $I(f_n)=I(S)$,
$\int_{\Hp}\chi(f_n-S)=0$, and $f_n\to S$ in $L^1(\Hp)$.
Set $g_n=f_n-S$ and suppose
$s_n=\int_{\Hp}|\Psi_S||g_n|>0$. Along a subsequence there is a
function $H$ on $\Gamma$ with
\[
 \int_\Gamma qH^2\dd\ell\le2,\qquad
 \int_\Gamma YH\dd\ell=\int_\Gamma\chi H\dd\ell=0
\]
such that
\[
 \lim_{n\to\infty}\frac{E(g_n)}{s_n}
 =\frac12\int_{\Gamma^2}G_H(P,P')H(P)H(P')\,
                              \dd\ell_P\dd\ell_{P'} .
\]
\end{lemma}

\begin{proof}
As the quotient on the left is $E(v_n)$ for $v_n=g_n/\sqrt{s_n}$,
we wish to apply Lemma~\ref{regulararc} to $v_n$. Observe
first that $s_n\to0$. Indeed by Lemma~\ref{reflected} and the
equality of the impulses of the positive and negative parts of
$g_n$, we have
\[
 s_n\le C\int Y|g_n|=2C\int_{\calP}Y(1-f_n)
                   \le C'\norm{f_n-S}_1 .
\]
In particular $\int_{\{|\Psi_S|\ge\delta\}}|v_n|\le\sqrt{s_n}/\delta$
for every $\delta>0$.

On a collar of $\Gamma_0$ let us estimate $M_n$ in
\eqref{projection} together with the integral
\[
             H_{n,\rho}(\ell)=\int_{-\rho}^\rho v_n J\dd z
\]
obtained by omitting the absolute value. Apply the inequalities
preceding the lemma, for fixed $\ell$, with
$B=B_\rho(\ell)=\max_{|z|\le\rho}J(\ell,z)$ and $w=g_nJ$ extended
by zero outside $(-\rho,\rho)$. Since $g_n\le0$ where $z>0$ and
$g_n\ge0$ where $z<0$, we get
\[
 \max\left\{\frac{H_{n,\rho}^2}{2B_\rho},
             \frac{M_n^2}{4B_\rho}\right\}\le \frac1{s_n}\int_{-\rho}^\rho
                                    |z|\,|g_n|J\dd z .
\]
The integral in $\ell$ of the right hand side is at most one
by the definition of $s_n$. This gives the required bound on $M_n$
and, in view of the estimate off the arc, a bound for
$\int|v_n|$ on every compact subset of $\Hp$. Taking a single subsequence on a compact exhaustion of $\Hp$,
we may therefore assume that $v_n\dd Z$ converge
weakly as measures on compact subsets to a measure on $\Gamma$.

To identify this measure let $\varphi$ be continuous with compact
support in the interior of $\Gamma_0$, and extend it to the
collar by setting $\varphi(\ell,z)=\varphi(\ell)$ for
$|z|\le\rho/2$ and multiplying by a cutoff between zero and one which vanishes
near $|z|=\rho$. Then
\[
 \left|\int_{\Hp} v_n\varphi\dd Z
       -\int_{\Gamma_0}H_{n,\rho}\varphi\dd\ell\right|
       \le\norm{\varphi}_\infty\int_{\{|\Psi_S|\ge\rho/2\}}|v_n|=o(1).
\]
It follows from the $L^2$ bound above that the limiting measure
has density $H\in L^2_{\rm loc}(\Gamma)$ with respect to arclength
and $H_{n,\rho}\rightharpoonup H$ in $L^2(\Gamma_0)$ for each
small $\rho$. In particular
\[
         \int_{\Gamma_0}\frac{H^2}{B_\rho}\dd\ell
      \le\liminf_n\int_{\Gamma_0}\frac{H_{n,\rho}^2}{B_\rho}\dd\ell
      \le2 .
\]
Letting first $\rho\downarrow0$, so that $B_\rho\to1/q$ uniformly
on $\Gamma_0$, and then $\Gamma_0$ increase to $\Gamma$, gives
the desired estimate for $H$.

We may pass to the limit directly in $\int\chi v_n=0$. To do so
in $\int Yv_n=0$ and also in the energy it remains to verify
\eqref{cuterror}. In $\mathcal C_{2h}^+$ we have
\[
 |\Psi_S(X,Y)|=\left|\int_{a(Y)}^X(\Psi_S)_X(s,Y)\dd s\right|
                  \ge cY\log(1/h)|X-a(Y)|
\]
by \eqref{contactvelocity}. Let $M(Y)$ be the integral of $|g_n|$ on the section of this
rectangle at height $Y$. Taking the first moment about $a(Y)$
we have
\[
 \begin{aligned}
 \int_0^{2h}YM(Y)^2\dd Y
 &\le4\int_{\mathcal C_{2h}^+}Y|X-a(Y)|\,|g_n|\\
 &\le\frac C{\log(1/h)}\int_{\mathcal C_{2h}^+}|\Psi_S|\,|g_n|
 \le\frac{Cs_n}{\log(1/h)} .
 \end{aligned}
\]
Dividing by $s_n$ we can use \eqref{schur} for the restriction
of $(1-\chi_h)v_n$ to this rectangle. Thus its energy is at most
$C/\log(1/h)$ and its absolute impulse at most $Ch/\sqrt{\log(1/h)}$.
The same estimates hold in $\mathcal C_{2h}^-$.

Let now $D$ denote the part of $\supp(1-\chi_h)$ outside these
rectangles. We use here that $|\Psi_S|/Y$ is bounded away from
zero on $D$. Indeed at infinity it has limit $W_S$ by
Lemma~\ref{reflected} and on $Y=0$ it extends continuously
with value $|u_1[S](X,0)-W_S|$. This value is zero only at
$X=\pm1$ since $u_1[S](1,0)=W_S$ and
\[
       u_1[S](X,0)=\frac1\pi\int_0^\infty
          \int_{-a(b)}^{a(b)}\frac b{(X-X')^2+b^2}\dd X'\dd b
\]
is strictly decreasing in $|X|$, as is seen doing the inner
integration. The remaining zeros of $\Psi_S$ in $\Hp$ are
excluded by the choice of $\chi_h$.

It follows that $\int_D Y|v_n|\le C_h\int|\Psi_S|\,|v_n|
=C_h\sqrt{s_n}$. Applying \eqref{energybound} we get
\[
 E(\one_D(1-\chi_h)v_n)
       \le C_h\sqrt{s_n}\,\norm{v_n}_2
       =C_h\norm{g_n}_2\le C_h\norm{g_n}_1^{1/2}\to0 .
\]
Adding the bounds for the impulse and using the triangle inequality
for $\sqrt E$ on the three pieces gives \eqref{cuterror} and
completes the proof by Lemma~\ref{regulararc}.
\end{proof}

We can now apply \eqref{patchgap} to $H$. Notice that the
factor $1/2$ in the formula for the limiting energy is just
what we need to compensate for the factor $2$ in the estimate of
$\int_\Gamma qH^2\dd\ell$.

\begin{proposition}\label{patchbound}
There are $d,\kappa>0$ such that for $0\le f\le1$ with
\[
        I(f)=I(S),\qquad \int_{\Hp}\chi(f-S)=0,\qquad \norm{f-S}_1<d
\]
we have
\[
            E(S)-E(f)\ge\kappa\int_{\Hp}|\Psi_S|\,|f-S| .
\]
\end{proposition}
\begin{proof}
Fix any $0<\kappa<\theta(S,\chi)$ with $\theta$ as in
\eqref{patchgap}. We seek $d=d(S,\chi,\kappa)$, independently
of $\eta$.
If no such $d$ exists, there are $f_n\to S$ in $L^1$ satisfying
the two constraints for which, in the notation of
Lemma~\ref{patchlimit},
\[
            s_n-E(g_n)=E(S)-E(f_n)<\kappa s_n .
\]
In particular $s_n>0$ since otherwise $f_n=S$ almost everywhere.
Dividing by $s_n$ and passing to the subsequence given by the lemma
we get
\[
 \begin{aligned}
 1-\kappa\le\lim_n\frac{E(g_n)}{s_n}
 &=\frac12\int_{\Gamma^2}G_H(P,P')H(P)H(P')\dd\ell_P\dd\ell_{P'}\\
 &\le\frac{1-\theta}2\int_\Gamma qH^2\dd\ell\le1-\theta ,
 \end{aligned}
\]
a contradiction.
\end{proof}

\section{The smooth translating core}\label{sec:core}

The derivative of the horizontal velocity of $S$ on the axis
becomes infinite at $(-1,0)$. We would like to keep a large
part of this derivative on smoothing out the patch, leaving at
the same time a disk about the new stagnation point in which to
put the marker. We shall find the radius of this disk and compute
the strain up to an error which tends to zero.

\subsection{A variational construction of the regularization}

Let $Q$ denote the vorticity of a wave translating with speed $W$ and
$\Psi=GQ-WY$ its stream function in the moving frame. In the relation
$Q=F_\eta(\Psi-\eta)$ of \eqref{profile} we have introduced the
translation by $\eta$ so that $Q$ vanishes near the axis. Inverting
this relation where $Q>0$ we get
\[
 GQ-WY=\eta+\frac{\eta}{\sqrt{-\log Q}} .
\]
Thus we can obtain $W$ as a Lagrange multiplier for the impulse if
we maximize, near $S$,
\[
 \mathcal H_\eta(f)=E(f)-\eta\int_{\Hp}(f+C(f)),\qquad
 C(s)=\int_0^s\frac{\dd t}{\sqrt{-\log t}},\quad 0\le s\le1 .
\]
Notice that we can use $S$ itself in the comparison since $C(1)$ is
finite, while $C'(1^-)=+\infty$ will imply that a maximizer is
strictly less than one a.e. We have $C'(0)=0$ and
\[
 C''(s)=\frac{1}{2s(-\log s)^{3/2}}\ge c>0,\quad 0<s<1,\qquad
 C''(0^+)=+\infty .
\]
We record an elementary identity which we shall use again in
Section~\ref{sec:smooth-coercivity}. Let $P$ be the primitive
of $F_\eta$ which vanishes at zero. Then
\begin{equation}\label{duality}
 P(z)=\max_{0\le s\le1}\{zs-\eta C(s)\}
     =zF_\eta(z)-\eta C(F_\eta(z)),\qquad z\in\R .
\end{equation}
Indeed, for $z\le0$ the maximum is zero, attained only at $s=0$.
For $z>0$ the unique maximum is attained at the solution of
$\eta C'(s)=z$, that is, at $s=F_\eta(z)$. The value there has
derivative $F_\eta(z)$ with respect to $z$ and tends to zero
as $z\downarrow0$. This proves \eqref{duality}.

\begin{proposition}\label{regularization}
For all small $\eta>0$ there are $W_\eta>0$ and $Q_\eta\ge0$ such that
\[
         Q_\eta=F_\eta(GQ_\eta-W_\eta Y-\eta),\qquad I(Q_\eta)=I(S) .
\]
Here $F_\eta$ is given by \eqref{profile}. At each height $Q_\eta$ is
even in $X$ and nonincreasing in $|X|$. Its odd extension in $Y$ is
smooth, supported in a fixed ball, and $Q_\eta=0$ for $0<Y<c\eta$. We
have
\[
           \norm{Q_\eta-S}_1\to0,\qquad W_\eta\to W_S
                  \quad\hbox{as }\eta\to0 .
\]
\end{proposition}
\begin{proof}
Let us first restrict the maximization to a half ball $B^+$
about the origin. We take it large enough to contain
$\overline{\calP}\cap\Hp$, with $\int_{B^+}Y>I(S)$ and
$GS/Y<W_S/4$ near the circular boundary and outside $B^+$,
see Lemma~\ref{reflected}. We shall see that for small $\eta$
the maximizer vanishes near this boundary.

For $d$ as in Proposition~\ref{patchbound} we maximize $\mathcal H_\eta$
among functions even in $X$, zero outside $B^+$, with
\[
  0\le f\le1,\qquad I(f)=I(S),\qquad \norm{f-S}_1\le d/2 .
\]
This class contains $S$ and is closed under weak star convergence
in $L^\infty(B^+)$. Indeed for the last condition just observe that
\[
                 \norm{f-S}_1=|\calP|+\int_{B^+}f-2\int_{\calP}f .
\]
If $f$ is a weak star limit of a maximizing sequence $f_j$ then
$Gf_j\to Gf$ in $L^2(B^+)$ by square integrability of $G_H$ in
$B^+\times B^+$. Thus $E(f_j)\to E(f)$, while by convexity
$\int C(f)\le\liminf_j\int C(f_j)$. This gives a maximizer $f$.

We may rearrange $f$ symmetrically in $X$ at each height $Y$.
Indeed, in doing this we preserve $I(f)$ and $\int(f+C(f))$
and can only increase $\int_{\calP}f$, since the horizontal
sections of $\calP$ are intervals centered at zero. Also
$E(f)$ can only increase, as we see applying the one dimensional
rearrangement inequality for each pair of heights $Y,Y'$, since
$G_H$ is decreasing in $|X-X'|$. We denote the maximizer so
obtained by $Q_\eta$.

We can dispense first with the restriction on $\norm{f-S}_1$ in
taking small variations of $Q_\eta$. In fact $Q_\eta$ and $S$
are even in $X$, so that $\int\chi(Q_\eta-S)=0$. Applying
Proposition~\ref{patchbound} and using $\mathcal H_\eta(Q_\eta)\ge
\mathcal H_\eta(S)$ we obtain
\[
 \begin{aligned}
 \kappa\int|\Psi_S|\,|Q_\eta-S|
 &\le E(S)-E(Q_\eta)\\
 &\le\eta\int_{B^+}(S+C(S)-Q_\eta-C(Q_\eta))
 \le\eta|\calP|(1+C(1)).
 \end{aligned}
\]
In particular, for any $\delta>0$,
\[
 \norm{Q_\eta-S}_1\le C\eta/\delta+
                  |\{Z\in B^+:|\Psi_S(Z)|\le\delta\}| .
\]
The last set decreases to $\Gamma\cap B^+$ as $\delta\downarrow0$.
Taking for instance $\delta=\sqrt\eta$ we see that
$\norm{Q_\eta-S}_1\to0$, and hence $\norm{Q_\eta-S}_1<d/2$ for $\eta$
small.

We claim that $Q_\eta$ also maximizes
\[
           \int_{B^+}\big[(GQ_\eta-\eta)g-\eta C(g)\big]
\]
among all even $g$ on $B^+$ with $0\le g\le1$ and $I(g)=I(S)$.
In fact, for any such $g$ extended by zero, $Q_\eta+t(g-Q_\eta)$
is admissible in the original problem for $t>0$ small. By
convexity of $C$,
\begin{align*}
 0&\ge\frac{\mathcal H_\eta(Q_\eta+t(g-Q_\eta))-
                   \mathcal H_\eta(Q_\eta)}{t}\\
  &\ge\int_{B^+}\big[(GQ_\eta-\eta)(g-Q_\eta)
              -\eta(C(g)-C(Q_\eta))\big]+t E(g-Q_\eta).
\end{align*}
Since $E(g-Q_\eta)\ge0$ this proves the claim without having
to differentiate $C$ at points where $Q_\eta$ might equal one.

In this last maximization we can subtract $WY$ from $GQ_\eta$
for any $W$, since the impulse is prescribed. By \eqref{duality}
the unique pointwise maximum is attained at
\[
                    g_W=\one_{B^+} F_\eta(GQ_\eta-WY-\eta).
\]
It suffices then to choose $W=W_\eta$ so that $I(g_W)=I(S)$.
This we can do since $I(g_W)$ is continuous and nonincreasing
with limits $\int_{B^+}Y>I(S)$ and zero as $W\to-\infty$ and
$W\to+\infty$, respectively, by dominated convergence. Thus,
writing $\Psi_\eta=GQ_\eta-W_\eta Y$, we have
\begin{equation}\label{constitutive}
                  Q_\eta=F_\eta(\Psi_\eta-\eta)
                        \qquad\hbox{in } B^+ .
\end{equation}

To see that $W_\eta\to W_S$ take a ball about an interior point
of $\Gamma$ so small that $Y\ge c>0$ and $|GS/Y-W_S|<\delta/2$
throughout the ball, for a given $\delta>0$. By
Lemma~\ref{reflected} we have there for all small $\eta$
\[
           W_S-3\delta/4<GQ_\eta/Y<W_S+3\delta/4 .
\]
If $W_\eta\ge W_S+\delta$ then
$Q_\eta=0$ throughout the ball. If $W_\eta\le W_S-\delta$ then
$\Psi_\eta-\eta\ge c\delta/4-\eta$ there, so $Q_\eta$ is uniformly
close to one for $\eta$ small. Neither is possible, since
$Q_\eta\to S$ in $L^1$ and both parts of the ball separated
by $\Gamma$ have positive area. Hence $W_\eta\to W_S$.

By the choice of $B^+$ we now have $GQ_\eta/Y<W_\eta$
near and beyond its circular boundary for $\eta$ small. Thus \eqref{constitutive} holds in
all of $\Hp$. Since $|\Psi_\eta|\le CY$ uniformly, we also have $Q_\eta=0$
for $0<Y<c\eta$. Elliptic regularity applied to \eqref{constitutive}
gives smoothness through $\Psi_\eta=\eta$ since $F_\eta$ is flat at zero,
and we may extend $Q_\eta$ smoothly by odd reflection across the axis.
Finally, the vorticity so obtained travels with velocity $W_\eta e_1$,
since by \eqref{constitutive}
\[
 (u[Q_\eta]-W_\eta e_1)\cdot\nabla Q_\eta
 =F_\eta'(\Psi_\eta-\eta)\nabla^\perp\Psi_\eta\cdot\nabla\Psi_\eta=0 .
\]
\end{proof}

\subsection{The logarithmic strain at the rear saddle}

We shall use the fact that each horizontal section of the
vorticity contributes a Poisson integral to the velocity on the axis. Indeed, if
$p_b(x)=b/(\pi(x^2+b^2))$ then
\[
 u_1[Q_\eta](X,0)=\int_0^\infty\int_\R
                p_b(X-X')Q_\eta(X',b)\dd X'\dd b .
\]
Suppose first we have the patch $S$ in place of $Q_\eta$. The
inner integral is then over $(-a(b),a(b))$ and in differentiating
we get just two terms, one from either end. We shall see that
it is the term at $-a(b)$ that gives the logarithm in the following
estimate.

\begin{lemma}\label{rear}
For all small $\eta>0$ there is exactly one $x_{r,\eta}<0$ such that
$u_1[Q_\eta](x_{r,\eta},0)=W_\eta$, and $x_{r,\eta}\to-1$. We have
\begin{equation}\label{patchintro}
      \pa_Xu_1[S](-1-d,0)=\frac1\pi\log\frac1d+O(1)
                  \qquad\hbox{as }d\to0^+ .
\end{equation}
\end{lemma}
\begin{proof}
For $a,b>0$ we have
\[
 \frac{\pa}{\pa X}\int_{-a}^a\frac{b\dd X'}{(X-X')^2+b^2}
 =\frac{b}{(X+a)^2+b^2}-\frac{b}{(X-a)^2+b^2}>0
                   \quad(X<0).
\]
Thus $u_1[S](X,0)$ is strictly increasing on the negative axis.
For $Q_\eta$ we just write $Q_\eta=\int_0^1\one_{\{Q_\eta>s\}}\dd s$
and use the same formula at each level, since the nonempty
sections of $\{Q_\eta>s\}$ are centered intervals. Recalling that
$u_1[S](-1,0)=W_S$ and that by Proposition~\ref{regularization}
and Lemma~\ref{reflected} the velocities converge uniformly,
we get for $0<d<1$ fixed and all small $\eta$
\[
       u_1[Q_\eta](-1-d,0)<W_\eta<u_1[Q_\eta](-1+d,0) ,
\]
which proves the assertion concerning $x_{r,\eta}$.

At $X=-1-d$ we have $|X-a(b)|\ge1$ and, for $b$ small,
$X+a(b)=-d-\ell(b)$ where $\ell(b)=1-a(b)$. Thus for $b_0>0$
small and fixed,
\[
 \pi\pa_Xu_1[S](-1-d,0)
      =\int_0^{b_0}\frac{b\dd b}{(d+\ell(b))^2+b^2}+O(1)
\]
since heights larger than $b_0$ give a bounded contribution.
By
\cite[(4.13)]{DMW} we have $b\ge c\ell(b)\log(e/\ell(b))$. Using
$\ell(b)\le Cb$ in the logarithm we get $0\le\ell(b)\le Cb/\log(e/b)$.
For $b<2d$ the integral
in question is bounded by $\int_0^{2d} b/(d^2+b^2)\dd b=\frac12\log5$,
and for $2d<b<b_0$
\[
 0\le\frac1b-\frac{b}{b^2+(d+\ell(b))^2}
     \le\frac{(d+\ell(b))^2}{b^3}
     \le C\left(\frac{d^2}{b^3}+\frac1{b\log^2(e/b)}\right).
\]
As the integral on the right stays bounded, we get \eqref{patchintro}.
\end{proof}

If in the above calculation we replace the patch by $Q_\eta$,
how much do we change the integral over $b>h$? Since
$|p_b'|\le C/b^2$, the change is at most $Ch^{-2}\norm{Q_\eta-S}_1$.
Already this proves that $\pa_Xu_1[Q_\eta](x_{r,\eta},0)\to\infty$.
Indeed each horizontal section gives a nonnegative contribution.
For fixed $h>0$ the contribution from $b\ge h$ converges, by
Proposition~\ref{regularization} and Lemma~\ref{rear}, to that
of $S$ at $(-1,0)$ from these heights. By the calculation above
with $d=0$ the latter is $\pi^{-1}\log(1/h)+O(1)$ as $h\downarrow0$.
This qualitative conclusion suffices for Theorem~\ref{prescribed}.

To determine the strain more precisely we let $h$ go to zero
with $\eta$. We then need a rate in Proposition~\ref{regularization}.
Very rough estimates will suffice.

\begin{lemma}\label{coarsecore}
For $Q_\eta$ as in Proposition~\ref{regularization} we have
\[
       \norm{Q_\eta-S}_1\le C\eta^{1/4},\qquad
       |W_\eta-W_S|+|x_{r,\eta}+1|\le C\eta^{1/8}.
\]
\end{lemma}
\begin{proof}
Write $g=Q_\eta-S$. We have seen that $\int|\Psi_S|\,|g|\le C\eta$.
We first estimate the area where the weight is small. For $h>0$
small we claim
\[
          |\{Z\in B^+:|\Psi_S(Z)|\le h^2\}|\le Ch .
\]
The strip $Y<h$ in $B^+$ has already this bound. For $Y\ge h$,
in the two rectangles of Lemma~\ref{contact} taken of small
fixed size, we have $|(\Psi_S)_X|\ge cY$, by
\eqref{contactvelocity}. At each height the length in either
rectangle is then at most $Ch^2/Y\le Ch$. Near the rest of the
arc we get an area of order $h^2$ using $\Psi_S$ as a coordinate.
Elsewhere $|\Psi_S|\ge cY$ so the set in question is empty for
$Y\ge h$. This proves the claim. In particular with $h=\eta^{1/4}$
we get
\[
       \norm{g}_1\le Ch+\frac1{h^2}\int|\Psi_S|\,|g|
                    \le C(h+\eta/h^2)\le Ch .
\]
By Lemma~\ref{reflected}, since $|g|\le1$,
\begin{equation}\label{coarsefield}
             \norm{Gg/Y}_\infty+\norm{u[g]}_\infty\le C\eta^{1/8}.
\end{equation}

Write $e_\eta$ for the left hand side in \eqref{coarsefield}.
We claim that $|W_\eta-W_S|\le e_\eta+C\sqrt\eta$. In fact if
$s=|W_\eta-W_S|-e_\eta>0$, then
\[
   \frac{\Psi_\eta}Y-\frac{\Psi_S}Y=\frac{Gg}Y-(W_\eta-W_S)
\]
has the sign of $W_S-W_\eta$ and absolute value at least $s$.
In a fixed neighborhood of an interior point of $\Gamma$ we may
use $\Psi_S/Y$ as a coordinate, with $Y$ bounded away from zero.
For $s\ge C\eta$, with $C$ large, \eqref{constitutive} gives
\[
 \begin{array}{@{}l@{\quad}l@{\ \Rightarrow\ }l@{\quad}l@{}}
 W_\eta>W_S,\quad&s/4<\Psi_S/Y<s/2 &
      \Psi_\eta/Y\le-s/2, & S=1,\quad Q_\eta=0,\\
 W_\eta<W_S,\quad&-s/2<\Psi_S/Y<-s/4 &
      \Psi_\eta/Y\ge s/2, & S=0,\quad Q_\eta\ge e^{-1}.
 \end{array}
\]
In either case $|g|\ge e^{-1}$ and $|\Psi_S|\ge cs$ on a strip
of area at least $cs$, since $s\to0$. Hence
\[
              cs^2\le\int|\Psi_S|\,|g|\le C\eta ,
\]
as desired. For $s<C\eta$ the claim is immediate.

Finally, near $-1$ the difference quotients of $u_1[S](X,0)$ are
bounded below by a positive constant, as we see by retaining just a
fixed interval of positive heights in the proof of Lemma~\ref{rear}.
Since $u_1[Q_\eta](x_{r,\eta},0)=W_\eta$ we obtain
\[
 c|x_{r,\eta}+1|\le |u_1[S](x_{r,\eta},0)-W_S|
                 \le e_\eta+|W_\eta-W_S|\le C\eta^{1/8}.
\]
\end{proof}

For $h=\eta^{1/8}$ the error $Ch^{-2}\norm{Q_\eta-S}_1$ is now
bounded. The strain due just to $b>h$ is already large, of
order $\log(1/\eta)$. We shall use it to locate the ends of the
intervals at the lower heights, which give a substantial part of
the strain themselves.

\begin{proposition}\label{rearscale}
Let $Q_\eta$ be the core of Proposition~\ref{regularization}
and let $z_{r,\eta}=(x_{r,\eta},0)$ be the rear stagnation point
given by Lemma~\ref{rear}. As $\eta\downarrow0$, we have
\begin{align}
 \lambda_{r,\eta}:=\pa_X u_1[Q_\eta](z_{r,\eta})
  &=\frac{1}{2\pi}\bigl(\log(1/\eta)+\log\log(e/\eta)\bigr)+O(1),
  \label{rearstrain}\\
 \operatorname{dist}(z_{r,\eta},\supp Q_\eta)
  &\asymp \sqrt{\frac{\eta}{\log(e/\eta)}}.
  \label{distance}
\end{align}
\end{proposition}

\begin{proof}
Let us write $L=\log(e/\eta)$, $R=\sqrt{\eta/L}$, and use $x$
for the coordinate on the axis. Put
\[
 D_x(b)=\int_\R p_b'(x-X')Q_\eta(X',b)\dd X',\qquad
 D(b)=D_{x_{r,\eta}}(b).
\]
The formula in the proof of Lemma~\ref{rear} gives
\[
     0\le D_x(b)\le\frac1{\pi b}\quad(x<0),\qquad
     \lambda_{r,\eta}=\int_0^\infty D(b)\dd b.
\]
We want to see that in computing this last integral we can use
$1/(\pi b)$ from $R$ to a small fixed $b_0$, making only a bounded
error.

\smallskip
\noindent{\it The contribution of the patch away from the axis.}
We take a height $h$ such that
\[
          b_*=\eta^{1/8}\le h\le\eta^{1/10}.
\]
For $b\ge h$ we shall make two replacements, first $Q_\eta$ by
$S$, then $x$ by $-1$. Since $\norm{p_b'}_\infty\le C/b^2$ and
$\norm{p_b''}_1\le C/b^2$, we have
\[
 \left|\int_h^\infty D_x(b)\dd b-
       \int_h^\infty\int_\R p_b'(-1-X')S(X',b)\dd X'\dd b\right|
   \le C\left(\frac{\norm{Q_\eta-S}_1}{h^2}+\frac{|x+1|}{h}\right).
\]
For $|x-x_{r,\eta}|\le2h$ this is bounded by Lemma~\ref{coarsecore}.
Notice that for $x=x_{r,\eta}$ and $h=\eta^{1/10}$ it even goes
to zero. We shall use this fact in computing the constant term.

At $x=-1$ the computation for $S$ in Lemma~\ref{rear} applies
with $d=0$ since we integrate only above $h$. In fact, uniformly
for $|x+1|\le Ch$ and $h<b<b_0$,
\[
 0\le\frac1b-\frac b{(x+a(b))^2+b^2}
   \le C\left(\frac{h^2}{b^3}+\frac1{b\log^2(e/b)}\right).
\]
The integral of the right hand side is bounded and the opposite
endpoint contributes $O(b)$. Consequently, uniformly for $|x-x_{r,\eta}|\le2h$,
\begin{equation}\label{highband}
          \int_h^{b_0}D_x(b)\dd b=\frac1\pi\log\frac1h+O(1).
\end{equation}
Since $D_x\ge0$ this gives
\[
  \pa_Xu_1[Q_\eta](x,0)\ge cL\quad
                  \hbox{for } |x-x_{r,\eta}|\le2h .
\]

\smallskip
\noindent{\it The contribution of the heights $R\le b\le h$.}
Let us see how the preceding estimate on the axis determines
the location of the vorticity at height $b$. We use here that
\begin{equation}\label{vertical}
 \Psi_\eta(x,b)=b\bigl(u_1[Q_\eta](x,0)-W_\eta\bigr)+O(b^2)
\end{equation}
uniformly in $x$ and $\eta$. In fact setting $Z'=(x,0)+bZ$ in the
Green integral we have
\begin{align*}
 &\Psi_\eta(x,b)-b\pa_Y\Psi_\eta(x,0)\\
 &\quad=b^2\int_{\Hp}\big[G_H((0,1),Z)-\pa_YG_H((0,0),Z)\big]\,
                              Q_\eta((x,0)+bZ)\dd Z .
\end{align*}
Both terms in brackets are integrable near the origin and near
$(0,1)$. Their difference is $O(|Z|^{-3})$ for $|Z|>2$ since the
quadratic term in the expansion of $G_H((0,Y),Z)$ at $Y=0$ vanishes
by oddness. This proves \eqref{vertical} using just
the bound $0\le Q_\eta\le1$.

Writing for the moment $x_r=x_{r,\eta}$, we thus have for $0<d\le2h$
\begin{align*}
 \pm\Psi_\eta(x_r\pm d,b)
    &= b\int_0^d\pa_Xu_1[Q_\eta](x_r\pm s,0)\dd s+O(b^2)\\
    &\ge cbLd-Cb^2 ,
\end{align*}
where we used $u_1[Q_\eta](x_r,0)=W_\eta$. To absorb the term $Cb^2$
we take $d$ larger than a suitable multiple of $b/L$. To have
$bLd\ge\eta$ it suffices to take $d\ge R$, since $b\ge R$ and
$LR^2=\eta$. Let then
\[
                 d_b=K(R+b/L)
\]
with $K$ fixed large, so that $d_b\le2h$ for $\eta$ small and
$cbLd_b-Cb^2\ge2bRL$. By \eqref{constitutive},
\[
 Q_\eta(x_r-d_b,b)=0,\qquad
 Q_\eta(x_r+d_b,b)\ge F_\eta(bRL)=e^{-(R/b)^2}.
\]
In particular at $b=R$ we have found a point of the support within
distance $CR$ of $z_{r,\eta}$.

Thus for $0<s<e^{-(R/b)^2}$ we make an error of at most $d_b$ in
replacing the left endpoint of the section of $\{Q_\eta>s\}$ by
$x_r$. The right endpoint is at distance at least $1/2$ from $x_r$
at every level for which the section is nonempty. Integrating the
formula in Lemma~\ref{rear} over the above range of $s$ we get
\begin{align*}
 D(b)&\ge e^{-(R/b)^2}\frac b{\pi(b^2+d_b^2)}-Cb ,\\
 0\le\frac1{\pi b}-D(b)
 &\le\frac1{\pi b}\left(1-\frac{e^{-(R/b)^2}}{1+d_b^2/b^2}\right)+Cb
 \le C\left(\frac{R^2}{b^3}+\frac1{bL^2}+b\right).
\end{align*}
Upon integration between $R$ and $h$ the last bound gives at most
$C(1+L^{-2}\log(h/R)+h^2)$.

\smallskip
\noindent{\it The contribution of the heights $b<R$.}
We show that $Q_\eta=0$ in a disk of radius $cR$ about $z_{r,\eta}$.
Since $\Psi_\eta$ and its gradient vanish at this point, for
$r=|z-z_{r,\eta}|<1$ we have
\[
 |\nabla\Psi_\eta(z)|\le C\left(r+r\int_{2r}^{C_0}\frac{\dd s}s\right)
       \le Cr\log(e/r),\qquad |\Psi_\eta(z)|\le Cr^2\log(e/r).
\]
Here $C_0$ exceeds the diameter of a ball containing both points
and the support. The first estimate follows on integrating $|K|$
within $2r$ of either point and using $|DK(Z)|\le C/|Z|^2$ in
the rest of the integral, and the second by integration along a
radius. As $R^2\log(e/R)\le C\eta$, we obtain $\Psi_\eta<\eta$
for $r<cR$ with $c$ small and fixed, proving
\eqref{distance}.

We can now integrate all the way down to $b=0$, since for $b<cR/2$
the support at height $b$ lies in $|X'-x_r|\ge cR/2$. Indeed,
using the derivative of the Poisson kernel in this range and the
bound $D(b)\le1/(\pi b)$ above $cR/2$, we have
\[
 \int_0^R D(b)\dd b\le
 C\int_0^{cR/2}\int_{cR/2}^\infty\frac b{s^3}\dd s\dd b
             +\frac1\pi\int_{cR/2}^R\frac{\dd b}b\le C .
\]
Taking $h=b_*$ in \eqref{highband} and adding the contributions
from the three intervals, we conclude that
\[
 \lambda_{r,\eta}
 =\frac1\pi\left(\log\frac{b_*}R+\log\frac1{b_*}\right)+O(1)
 =\frac1{2\pi}\left(\log\frac1\eta+\log L\right)+O(1),
\]
since the part above $b_0$ is bounded independently of $\eta$.
\end{proof}

\subsection{The profile at the vacuum scale}

The preceding proof leaves undetermined a bounded term in the
strain. To compute it we have to look at the vorticity at distances
of order $R$ from the stagnation point, where the quadratic term
in the stream function is of order $\lambda_{r,\eta}R^2$ and hence
comparable to $\eta$.

\begin{corollary}\label{rescaledcore}
Write $L=\log(e/\eta)$, $R=\sqrt{\eta/L}$ and $Z=(\xi,\zeta)$, $\zeta\ge0$. Then
\begin{equation}\label{microprofile}
 Q_\eta(z_{r,\eta}+RZ)\longrightarrow
 F_1\!\left(\frac{\xi\zeta}{2\pi}-1\right)
\end{equation}
locally uniformly. In particular,
\[
 \operatorname{dist}(z_{r,\eta},\supp Q_\eta)
   =\sqrt{\frac{2\eta}{\lambda_{r,\eta}}}\left(1+O(L^{-1})\right)
   =2\sqrt\pi\,R\left(1-\frac{\log L}{2L}+O(L^{-1})\right).
\]
For $h>0$ denote by $P_S(h)$ the contribution to the strain of
$S$ at $(-1,0)$ from heights $b\ge h$, and by $C_S$ its finite
part, that is,
\begin{align*}
 P_S(h)&=\frac{1}{\pi}\int_{b\ge h,\ a(b)>0} b
   \left(\frac1{(1-a(b))^2+b^2}
         -\frac1{(1+a(b))^2+b^2}\right)\dd b,\\
 C_S&=\lim_{h\downarrow0}\left(P_S(h)-\frac1\pi\log\frac1h\right).
\end{align*}
The limit is finite and
\begin{equation}\label{finitepart}
 \lambda_{r,\eta}=\frac1\pi\log\frac1R+C_S
  -\frac{1}{2\pi}\int_0^1\log\!\left(2\pi\bigl(1+(-\log s)^{-1/2}\bigr)\right)\dd s
  +o(1).
\end{equation}
\end{corollary}

\begin{proof}
Fix $M\ge1$. We first estimate the error in replacing the
velocity on the axis by its linear approximation for
$|x-x_{r,\eta}|\le MR$. For heights $b<R$ we have the bound $R$
for the corresponding velocity at either point, since $\norm{p_b}_1=1$,
and the bound $\int_0^R D(b)\dd b\le C$ for its derivative at
$x_{r,\eta}$. For $b>R$ we use $\norm{p_b''}_1\le C/b^2$. Thus
\begin{align*}
 &|u_1[Q_\eta](x,0)-W_\eta-\lambda_{r,\eta}(x-x_{r,\eta})|\\
 &\qquad\le 2R+CMR+CM^2R^2\int_R^\infty\frac{\dd b}{b^2}\le C_MR.
\end{align*}
Applying \eqref{vertical} at $(x,b)=(x_{r,\eta}+R\xi,R\zeta)$
we obtain for $|Z|\le M$,
\begin{equation}\label{microstream}
 \Psi_\eta(z_{r,\eta}+RZ)=\lambda_{r,\eta}R^2\xi\zeta+O_M(R^2).
\end{equation}
Dividing by $\eta=R^2L$ and recalling \eqref{rearstrain} gives
\[
 Q_\eta(z_{r,\eta}+RZ)
 =F_1\left(\frac{\lambda_{r,\eta}}L\xi\zeta-1+O_M(L^{-1})\right)
 \longrightarrow F_1\left(\frac{\xi\zeta}{2\pi}-1\right)
\]
uniformly on the half disk, since $F_\eta(\eta s)=F_1(s)$.

For the distance to the support we can use directly the fact
that $\Psi_\eta=\eta$ at the nearest point of the boundary.
This is also the maximum on the corresponding semicircle.
A larger value would, by continuity, give a point of positive
vorticity at a smaller distance. Thus,
putting $\rho R=\operatorname{dist}(z_{r,\eta},\supp Q_\eta)$
and taking $M$ larger than the upper bound for $\rho$ in
\eqref{distance}, we get
\begin{align*}
 \eta&=\max_{|Z|=\rho,\ \zeta\ge0}\Psi_\eta(z_{r,\eta}+RZ)
       =\tfrac12\lambda_{r,\eta}R^2\rho^2+O(R^2),\\
 R\rho&=\sqrt{\frac{2\eta}{\lambda_{r,\eta}}}\left(1+O(L^{-1})\right),
\end{align*}
where we used that the maximum of $\xi\zeta$ on this semicircle is
$\rho^2/2$. Substituting $2\pi\lambda_{r,\eta}=L+\log L+O(1)$ gives
the second expression for the distance.

Let us finally compute the contribution of the limiting profile
to the strain. We retain only the heights $0<b<MR$ and make the
same dilation as in \eqref{microstream}. Then
\begin{align*}
 \int_0^{MR}D(b)\dd b
 &=\int_0^M\int_\R\frac{2\xi\zeta}{\pi(\xi^2+\zeta^2)^2}
       Q_\eta(z_{r,\eta}+RZ)\dd\xi\dd\zeta\\
 &\longrightarrow J(M):=\int_0^M\int_\R\frac{2\xi\zeta}{\pi(\xi^2+\zeta^2)^2}
          F_1\left(\frac{\xi\zeta}{2\pi}-1\right)\dd\xi\dd\zeta .
\end{align*}
This follows by dominated convergence since all these vorticities
vanish in $|Z|<c$ and the kernel is integrable in the rest of the
infinite strip.
Once again it is convenient to integrate over the levels. For
$0<s<1$ the part where $F_1$ in this integral exceeds $s$ is given
by $\xi\zeta>A(s)$, where $A(s)=2\pi(1+(-\log s)^{-1/2})$.
Integrating in $\xi$ from $A(s)/\zeta$ to infinity we obtain
\[
 J(M)=\frac1\pi\int_0^1\int_0^M
     \frac{\zeta^3}{A(s)^2+\zeta^4}\dd\zeta\dd s
      =\frac1{4\pi}\int_0^1\log\left(1+\frac{M^4}{A(s)^2}\right)\dd s .
\]
To estimate what is left above $MR$ take $h_*=\eta^{1/10}$ in
the proof of Proposition~\ref{rearscale}. From the comparison
with $S$ above $h_*$ and the estimate of $D$ below this height we
obtain
\begin{align*}
 \left|\int_{h_*}^\infty D(b)\dd b-P_S(h_*)\right|
 &\le C\left(\frac{\norm{Q_\eta-S}_1}{h_*^2}
                  +\frac{|x_{r,\eta}+1|}{h_*}\right)=o(1),\\
 \left|\int_{MR}^{h_*} D(b)\dd b-\frac1\pi\log\frac{h_*}{MR}\right|
 &\le C\int_{MR}^{h_*}\left(\frac{R^2}{b^3}+\frac1{bL^2}+b\right)\dd b\\
 &\le CM^{-2}+o(1).
\end{align*}
Here $P_S(h_*)=\pi^{-1}\log(1/h_*)+C_S+o(1)$ since for $d=0$ the two
errors in Lemma~\ref{rear} are $O(1/(b\log^2(e/b)))$ and $O(b)$,
both integrable at zero. Adding these expressions we have
\[
 \lambda_{r,\eta}-\frac1\pi\log\frac1R
      = C_S+J(M)-\frac1\pi\log M+O(M^{-2})+o(1).
\]
For $M\ge1$ we have
$|\log(A(s)^{-2}+M^{-4})|\le 2\log A(s)+\log 2$.
Since $\log A$ is integrable, dominated convergence gives
$J(M)-\pi^{-1}\log M\to-(2\pi)^{-1}\int_0^1\log A(s)\dd s$.
We conclude \eqref{finitepart} by letting first
$\eta\to0$ and then $M\to\infty$.
\end{proof}

\section{Coercivity and modulation for the smooth core}\label{sec:smooth-coercivity}

Let $f,m$ be the vorticities transported from $Q_\eta,\eps M$
respectively, for the initial condition \eqref{data}. In estimating
$f$ by the energy we encounter the difficulty that, although we took
$I(Q_\eta)=I(S)$, in general $I(f)$ will differ from $I(S)$. Indeed
conservation of impulse gives
\[
             I(f)-I(S)=\eps I(M)-I(m).
\]
If we expand the energy--Casimir functional $\mathcal H_\eta$ about
$Q_\eta$, the term of first order contributed by the change of
impulse is $W_\eta(I(f)-I(S))$. To eliminate it we vary the
speed so that the wave has the same impulse as $f$. Both to
find this wave and to estimate its distance from $f$ we use
Arnol'd's method with the impulse constraint, see
\cite{Arnold,Norbury,Burton,AC}.

\subsection{Coercivity of the linearized problem}

Put $b_\eta=F_\eta'(\Psi_\eta-\eta)$. Differentiating
$\eta C'(F_\eta(s))=s$ at $s=\Psi_\eta-\eta>0$ we find
$\eta C''(Q_\eta)=1/b_\eta$. Hence the second variation of
$-\mathcal H_\eta$ at $Q_\eta$ in a bounded direction $v$ compactly
supported in $\{Q_\eta>0\}$ is
\[
 \int\frac{v^2}{b_\eta}-\int vGv .
\]
Here and below we integrate $v^2/b_\eta$ over $\{b_\eta>0\}$.
Recall that the weight in Lemma~\ref{arcgap} is
$q=-\pa_\nu\Psi_S$. We shall see that, locally in $\Hp$,
$b_\eta\dd Z$ converges to $\dd\ell/q$ on $\Gamma$.

There is another part of the boundary to consider. Just above
the segment $-1<X<1$, $Y=0$, the smooth vorticity goes from
zero to nearly one. Thus $b_\eta$ concentrates also along this
segment. To use Lemma~\ref{arcgap} we must show that the part
of $v$ near the segment contributes little to $\int vGv$.

\begin{lemma}\label{smoothgap}
There exists $0<\kappa_1<1$ such that for all sufficiently small
$\eta$ and every $v$ vanishing where $b_\eta=0$, with
$\int v^2/b_\eta<\infty$ and $\int Yv=\int\chi v=0$, we have
\[
 \int vGv\le (1-\kappa_1)\int\frac{v^2}{b_\eta}.
\]
\end{lemma}
\begin{proof}
Take $\int v_\eta^2/b_\eta=1$, with $v_\eta$ as in the lemma. We
shall prove that along a subsequence realizing the upper limit
of $\int v_\eta Gv_\eta$ we have
\[
               \lim_{\eta\to0}\int v_\eta Gv_\eta\le1-\theta ,
\]
where $\theta$ is as in \eqref{patchgap}.

Consider a collar of a compact subarc $\Gamma_0$ as in
Lemma~\ref{regulararc}, with coordinates $(\ell,z)$,
$z=\Psi_S$, $|z|<\rho$, $\dd Z=J(\ell,z)\dd\ell\dd z$. By
Proposition~\ref{regularization} and Lemma~\ref{reflected}
we have $\Psi_\eta\to\Psi_S$ in $C^1$ on this collar. In particular
$\pa_z\Psi_\eta=1+o(1)$ and we can make the change of variable
$\Psi_\eta(\ell,z)-\eta=\eta s$, say $z=z(\ell,s)$. Since
$F_\eta(\eta s)=F_1(s)$ we have for $\varphi$ continuous on the
closed collar
\begin{align*}
 \int_{-\rho}^{\rho} b_\eta\varphi J\dd z
  &=\int_0^{(\Psi_\eta(\ell,\rho)-\eta)/\eta}
     F_1'(s)\,\frac{\varphi J}{\pa_z\Psi_\eta}
                          (\ell,z(\ell,s))\dd s\\
  &\longrightarrow\varphi(\ell,0)J(\ell,0)
                   =\frac{\varphi(\ell,0)}{q(\ell)}
\end{align*}
uniformly in $\ell$. Indeed $\int_0^\infty F_1'(s)\dd s=1$
and for any fixed $L$ the upper limit exceeds $L$ for all $\ell$
and $\eta$ small. On $[0,L]$ we have $z(\ell,s)\to0$ uniformly,
and the integral over $s>L$ is at most
$C\norm{\varphi}_\infty(1-F_1(L))$ in absolute value.

Since $b_\eta=O(\eta^2)$ on compact subsets of
$\Hp\setminus\Gamma$ by \eqref{profile}, we have for any
$\varphi\in C_c(\Hp)$
\[
 \left|\int v_\eta\varphi\right|^2
       \le\int b_\eta\varphi^2
       \longrightarrow\int_\Gamma\frac{\varphi^2}{q}\dd\ell .
\]
Applying the same inequality to $|v_\eta|$ we obtain a local
bound on the total variation of $v_\eta\dd Z$ and hence, after
passing to a subsequence, weak convergence locally in $\Hp$. The limit defines on the restrictions
of $\varphi$ to $\Gamma$ a linear functional of norm at most one
in $L^2(\Gamma,\dd\ell/q)$. By density we can represent it in this
space by a function which we write as $qH$. We have thus obtained,
locally in $\Hp$,
\[
       v_\eta\dd Z\rightharpoonup H\dd\ell,\qquad
       \int_\Gamma qH^2\dd\ell\le1,\qquad
       \int_\Gamma\chi H\dd\ell=0 ,
\]
the last equality since $\chi$ has compact support in $\Hp$.
Moreover on each of the above collars
\[
 \int_{\Gamma_0}\left(\int_{-\rho}^{\rho}|v_\eta|J\dd z\right)^2
                  \dd\ell
 \le\left(\sup_\ell\int_{-\rho}^{\rho}b_\eta J\dd z\right)
                  \int_{\Hp}\frac{v_\eta^2}{b_\eta}\le C .
\]
This proves \eqref{projection}. To verify \eqref{cuterror}
let us see how much of $b_\eta$ we can have near the axis. At
the ends of the arc we shall integrate first in $X$ and on the
remaining part of the axis first in $Y$.

Consider the rectangle $\mathcal C_h^+$ of Lemma~\ref{contact}. In the
proof of \eqref{contactvelocity} it
sufficed to integrate in $C_1h<b<b_0$ to get the lower bound
$cY\log(1/h)$ for $-(\Psi_S)_X$. At these heights
$|\pa_XG_H|\le C_hY$, so replacing $S$ by $Q_\eta$ costs
at most $C_hY\norm{S-Q_\eta}_1$. All other heights give a
nonnegative contribution, as is seen by writing $Q_\eta(\cdot,b)$
as a positive superposition of characteristic functions of
centered intervals. Thus, taking first $h$ small and then $\eta$
small depending on $h$, we get by symmetry
\[
    \mp(\Psi_\eta)_X\ge cY\log(1/h)\qquad\hbox{in }\mathcal C_h^\pm .
\]
On each horizontal section $J_Y$ of either rectangle, $Q_\eta$
is monotone and $(Q_\eta)_X=b_\eta(\Psi_\eta)_X$. Hence
\[
   cY\log(1/h)\int_{J_Y} b_\eta\dd X
              \le\int_{J_Y}|(Q_\eta)_X|\dd X\le1 .
\]
For $g=\one_{\mathcal C_h^\pm}v_\eta$ we get by
\eqref{schur} and Cauchy--Schwarz on $J_Y$
\begin{align*}
 E(g)+h^{-2}\left(\int Y|g|\right)^2
 &\le C\int_0^hY\left(\int_{J_Y}|v_\eta|\dd X\right)^2\dd Y\\
 &\le\frac C{\log(1/h)}\int_{\mathcal C_h^\pm}\frac{v_\eta^2}{b_\eta}
 \le\frac C{\log(1/h)} .
\end{align*}

Elsewhere on the axis we use the uniform convergence
$(\Psi_\eta)_Y\to u_1[S]-W_S$. Indeed $u_1[S](X,0)$ is decreasing in
$|X|$ and equals $W_S$ at $|X|=1$, so that, with $A$ as in
Lemma~\ref{contact}, we have for $0<Y<r<h$
\[
 (\Psi_\eta)_Y\ge c_h>0\quad (|X|\le1-Ah),\qquad
 (\Psi_\eta)_Y\le-c_h\quad (|X|\ge1+Ah),
\]
provided we take first $r$ small depending on $h$ and then
$\eta$ small. In the second region $v_\eta=0$ since $\Psi_\eta<0$,
while in the first we get, integrating now in $Y$,
\[
       c_h\int_0^r b_\eta(X,Y)\dd Y\le Q_\eta(X,r)\le1 .
\]
Let $g$ denote this time the restriction of $v_\eta$ to the
first region, extended by zero. As before, by Cauchy--Schwarz,
\[
 N_\eta(X)=\int_0^r|g(X,Y)|\dd Y,\qquad
 \norm{N_\eta}_2^2\le\frac1{c_h}\int_{\Hp}\frac{g^2}{b_\eta}
                 \le\frac1{c_h}.
\]
We have $\int Y|g|\le r\int N_\eta\le C_hr$ and by Young's
inequality
\begin{align*}
 E(g)&\le C\int_{\R^2}N_\eta(X)N_\eta(X')
       \log\left(1+\frac{4r^2}{(X-X')^2}\right)\dd X\dd X'\\
     &\le C r\norm{N_\eta}_2^2\le C_h r ,
\end{align*}
since $\norm{\log(1+4r^2/X^2)}_{L^1(\R)}
=r\norm{\log(1+4/X^2)}_{L^1(\R)}<\infty$.

The corner and strip estimates hold also for $|v_\eta|$,
since the proofs used absolute values throughout. By positivity of
$G_H$ they therefore apply to the restriction of $(1-\chi_h)v_\eta$
to any subset of the corresponding region.
Applying these estimates with rectangles of height $3h$,
we are left with a part of $\supp((1-\chi_h)v_\eta)$ contained
in a fixed compact subset of $\Hp$ where $|\Psi_S|\ge c_{h,r}>0$.
On this compact set $b_\eta=O_{h,r}(\eta^2)$. By our normalization
the $L^2$ norm of $v_\eta$ on the same set is $O_{h,r}(\eta)$.
Estimating the mixed terms by Cauchy--Schwarz and letting
$\eta\to0$, then $r\to0$, we get
\[
 \limsup_{\eta\to0}\left\{ E((1-\chi_h)v_\eta)
   +h^{-2}\left(\int Y|(1-\chi_h)v_\eta|\right)^2\right\}
                        \le\frac C{\log(1/h)}.
\]
This gives \eqref{cuterror} as $h\to0$. In particular
$\int_\Gamma YH\dd\ell=\lim_{\eta\to0}I(v_\eta)=0$ by
Lemma~\ref{regulararc}. Applying the same lemma to the
energy and recalling that $\int_\Gamma\chi H\dd\ell=0$ we get
by \eqref{patchgap}
\[
\lim_{\eta\to0}\int v_\eta Gv_\eta
  =\int_{\Gamma^2}G_H(P,P')H(P)H(P')\dd\ell_P\dd\ell_{P'}
  \le (1-\theta)\int_\Gamma qH^2\dd\ell\le1-\theta .
\]
This proves the lemma with $\kappa_1=\theta/2$.
\end{proof}

\subsection{Varying the impulse}

Fix $\eta>0$ sufficiently small and write
\[
 Q=Q_\eta,\qquad \Psi=\Psi_\eta,\qquad W=W_\eta,\qquad I_*=I(Q).
\]
We vary the impulse keeping $F_\eta$ and the shift $\eta$ fixed.
We work with even functions of $X$ to satisfy the condition
involving $\chi$ in Lemma~\ref{smoothgap}.

\begin{proposition}\label{waves}
There exists a $C^1$ curve $I\mapsto(Q_I,W_I)$ defined near $I_*$,
with $(Q_{I_*},W_{I_*})=(Q,W)$ and $I(Q_I)=I$.
The functions $Q_I$ are smooth, even in $X$, supported in a fixed
ball and satisfy
\[
 \Psi_I=GQ_I-W_IY,\qquad Q_I=F_\eta(\Psi_I-\eta).
\]
Moreover
\begin{equation}\label{branch}
 |W_I-W|+\norm{Q_I-Q}_1+\norm{Q_I-Q}_2\le C|I-I_*|.
\end{equation}
\end{proposition}
\begin{proof}
In the half ball $B^+$ of Proposition~\ref{regularization}
consider the equations
\[
 Q'-F_\eta(GQ'-W'Y-\eta)=0,\qquad I(Q')=I ,
\]
with $Q'\in C^\alpha(\overline{B^+})$, $0<\alpha<1$, even in $X$
and extended by zero outside $B^+$. The map on the left is
$C^1$ since $F_\eta$ is smooth, and its derivative at $(Q,W)$ is
\[
 (v,w)\longmapsto\left(v-b_\eta Gv+w b_\eta Y,\ \int Yv\right).
\]
This is a compact perturbation of the identity. Indeed the
terms in $w$ and the impulse have finite rank, and $G$ is compact
by the embedding of $W^{2,2}$ into $C^\alpha$. Here we use
$\norm{Gv}_{W^{2,2}}\le C\norm{v}_2$ on a disk containing
$\overline{B^+}$, by odd reflection, the interior estimate on a
larger disk and local square integrability of the logarithm.

By the Fredholm alternative it suffices to consider the kernel
\[
             v=b_\eta(Gv-wY),\qquad \int Yv=0 .
\]
We have $v=0$ wherever $b_\eta=0$ and $\int v^2/b_\eta<\infty$
by the first equation. Multiplying it by $v/b_\eta$ on
$\{b_\eta>0\}$ and using Lemma~\ref{smoothgap}, since
$\int\chi v=0$ by parity, we obtain
\[
 \int\frac{v^2}{b_\eta}=\int vGv-w\int Yv
                  \le(1-\kappa_1)\int\frac{v^2}{b_\eta}.
\]
Hence $v=0$ and also $w=0$ since
$Yb_\eta\not\equiv0$.
The implicit function theorem now gives the curve in $B^+$,
with \eqref{branch} a consequence of its $C^1$ dependence on $I$.

It remains to see that $Q_I$ extended by zero solves the equation
everywhere. Taking the radius of $B^+$ large to begin with, we
have $GQ/Y<W/4$ near the circular boundary and outside. There
Lemma~\ref{reflected} gives
\[
 \frac{\Psi_I}{Y}\le \frac W4-W_I+
       C\norm{Q_I-Q}_1^{1/2}\norm{Q_I-Q}_\infty^{1/2}\le-\frac{W_I}2
\]
for $I$ close to $I_*$. Also $|\Psi_I|\le CY<\eta$ for $Y$ small.
The equation thus holds in $\Hp$ and $Q_I$ vanishes in a strip
along $Y=0$. Smoothness follows by elliptic regularity.
\end{proof}

\subsection{The relative energy}

Let us come back to \eqref{duality}. The vorticity $Q_I$
is the maximizing $s$ for $z=\Psi_I-\eta$. How much do we lose
if we replace it by an integrable function $f$ with $0\le f\le1$
and $I(f)=I$, for $I$ near $I_*$? Denote the integral of the
difference by
\[
 \calB_I(f)=\int\big[P(\Psi_I-\eta)-(\Psi_I-\eta)f+\eta C(f)\big].
\]
Write $h=f-Q_I$, $\mathcal H=\mathcal H_\eta$ and
$\calD_I(f)=\mathcal H(Q_I)-\mathcal H(f)$. For an integrable $0\le f\le1$ of finite impulse, even before
imposing $I(f)=I$, expansion of the quadratic energy gives
\[
 \calB_I(f)=\calD_I(f)+E(h)+W_I\big(I(f)-I\big).
\]
Thus for our choice $I=I(f)$,
\begin{equation}\label{energyidentity}
 \calB_I(f)=\eta\int[C(f)-C(Q_I)]-\int(GQ_I-\eta)h
             =\calD_I(f)+E(h).
\end{equation}
There is a useful distinction here between points inside and
outside the wave. We have $\eta C'(Q_I)=\Psi_I-\eta$ where
$Q_I>0$ and $C'(Q_I)=0$ elsewhere. Hence
\[
 \calB_I(f)=\eta\int\big[C(f)-C(Q_I)-C'(Q_I)h\big]
           +\int_{\{Q_I=0\}}(\eta-\Psi_I)f .
\]
The first term controls $\norm{h}_2^2$ since $C''$ is bounded below
by a positive number. The second gives us, for instance,
$\int_{\{\Psi_I\le\eta/2\}}f\le 2\calB_I(f)/\eta$. We need
both estimates with $\calD_I(f)$ on the right, and for this we
have to see how much is lost in subtracting $E(h)$ from
$\calB_I(f)$.

\begin{lemma}\label{coercivity}
There are $\delta,\kappa_2>0$ such that for $f$ as above with
$|I-I_*|+\norm{f-Q_I}_1<\delta$ and $\int\chi f=0$ we have
\begin{equation}\label{deficit}
 \calD_I(f)=\calB_I(f)-E(f-Q_I)\ge\kappa_2\calB_I(f).
\end{equation}
In particular
\[
 \norm{f-Q_I}_1+\norm{f-Q_I}_2+\norm{\nabla G(f-Q_I)}_2
 \le C\sqrt{\calD_I(f)} .
\]
\end{lemma}
\begin{proof}
Take $R$ large so that $B_R^+$ contains the supports of
$\chi,Q_I$ and $GQ_I/Y\le W_I/2$ outside, uniformly for $I$
near $I_*$, by Lemma~\ref{reflected}. Since $h=f$ and
$\eta-\Psi_I\ge\eta+W_IY/2$ there, we have
\begin{equation}\label{tail}
 \norm{h}_2^2+\int_{\Hp\setminus B_R^+}(1+Y)|h|
                       \le C\calB_I(f).
\end{equation}
On the other hand $\calB_I(f)\to0$ uniformly as $\norm{h}_1\to0$.
Indeed $GQ_I$ is uniformly bounded in \eqref{energyidentity}
and
\[
 \int|C(f)-C(Q_I)|
 \le 2|B_R^+|^{1/2}\norm{h}_1^{1/2}+C(1)\norm{h}_1 .
\]
Here we used $|C(a)-C(b)|\le2|a-b|^{1/2}$ in the half ball,
which follows from $C'(s)=(-\log s)^{-1/2}\le(1-s)^{-1/2}$,
and $C(f)\le C(1)f$ outside.

If \eqref{deficit} fails there are $I_n\to I_*$
and $f_n$ satisfying the constraints with
$\norm{f_n-Q_{I_n}}_1\to0$ and
\[
 B_n=\calB_{I_n}(f_n)>0,\qquad
             E(f_n-Q_{I_n})>(1-1/n)B_n .
\]
Thus $t_n=\sqrt{2B_n}\to0$ and, passing to a subsequence,
we have by \eqref{tail}
\[
     v_n=\frac{f_n-Q_{I_n}}{t_n}\rightharpoonup v
                   \quad\hbox{in } L^2(\Hp).
\]
For the part $v_n^{\mathrm{ext}}=\one_{\Hp\setminus B_R^+}v_n$
the same estimate divided by $t_n$ gives, using also
\eqref{energybound},
\[
 \norm{(1+Y)v_n^{\mathrm{ext}}}_1\le C\sqrt{B_n},\qquad
 E(v_n^{\mathrm{ext}})\le C\sqrt{B_n}\norm{v_n}_2=o(1).
\]
The first estimate gives $v=0$ outside $B_R^+$ and allows us to
pass to the limit in the impulse. Indeed $Y\in L^2(B_R^+)$ and
the integral of $Yv_n$ over the complement tends to zero. Thus
$\int Yv=0$. We also have $\int\chi v=0$ since $\int\chi f_n=0$
and $Q_{I_n}$ is even in $X$.

No energy is lost in this passage to the limit. In the half ball
this follows from the square integrability of the Green function
on $B_R^+\times B_R^+$. The second estimate above and
Cauchy--Schwarz dispose of the exterior part and the mixed term.
Consequently
\[
  2E(v)=\lim_n2E(v_n)=\lim_n\frac{E(f_n-Q_{I_n})}{B_n}\ge1.
\]

To contradict Lemma~\ref{smoothgap} it suffices now to prove
\[
             \int_{\{b_\eta>0\}}\frac{v^2}{b_\eta}\le1,
             \qquad v=0\quad\hbox{on }\{b_\eta=0\}.
\]

A formal expansion of $\eta C(f_n)$ about $Q_{I_n}$ gives the
weight $1/b_\eta$ in the limit. But $C''(s)$ tends to infinity
as $s\downarrow0$, precisely the difficulty at the boundary of
the wave. We use \eqref{duality} to make the expansion on the
other side of the identity, where the second derivative is
$P''=F_\eta'$ and is bounded for fixed $\eta$.

Write $z_n=\Psi_{I_n}-\eta$ and take any
$\varphi\in L^2(B_R^+)$, extended by zero. Using \eqref{duality}
at $z_n+t_n\varphi$ with $s=f_n$ and recalling that
$P'(z_n)=Q_{I_n}$ we obtain
\[
 t_n^2\int v_n\varphi\le B_n+\int\big[P(z_n+t_n\varphi)
                          -P(z_n)-t_nQ_{I_n}\varphi\big].
\]
Divide by $B_n=t_n^2/2$. The integrand on the right, after
division, is
\[
       2\varphi^2\int_0^1(1-s)F_\eta'(z_n+st_n\varphi)\dd s.
\]
By Proposition~\ref{waves} we have $z_n\to\Psi_\eta-\eta$
uniformly on $B_R^+$. Thus the integrand tends a.e.\ to
$b_\eta\varphi^2$ and is bounded by
$\norm{F_\eta'}_\infty\varphi^2$. Hence
\[
             2\int v\varphi-\int b_\eta\varphi^2\le1.
\]
We would like to take $\varphi=v/b_\eta$. Taking instead
$\varphi=v/(b_\eta+\sigma)$, $\sigma>0$, gives
\[
 \int\frac{v^2}{b_\eta+\sigma}
 \le\int\frac{b_\eta+2\sigma}{(b_\eta+\sigma)^2}\,v^2\le1 .
\]
In particular $\int_{\{b_\eta=0\}}v^2\le\sigma$. Letting
$\sigma\downarrow0$ we get both assertions by monotone convergence.
Lemma~\ref{smoothgap} now yields the contradiction
\[
  1\le 2E(v)=\int vGv
   \le(1-\kappa_1)\int\frac{v^2}{b_\eta}\le1-\kappa_1 .
\]
This proves \eqref{deficit}.

The remaining estimates follow from \eqref{tail},
$\norm{\nabla Gh}_2^2=2E(h)\le2\calB_I(f)$ and
\[
 \norm{h}_1\le |B_R^+|^{1/2}\norm{h}_2+C\calB_I(f)
            \le C\sqrt{\calB_I(f)}\le C\sqrt{\calD_I(f)}
\]
since $\calB_I(f)$ is small with $\delta$.
\end{proof}

We shall need the derivative of $\mathcal H(Q_I)$ along
the curve of waves. For fixed $\eta$ and $I$ near $I_*$ the
functions $Q_I$ are supported in a common compact set and are
uniformly bounded away from one by their defining equation.
Thus $C'$ is bounded on their range. Moreover $\pa_IQ_I=0$
on $\{Q_I=0\}$ by the flatness of $F_\eta$ at zero. Hence
\begin{equation}\label{slope}
 \frac{\dd}{\dd I}\mathcal H(Q_I)
 =\int\big[GQ_I-\eta C'(Q_I)-\eta\big]\pa_IQ_I
 =W_I\int Y\pa_IQ_I=W_I ,
\end{equation}
since $I(Q_I)=I$.

\subsection{The phase equation}

In applying Lemma~\ref{coercivity} to the evolution we
can arrange that $\int\chi f=0$ by a horizontal translation,
which leaves $I(f)$ unchanged. More precisely, denoting by
$f^{\mathrm{lab}},m^{\mathrm{lab}}$ the vorticities transported from
$Q,\eps M$ respectively in the original coordinates, we write
\[
 f(t,X,Y)=f^{\mathrm{lab}}(t,X+a(t),Y),\qquad
 m(t,X,Y)=m^{\mathrm{lab}}(t,X+a(t),Y).
\]
We determine $a(t)$ from the equation
\[
       0=\int\chi f
        =\int f^{\mathrm{lab}}(t,X,Y)\chi(X-a(t),Y)\dd X\dd Y .
\]
At $t=0$ we take $a=0$ by parity. The derivative in $a$
is $-\int f\chi_X$, which at $t=0$ is nonzero since
\[
  \int Q\chi_X=\int S\chi_X+o(1)
      =\int_\Gamma\chi\nu_1\dd\ell+o(1)
\]
as $\eta\to0$ and $\int_\Gamma\chi\nu_1\dd\ell\ne0$ by the choice
of $\chi$. This defines $a(t)$ for small times by the implicit
function theorem, and testing the transport equation against
$\chi$ in the moving frame gives
\begin{equation}\label{phase}
       a'\int f\chi_X=\int f(u[f]+u[m])\cdot\nabla\chi .
\end{equation}

For any $I$ near $I_*$ the corresponding identity for the wave
is $\int Q_I(u[Q_I]-W_I e_1)\cdot\nabla\chi=0$. Subtracting,
\begin{align}\label{phaseerror}
 (a'-W_I)\int f\chi_X
 &=\int(f-Q_I)(u[Q_I]-W_I e_1)\cdot\nabla\chi\notag\\
 &\quad+\int f\big(u[f-Q_I]+u[m]\big)\cdot\nabla\chi .
\end{align}
For $\norm{f-Q}_1$ small we have
$|\int f\chi_X|\ge\frac12|\int Q\chi_X|$. With $I=I_*$
the first integral in \eqref{phaseerror} is bounded by
$C\norm{f-Q}_1$, and in the second we apply Lemma~\ref{reflected}
with $|f-Q|\le1$ and $\norm{m}_1+\norm{m}_\infty\le C\eps$. Thus
\begin{equation}\label{firstphase}
 |a'-W|\le C_\eta\bigl(\norm{f-Q}_1+\norm{f-Q}_1^{1/2}+\varepsilon\bigr).
\end{equation}
In particular if $f$ has an $L^1$ limit sufficiently close to
$Q$ at a finite endpoint, then $a'$ is bounded near this
endpoint, $a$ has a limit and we can continue the phase by
the implicit function theorem.

We shall also use \eqref{phaseerror} when only a part $f_r$
of $f$ is known to be close to the wave. In
Section~\ref{sec:global} this will be the part which has not
crossed a vertical section to the left of $\supp\chi$. Suppose
that $f-f_r$ is supported at distance at least $d>0$ from
$\supp\chi$ and that Lemma~\ref{coercivity} applies to $f_r$
with $I=I(f_r)$. The denominator is still bounded away from zero.
Indeed by \eqref{branch},
\[
 \left|\int(f-Q)\chi_X\right|
 \le \norm{\chi_X}_\infty\big(\norm{f_r-Q_I}_1+C|I-I_*|\big)
 <\tfrac12\left|\int Q\chi_X\right|
\]
after decreasing $\delta$ in Lemma~\ref{coercivity} if necessary.
Since $f\nabla\chi=f_r\nabla\chi$, the only
dependence on $f-f_r$ is through its velocity. Indeed
\[
 \int f u[f-Q_I]\cdot\nabla\chi
 =\int f_r u[f_r-Q_I]\cdot\nabla\chi+\int f_r u[f-f_r]\cdot\nabla\chi ,
\]
and by Cauchy--Schwarz and the bound $C/d$ on the kernel the
sum of the absolute values on the right is at most
\[
 \norm{f_r\nabla\chi}_2\norm{\nabla G(f_r-Q_I)}_2+
       \frac C d\norm{f_r\nabla\chi}_1\norm{f-f_r}_1 .
\]
For fixed $d$ the lemma and $\norm{u[m]}_\infty\le C\eps$ now give
\begin{equation}\label{speed}
 |a'-W_I|\le C\bigl(\sqrt{\calD_I(f_r)}+\norm{f-f_r}_1+\varepsilon\bigr).
\end{equation}
In this way we avoid differentiating $f_r$ at the section.

\section{Growth of the gradient near the rear stagnation point}
\label{sec:window}

We keep $\eta>0$ fixed and small as in Section~\ref{sec:smooth-coercivity}.
We want to integrate \eqref{axis} along a particle of
the marker up to time $T_\eps=c_\eta\eps^{-1/2}$, with $c_\eta>0$
independent of $\eps$. One of the integrals to be estimated in
doing this is
\[
             \int_{\Hp}\pa_X\nabla^\perp_Z G_H(Z,Z')\,
                               (f(t,Z')-Q(Z'))\dd Z'
\]
for $Z$ on the axis. Here an estimate, however good, of
$\norm{f-Q}_1$ will be of little use unless we can also keep the
support of $f$ a positive distance from $Z$.

We take in \eqref{data} any smooth $M$ of compact support,
odd in $Y$, satisfying
\[
                 \supp M\cap\Hp\subset\{\Psi<\eta/4\}.
\]
We shall see that up to time $T_\eps$ we have $\Psi\ge\eta/2$
on the upper core and $\Psi\le3\eta/8$ on the upper part of
the marker. Only in Lemma~\ref{saddle} will we need to
specify $M$ further.
\subsection{The inner--outer gluing}

In the coordinates $X=x_1-a(t)$, $Y=x_2$ introduced at the end of
Section~\ref{sec:smooth-coercivity}, $f$ and $m$ have initial
values $Q$ and $\eps M$ respectively. By preservation of area
and invariance of $\Hp$ we have
\begin{equation}\label{transport}
 \omega=f+m,\qquad
 0\le f\le1\ \text{ on }\Hp,\qquad
 \norm{f(t)}_1=\norm{Q}_1,\qquad
 \norm{m(t)}_1+\norm{m(t)}_\infty\le C\varepsilon .
\end{equation}
In particular, writing $r=u[m]$, we have by Lemma~\ref{reflected}
\[
       \norm{r}_\infty\le C\norm{m}_1^{1/2}\norm{m}_\infty^{1/2}\le C\eps
\]
however large the derivatives of $m$ may be. For $I=I(f)$ close
to $I_*$ we write $f=Q_I+h$. By the choice of $a$ and since $Q_I$
is even in $X$ we have
\[
       \int\chi h=\int\chi f=0,\qquad \int Yh=I-I(Q_I)=0 .
\]

In carrying out the inner--outer gluing of Section~\ref{sec:sketch}
we shall use two cutoffs. Indeed, if we cut off $h$ near the core
and solve the Dirichlet problem for this part of $h$, the normal
derivative of the solution on the boundary will in general be
different from zero. We cut off the solution a little before
reaching the boundary, in a region where it is already harmonic.
There we can estimate its derivatives of any order in terms of
its $L^2$ norm.

Take $s_0$ a regular value of $\Psi$ and $s_1,\ldots,s_4$ such that
\[
           3\eta/8<s_0<s_1<s_2<s_3<s_4<\eta/2 .
\]
We solve the Dirichlet problem in $U=\{\Psi>s_0\}\cap\Hp$.
Since $|\Psi|\le CY$ and $\Psi/Y\to-W$ at infinity, $\overline U$
is a compact subset of $\Hp$. For the vorticity and the stream
function respectively we take smooth functions $\vartheta$,
$\chiin$ of $\Psi$, with values in $[0,1]$, satisfying
\[
 \begin{array}{ll}
 \vartheta=0\quad\hbox{if }\Psi\le s_3,&
 \vartheta=1\quad\hbox{if }\Psi\ge s_4,\\
 \chiin=0\quad\hbox{if }\Psi\le s_1,&
 \chiin=1\quad\hbox{if }\Psi\ge s_2 .
 \end{array}
\]
Thus where we differentiate $\chiin$ we have
$\vartheta=0$, and $\chiin=1$ in a neighborhood of
$\supp\vartheta$. Neither cutoff depends on $t$ in these coordinates.

Consider now the terms arising from differentiation of $Q_I$.
Writing
\[
 b_I=F_\eta'(\Psi_I-\eta),\qquad D_I=\nabla^\perp\Psi_I\cdot\nabla,
\]
we have $\nabla Q_I=b_I\nabla\Psi_I$ and $D_Ib_I=0$. We want
$\vartheta$ to be identically one near the supports of $Q_I$,
$b_I$ and $\pa_IQ_I$. All three functions vanish off a fixed
ball and also where $\Psi_I<\eta$. Since $\Psi_I\to\Psi$ uniformly
in the ball and $s_4<\eta$, this is indeed the case for $I$ near
$I_*$.

Finally, the wave of impulse $I$ travels with speed $W_I$, while
our coordinates move with speed $a'$. Put $\ell=W_I-a'$. The
correction $\ell Y$ to the stream function will be included in
the outer problem.

\begin{proposition}\label{gluing}
Write the stream function in the moving coordinates as $\Psi_I+\phi$
and put
\begin{equation}\label{cutoffansatz}
 \hin=\vartheta h,\qquad \hout=(1-\vartheta)h,\qquad
 \phi=\chiin\phiin+\phiout.
\end{equation}
Taking $\phiin=0$ on $\pa U$, we determine the two
potentials from
\begin{equation}\label{outer}
 \begin{aligned}
 -\Delta\phiin&=\hin\quad\text{in }U,\\
 \Cin&=2\nabla\chiin\cdot\nabla\phiin
                    +(\Delta\chiin)\phiin,\\
 -\Delta(\phiout-\ell Y)&=m+\hout+\Cin
                              \quad\text{in }\Hp.
 \end{aligned}
\end{equation}
Here $\chiin\phiin$, $b_I\phiin$ and $\Cin$ are extended by
zero outside $U$ and $\phiout-\ell Y$ is the Green potential of the
right hand side of the last equation. Let
\[
 V=\nabla^\perp(\Psi_I+\phi),\qquad
 \mathcal T=hV\cdot\nabla\vartheta .
\]
Then $\hin+\hout$ is orthogonal to $Y$ and $\chi$,
and the equations for the three vorticities, with initial values
$0,0,\eps M$ respectively, are
\begin{equation}\label{innerouter}
 \begin{aligned}
 \pa_t \hin+D_I(\hin-b_I\phiin)
   &=b_I D_I\phiout-I'\pa_IQ_I
        -\nabla^\perp\phi\cdot\nabla \hin+\mathcal T,\\
 (\pa_t+V\cdot\nabla)\hout&=-\mathcal T,\\
 (\pa_t+V\cdot\nabla)m&=0 .
 \end{aligned}
\end{equation}
\end{proposition}
\begin{proof}
In extending $\chiin\phiin$ by zero we introduce
no boundary term since $\chiin$ vanishes near $\pa U$.
The same is true of $b_I\phiin$ since $b_I$ vanishes near $\pa U$.
As $\chiin\vartheta=\vartheta$, we have in $\Hp$
\[
 -\Delta(\chiin\phiin)
       =\chiin\hin-\Cin
       =\hin-\Cin.
\]
Thus the potential of $\Cin$ is precisely what
we have to add to recover the potential of $\hin$. We get
from \eqref{outer}
\begin{equation}\label{matching}
 \chiin\phiin+G\Cin=G\hin,
 \qquad
 \phi=G(h+m)+\ell Y.
\end{equation}
Since $\Psi_I=GQ_I-W_IY$ and $\ell=W_I-a'$, this gives
$\Psi_I+\phi=G(f+m)-a'Y$, the stream function for the transport
of $f$ and $m$ in our coordinates. In computing the derivative
of $h=f-Q_I$ along this flow we need only differentiate $Q_I$.
Using $D_IQ_I=D_Ib_I=0$ and $\chiin=1$ in a neighborhood
of $\supp b_I$ we find
\begin{align*}
 (\pa_t+V\cdot\nabla)h
  &=-I'\pa_IQ_I-b_I\nabla^\perp\phi\cdot\nabla\Psi_I\\
  &=-I'\pa_IQ_I+D_I(b_I\phiin)+b_ID_I\phiout.
\end{align*}
Multiplication by $\vartheta$ leaves the last line unchanged
while multiplication by $1-\vartheta$ gives zero. Differentiating
the multipliers along $V$ gives the two terms $\mathcal T$ and
$-\mathcal T$ in \eqref{innerouter}. Conversely, adding the
first two equations there we recover the equation for $h$ and
hence that for $f$. Adding the equation for $m$ gives Euler's
equation.
\end{proof}

Of the two terms $\hout$ and $\Cin$ in the
outer problem, the first may be estimated directly by the integral
over $\{Q_I=0\}$ in $\calB_I(f)$. For the second we need only
the estimate of $\norm{h}_2$ in Lemma~\ref{coercivity}.

\begin{lemma}\label{gluingoverlap}
Under the assumptions of Lemma~\ref{coercivity} we have
\begin{align}
 \norm{\phiin}_{H^1(U)}+\norm{\Cin}_{C^k}
   &\le C_k\sqrt{\mathcal D_I(f)}\qquad (k\ge0),\label{elliptic}\\
 \norm{(1+Y)\hout}_1 &\le C\mathcal D_I(f),\qquad
 \norm{u[\hout]}_\infty\le C\sqrt{\mathcal D_I(f)}.\label{gluingleak}
\end{align}
Moreover, for $k\ge0$ we have $|D^ku[\Cin]|\le
C_k\sqrt{\mathcal D_I(f)}$ on $\{\Psi\le3\eta/8\}$ in $\Hp$ and on the
axis. The function $G(\hout+\Cin)$ is harmonic in a
neighborhood of $\supp Q_I$.
\end{lemma}
\begin{proof}
Since $\phiin$ vanishes on $\pa U$ we have
\[
 \int_U|\nabla\phiin|^2=\int_U\vartheta h\phiin
 \le C\norm{h}_2\norm{\nabla\phiin}_{L^2(U)}
\]
by Poincar\'e's inequality. Now $\phiin$ is harmonic in
$\{s_0<\Psi<s_3\}\cap\Hp$ and the derivatives of $\chiin$
of positive order vanish outside the compact subset
$\{s_1\le\Psi\le s_2\}\cap\Hp$ of this set. Hence
\begin{align*}
 \norm{\Cin}_{C^k}
 &\le C_k\sup_{s_1\le\Psi\le s_2}\sum_{j=0}^{k+1}
                         |D^j\phiin|
 \le C_k\norm{\phiin}_{L^2(U)}\\
 &\le C_k\norm{h}_2\le C_k\sqrt{\calD_I(f)},
\end{align*}
which proves \eqref{elliptic}. For $\Psi\le3\eta/8$ we
may differentiate the kernel in $u[\Cin]$ under
the integral sign since $s_1>3\eta/8$. This gives the same bound
for $D^ku[\Cin]$, up to and including the axis.

For later use let us estimate $f$ in the somewhat larger region
$\{\Psi\le7\eta/8\}\cap\Hp$. There we have $\eta-\Psi_I\ge c(1+Y)$.
Indeed outside a large ball this was proved in deriving
\eqref{tail}, and inside the ball we may take $I$ so
close to $I_*$ that $|\Psi_I-\Psi|\le\eta/16$. In particular
$Q_I=0$ throughout this region. Since $s_4<\eta/2$, we obtain
$\hout=(1-\vartheta)f$ and
\begin{align*}
 \int(1+Y)|\hout|
 &\le\int_{\{\Psi\le7\eta/8\}}(1+Y)f
 \le C\int_{\{Q_I=0\}}(\eta-\Psi_I)f\\
 &\le C\calB_I(f)\le C\calD_I(f)
\end{align*}
by \eqref{deficit}. Since $0\le \hout\le1$,
Lemma~\ref{reflected} gives \eqref{gluingleak}.
Finally both $\hout$ and $\Cin$ vanish near
$\supp Q_I$, which gives the harmonicity asserted.
\end{proof}

We also see how much we lose in the two orthogonality conditions
when we replace $h$ by $\hin$. Since both integrals vanish
for $h$, we get from \eqref{gluingleak}
\[
 \left|\int Y\hin\right|+\left|\int\chi \hin\right|
 =\left|\int Y\hout\right|+\left|\int\chi \hout\right|
 \le C\calD_I(f).
\]

\subsection{Estimate of the deformation of the dipole}

Let us compute the variation of $E(f)$. It is important here
to retain in the velocity the contribution of
$G(\hout+\Cin)$, however small this
harmonic function may be near $\supp Q_I$. In fact, by
\eqref{matching},
\[
  \chiin\phiin+G(\hout+\Cin)=Gh
\]
and on adding $GQ_I$ we recover $Gf$. Thus the entire contribution
of the velocity of the core to the derivative of $E(f)$ vanishes,
since $\nabla^\perp Gf\cdot\nabla Gf=0$. For the velocity of the
marker, which is of order $\eps$, we shall gain a factor
$\sqrt{\calD_I(f)}$ by computing the variation of the relative
energy.

\begin{proposition}\label{tracking}
For $\eps>0$ sufficiently small the phase $a(t)$ and the wave
$Q_{I(t)}$, $I(t)=I(f(t))$, are defined up to time
$T_\eps=c_\eta\eps^{-1/2}$ with $c_\eta$ independent of $\eps$, and
for $0\le t\le T_\eps$ we have
\[
 |I-I_*|+\sqrt{\calD_I(f)}\le C\varepsilon t,
 \qquad
 \norm{f-Q}_1+\norm{f-Q}_2+|a'-W|\le C\varepsilon(1+t).
\]
\end{proposition}
\begin{proof}
Since $f(0)=Q$, we can take the largest interval starting at
zero on which $a(t)$ is defined and
$|I-I_*|+\norm{f-Q_I}_1<\delta_0$. Here $\delta_0>0$ is so small
that Lemma~\ref{coercivity} applies and
$|\int f\chi_X|\ge\frac12|\int Q\chi_X|$.

Let us compute the variation of the impulse and the energy of
$f$ on this interval. In the first integral below we use
$V_2=r_2-\pa_XGf$, and in the second the symmetry of $G$
and the orthogonality of $\nabla^\perp Gf$ to $\nabla Gf$. We get
\begin{align*}
 I'&=\int Y\pa_t f=\int fV_2=\int f r_2-\int f\pa_XGf,\\
 \frac{\dd}{\dd t}E(f)&=\int Gf\,\pa_t f=\int f V\cdot\nabla Gf\\
      &=\int f r\cdot\nabla Gf-a'\int f\pa_XGf .
\end{align*}
The same integral drops out in both formulas since
\[
 2\int f\pa_XGf=\int_{\Hp\times\Hp}
 f(Z)f(Z')(\pa_X+\pa_{X'})G_H(Z,Z')\dd Z\dd Z'=0
\]
by translation invariance in $X$. Since $\int(C(f)+f)$ is
conserved, \eqref{slope} gives
$\frac{d}{dt}\calD_I(f)=W_I I'-\frac{d}{dt}E(f)$. Thus
\begin{equation}\label{modulation}
 I'=\int_{\Hp} f r_2,\qquad
 \frac{d}{dt}\calD_I(f)
    =-\int_{\Hp} f r\cdot\nabla(Gf-W_IY).
\end{equation}
To estimate the second integral, write $Gf-W_IY=\Psi_I+Gh$.
The only term which does not contain $h$ is
$\int Q_I r\cdot\nabla\Psi_I$. With $P$ as in \eqref{duality} we have
\[
 \int Q_I r\cdot\nabla\Psi_I
 =\int r\cdot\nabla P(\Psi_I-\eta)=0
\]
since $P(\Psi_I-\eta)$ has compact support and $r$ is divergence
free and tangent to the axis. This is the reason for using the
wave of impulse $I(f)$ in \eqref{modulation}.
We can now estimate both remaining terms by
Lemma~\ref{coercivity}. Indeed, since $\norm{f}_2=\norm{Q}_2$,
\begin{align*}
 \left|\frac{d}{dt}\calD_I(f)\right|
 &\le\left|\int h r\cdot\nabla\Psi_I\right|
       +\left|\int f r\cdot\nabla Gh\right|\\
 &\le \norm{r}_\infty\big(\norm{h}_1\norm{\nabla\Psi_I}_\infty
                              +\norm{Q}_2\norm{\nabla Gh}_2\big)
 \le C\eps\sqrt{\calD_I(f)} .
\end{align*}
To integrate starting at $f=Q$, where the deficit vanishes,
take any $\delta>0$. By the first identity in
\eqref{modulation} and the last estimate we have
\[
 |I'|+\left|\frac{d}{dt}\sqrt{\calD_I(f)+\delta}\right|
 \le\norm{Q}_1\norm{r}_\infty+
 C\eps\frac{\sqrt{\calD_I(f)}}{\sqrt{\calD_I(f)+\delta}}
 \le C\eps .
\]
Integrating from $0$ to $t$ and letting $\delta\to0$ gives the
first assertion.

In particular, by \eqref{branch} and \eqref{speed}
with $f_r=f$,
\begin{align*}
 \norm{f-Q}_1+\norm{f-Q}_2
   &\le C\big(\sqrt{\calD_I(f)}+|I-I_*|\big)\le C\eps t,\\
 |a'-W|&\le |a'-W_I|+|W_I-W|
   \le C\big(\eps+\sqrt{\calD_I(f)}+|I-I_*|\big)\le C\eps(1+t).
\end{align*}
For $t\le T_\eps$ we thus have
$|I-I_*|+\norm{h}_1\le Cc_\eta\sqrt\eps<\delta_0/2$ if $\eps$ is
small. At a finite endpoint of the interval of definition of
the phase, $a(t)$ has a limit by the estimate of $a'$, hence
$f(t)$ has a limit in $L^1$. As we saw at the end of
Section~\ref{sec:smooth-coercivity}, we can then continue the
phase. This proves the proposition.
\end{proof}

\subsection{Separation of the core and the marker}

By Lemma~\ref{reflected} we would get
$\norm{u[f-Q]}_\infty\le C\norm{f-Q}_1^{1/2}\le C(\eps t)^{1/2}$.
This bound, though small, is too large for our purpose. In fact
\[
       \int_0^{T_\eps}(\eps t)^{1/2}\dd t
                =\frac23 c_\eta^{3/2}\eps^{-1/4}.
\]
It suffices however to estimate the velocity where $\Psi\le3\eta/4$.
There we can use the better $L^1$ estimate for $f$ which follows
from the second integral in the definition of $\calB_I(f)$.

\begin{lemma}\label{bandestimate}
Let
\[
 A_0=\{\Psi\le3\eta/4\}\cap\Hp,\qquad
 A_1=\{\Psi\le7\eta/8\}\cap\Hp.
\]
Under the assumptions of Lemma~\ref{coercivity}, for $|I-I_*|$
sufficiently small, we have $\int_{A_1}f\le C\calD_I(f)$ and
\begin{equation}\label{bandvelocity}
 \sup_{A_0}|V-\nabla^\perp\Psi|
 \le C\left(\sqrt{\calD_I(f)}+\norm{f-Q}_1+|a'-W|+\varepsilon\right),
\end{equation}
including the limiting values at $Y=0$.
\end{lemma}
\begin{proof}
We have already seen in the proof of Lemma~\ref{gluingoverlap}
that $\int_{A_1}(1+Y)f\le C\calD_I(f)$. In estimating the
velocity at $Z\in A_0$ it is only for the integral over $A_1$
that we need this better bound. Indeed, if $Z'\notin A_1$,
$Z'\in\Hp$, we have
\[
       \eta/8\le\Psi(Z')-\Psi(Z)\le\norm{\nabla\Psi}_\infty|Z-Z'|,
\]
and the reflected point is at least as far from $Z$. Thus the
kernel is bounded there by $C_\eta$. In $A_1$ both $Q$ and
$Q_I$ vanish, so that $f-Q=\hout+\vartheta f=f$.
Using Lemma~\ref{reflected} for $f\one_{A_1}$ and the
bound on the kernel elsewhere we get
\begin{align*}
 |u[f-Q](Z)|
 &\le C\left(\int_{A_1} f\right)^{1/2}\norm{f}_\infty^{1/2}
                +C_\eta\int_{\Hp\setminus A_1}|f-Q|\\
 &\le C\big(\sqrt{\calD_I(f)}+\norm{f-Q}_1\big).
\end{align*}
Since $V-\nabla^\perp\Psi=u[f-Q]+r-(a'-W)e_1$ and
$\norm{r}_\infty\le C\eps$, this proves \eqref{bandvelocity},
also on the axis by continuity.
\end{proof}

To separate the two supports we need to estimate the variation
of $\Psi$ along the flow only between the levels $3\eta/8$ and
$\eta/2$. In particular it will make no difference if we replace
$\Psi$ by a constant above the level $3\eta/4$, where we have
no estimate of the form \eqref{bandvelocity}.

\begin{lemma}\label{separation}
Taking first $c_\eta>0$ and then $\eps>0$ sufficiently small we have
\[
 \supp f(t)\cap\Hp\subset\{\Psi\ge\eta/2\},\qquad
 \supp m(t)\cap\Hp\subset\{\Psi\le3\eta/8\}
 \quad (0\le t\le T_\eps).
\]
The distance between the supports, including their reflections
in the axis, is bounded below by a positive constant independent of $\eps$.
\end{lemma}
\begin{proof}
Let $Z(t)$ describe any trajectory of $V$ in $\Hp$ and put
$p(t)=\min\{\Psi(Z(t)),3\eta/4\}$. This function is absolutely
continuous with derivative zero off $A_0$, and we can include
the level $\Psi=3\eta/4$ in $A_0$ since $\Psi(Z(s))$ has
derivative zero for almost every $s$ at which it takes this
value. Hence, subtracting the velocity tangent to the level
lines of $\Psi$, we get
\[
 p(t)-p(0)=\int_0^t\one_{A_0}(Z(s))
   (V-\nabla^\perp\Psi)(s,Z(s))\cdot\nabla\Psi(Z(s))\dd s .
\]
We can now use \eqref{bandvelocity}
and Proposition~\ref{tracking}, obtaining
\[
 |p(t)-p(0)|\le C\eps\int_0^{T_\eps}(1+s)\dd s
             \le C(c_\eta\sqrt\eps+c_\eta^2)<\eta/8 ,
\]
on taking first $c_\eta$ and then $\eps$ small. For the particles
starting in $\supp Q$ we have $p(0)=3\eta/4$, while for those
in $\supp M$ we have $p(0)\le\eta/4$. Thus we get both inclusions
and a distance of at least $\eta/(8\norm{\nabla\Psi}_\infty)$
between the supports, also after reflection.
\end{proof}
\subsection{The velocity induced by the core on the marker}

Before using the last lemma let us see what estimate we have
for the term $\mathcal T$ in \eqref{innerouter} from the
relative energy alone. Since $\vartheta$ is a function of $\Psi$
we have $\nabla^\perp\Psi\cdot\nabla\vartheta=0$, and since
$Q_I=0$ on $\supp\nabla\vartheta$ we get
\[
   \mathcal T=f(V-\nabla^\perp\Psi)\cdot\nabla\vartheta .
\]
Since $\supp\nabla\vartheta\subset A_0$ we obtain from
Lemma~\ref{bandestimate}
\begin{equation}\label{exchange}
 \norm{\mathcal T(t)}_1
 \le C\mathcal D_I(f(t))\,
     \norm{V-\nabla^\perp\Psi}_{L^\infty(\operatorname{supp}\nabla\vartheta)}
 \le C\eps^3t^2(1+t),
\end{equation}
where we used Proposition~\ref{tracking} in the last inequality.
Now by the separation just proved, $f$ vanishes wherever we
differentiate $\vartheta$. The same is true where we differentiate
$\chiin$, but there we have to take into account the
values of $\phiin$ and its derivatives.

\begin{corollary}\label{coupling}
For $0\le t\le T_\eps$ the whole of $h$ is contained in the
inner part, that is, $\hin=h$ and $\hout=\mathcal T=0$.
The function $\phiout$ is harmonic near $\supp Q_I$.
In a neighborhood of $\supp m$ we have $\chiin=0$ and
\begin{equation}\label{matchedmarker}
 V=\nabla^\perp(\Psi_I+\phiout),\qquad
 \phiout=\ell Y+Gm+G\Cin.
\end{equation}
In $\{\Psi\le3\eta/8\}\cap\Hp$ and on the axis,
\[
           \norm{u[\Cin]}_{C^k}
                    \le C_k\varepsilon t\qquad (k\ge0).
\]
\end{corollary}
\begin{proof}
Recall that we chose all the levels $s_j$ strictly between
$3\eta/8$ and $\eta/2$. Hence by Lemma~\ref{separation}
we have in $\Hp$
\[
 \supp h\subset\supp f\cup\supp Q_I\subset\{\Psi>s_4\},
 \qquad \supp m\subset\{\Psi<s_1\}.
\]
The first inclusion gives $\vartheta h=h$ and
$h\nabla\vartheta=0$, so that we may omit $\hout$ in
\eqref{outer}. By the second, $\chiin$
vanishes near the marker and we obtain \eqref{matchedmarker}.
The only sources in
the outer equation are now $m$ and $\Cin$, both
zero near $\supp Q_I$. For the velocity due to the second of
these we have, in the region indicated in the statement,
\[
 \norm{u[\Cin]}_{C^k}
 \le C_k\sqrt{\calD_I(f)}\le C_k\eps t
\]
by Lemma~\ref{gluingoverlap} and Proposition~\ref{tracking}.
\end{proof}

Thus in computing the velocity due to $h$ at a particle of the
marker we can replace $h$ by the smooth vorticity
$\Cin$ supported in $s_1\le\Psi\le s_2$. In fact,
where $\Psi<s_1$ we have by \eqref{matching}
\[
       Gh=G\hin=\chiin\phiin
                       +G\Cin=G\Cin.
\]

\subsection{Choice of the perturbation}

We now choose $M$ with the two properties required in
Section~\ref{sec:intro}. Write $z_r=z_{r,\eta}=(x_r,0)$ and
$\lambda_r=\lambda_{r,\eta}$, and let
$D_Q=\nabla^\perp\Psi\cdot\nabla$. If we take $M$ of the form
$D_Qg$ with $g$ of compact support, its integral in $\Hp$ is
zero by the divergence theorem, since the field is tangent to
the axis. At $z_r$ we have $D_Qg=0$ for any $g$. Its derivative
in $Y$ however need not vanish there.

\begin{lemma}\label{saddle}
We have $\lambda_r=\pa_Xu_1[Q](z_r)>0$. There is a smooth
function $\widehat C_0$, odd in $Y$, of compact support in small
neighborhoods of the two axial stagnation points contained in
$\{|\Psi|<\eta/4\}$, such that
\[
       M=D_Q^2\widehat C_0,\qquad
       \int_{\Hp}M=0,\qquad M_Y(z_r)=1.
\]
\end{lemma}
\begin{proof}
Take a smooth cutoff $\zeta$, even in $Y$, supported in a small
ball about $z_r$ and equal to one in a neighborhood of this point.
We take the ball so small that it does not meet its reflection
in $X=0$ and that $|\Psi|<\eta/4$ in both balls. Recalling that
$\lambda_r>0$ by Proposition~\ref{rearscale}, we set
\[
       \widehat C_0(X,Y)=\frac{Y}{\lambda_r^2}
                      \big(\zeta(X,Y)+\zeta(-X,Y)\big).
\]
The function $M=D_Q^2\widehat C_0$ is supported in these balls
and has integral zero in $\Hp$ by the preceding observation
with $g=D_Q\widehat C_0$. It is odd in $Y$ since in
$D_Q=\Psi_Y\pa_X-\Psi_X\pa_Y$ the first coefficient
is even and the second odd in $Y$.

To see the reason for the factor $\lambda_r^{-2}$ let us
differentiate $D_Qg$ in $Y$ at $z_r$. All the terms containing
second derivatives of $g$ vanish since $\nabla\Psi(z_r)=0$,
and as $\Psi_{YY}(z_r)=0$ by oddness we are left with
\[
 (D_Qg)_Y(z_r)
   =\big(\Psi_{YY}g_X-\Psi_{XY}g_Y\big)(z_r)
   =-\lambda_r g_Y(z_r).
\]
Applying this equality twice gives
$M_Y(z_r)=\lambda_r^2(\widehat C_0)_Y(z_r)=1$.
\end{proof}

\subsection{Estimate of the strain}

So far the only estimate used for the marker has been
\eqref{transport}. Let us see what we lose in taking
one derivative of its velocity. In view of the logarithmic
inequality of Section~\ref{sec:intro} we can afford even an
exponential growth of $\norm{\nabla m(t)}_\infty$.
\begin{lemma}\label{windowstrain}
For $0\le t\le T_\eps$ we have
\begin{equation}\label{markerstrain}
 \norm{\nabla u[m](t)}_\infty\le C\varepsilon(1+t)e^{C\varepsilon t}.
\end{equation}
On the axis in the moving coordinates we have
\begin{equation}\label{corestrain}
 \sup_{X\in\mathbb R}|\nabla u[f](t,X,0)-\nabla u[Q](X,0)|
 \le C\varepsilon(1+t).
\end{equation}
\end{lemma}
\begin{proof}
In estimating $\nabla u[f]$ on the axis we may as well include
$\supp m(t)$, where we shall need a bound for this derivative
in differentiating the equation for $m$. In both cases the
support of $Q_I-Q$ is at a fixed positive distance, so that
the differentiated kernel is bounded in the integral for
$\nabla u[Q_I-Q]$. Since also $Gh=G\Cin$ in a
neighborhood of these sets, we get by Corollary~\ref{coupling}
with $k=1$,
\begin{align*}
 |\nabla u[f]-\nabla u[Q]|
 &\le|\nabla u[Q_I-Q]|+|\nabla u[\Cin]|\\
 &\le C\norm{Q_I-Q}_1+C\eps t
 \le C(|I-I_*|+\eps t)\le C\eps t ,
\end{align*}
where we used \eqref{branch} and Proposition~\ref{tracking}
in the last two inequalities. This gives \eqref{corestrain}
and $|\nabla u[f]|\le C$ on $\supp m(t)$.

To apply the logarithmic inequality with initial datum $M$
independent of $\eps$ we write
\[
        g=m/\eps,\qquad L(t)=\int_0^t\norm{\nabla u[m](s)}_\infty\dd s .
\]
Differentiating the transport equation for $g$ we get
\[
  (\pa_t+V\cdot\nabla)\nabla g
              =-(\nabla u[f]+\nabla u[m])^{\!\top}\nabla g .
\]
The right hand side vanishes off the marker, and hence by the
bound just proved
\[
              \norm{\nabla g(t)}_\infty
                 \le\norm{\nabla M}_\infty e^{Ct+L(t)}.
\]
We now apply the logarithmic inequality to $g$, whose $L^1$
and $L^\infty$ norms are those of $M$. We get
\begin{align*}
 L'(t)=\eps\norm{\nabla u[g](t)}_\infty
 &\le C\eps\log\big(e+\norm{\nabla g(t)}_\infty\big)\\
 &\le C\eps(1+t+L(t)).
\end{align*}
It follows at once by integration that $1+t+L(t)\le(1+t)e^{C\eps t}$.
Using this in the last inequality proves \eqref{markerstrain}
and in particular $\norm{\nabla u[m](t)}_\infty\le C\sqrt\eps$ up
to time $T_\eps$.
\end{proof}
\subsection{Choice of a particle on the axis}

A particle initially at $z_r$ may move away from this point
since the derivative of the horizontal velocity there is positive.
As in Section~\ref{sec:sketch} we prescribe its position at the
final time. We shall see that the distance of this particle from
$z_r$ at time zero is of order at most $\eps$, although near
the final time our bound for the velocity error is $C\sqrt\eps$.

\begin{proposition}\label{amplification}
Fix $\eta>0$ sufficiently small and let $Q_\eta$ be as in
Proposition~\ref{regularization}. For the solution of
\eqref{euler} with initial datum \eqref{data} and all
sufficiently small $\eps>0$ there is a particle $q_\eps(t)$
on the axis such that
\begin{equation}\label{growth}
 \log\frac{\pa_Y\omega(t,q_\eps(t))}{\eps}
 =\lambda_{r,\eta}t+O_\eta\!\left(\eps(1+t+t^2)\right)
           \qquad(0\le t\le T_\eps=c_\eta\eps^{-1/2}).
\end{equation}
The choice of $q_\eps(0)$ may depend on $T_\eps$.
\end{proposition}
\begin{proof}
Let $V_0(X)=u_1[Q](X,0)-W$. We have $V_0(x_r)=0$,
$V_0'(x_r)=\lambda_r>0$ and $M_Y(x_r,0)=1$. Fix $d>0$ so small
that for $|X-x_r|\le d$ we have
\[
        V_0'(X)\ge\lambda_r/2,\qquad M_Y(X,0)\ge1/2.
\]
We shall find a particle which stays in this interval up to
time $T_\eps$. For this we solve
\[
        X_\eps'=V_1(t,X_\eps,0),\qquad X_\eps(T_\eps)=x_r .
\]
By Lemma~\ref{bandestimate} and Proposition~\ref{tracking}
we have $|V_1(t,X,0)-V_0(X)|\le C\eps(1+t)$ on the whole axis.
Writing $\xi(t)=X_\eps(t)-x_r$ we thus get, as long as
$|\xi|\le d$,
\[
 \frac{\dd}{\dd t}|\xi(t)|
 \ge |V_0(x_r+\xi(t))|-C\eps(1+t)
 \ge \frac{\lambda_r}2|\xi(t)|-C\eps(1+t)
\]
for almost every $t$, since $V_0(x_r+\xi)$ has the sign of $\xi$.
Integrating from $t$ to $T_\eps$, where $\xi$ vanishes, we obtain
\begin{align*}
 |\xi(t)|&\le C\eps\int_t^{T_\eps}e^{-\lambda_r(s-t)/2}(1+s)\dd s\\
 &\le C\eps\int_0^\infty e^{-\lambda_r s/2}(1+t+s)\dd s
 \le C\eps(1+t).
\end{align*}
If in going backwards we reached either endpoint of the interval
we would have $d\le C\eps(1+T_\eps)$, which is impossible for
small $\eps$. In particular $|\xi(0)|\le C\eps$.

In the original coordinates our particle is
$q_\eps(t)=(a(t)+X_\eps(t),0)$. Since $a(0)=0$ and $Q$ vanishes
near the axis, we have
\[
 \pa_Y\omega_0(q_\eps(0))
    =\eps M_Y(x_r+\xi(0),0)=\eps(1+O(\eps)).
\]
To integrate \eqref{axis} along this particle we use
\eqref{markerstrain} and \eqref{corestrain},
observing that $\eps t\le c_\eta\sqrt\eps$. By smoothness of $Q$
and the estimate for $\xi$ we get
\[
 \pa_{x_1}u_1(t,q_\eps(t))
  =V_0'(x_r+\xi(t))+O(\eps(1+t))=\lambda_r+O(\eps(1+t)).
\]
It follows that
\begin{align*}
 \log\frac{\pa_Y\omega(t,q_\eps(t))}{\eps}
 &=\log M_Y(x_r+\xi(0),0)
    +\int_0^t\pa_{x_1}u_1(s,q_\eps(s))\dd s\\
 &=\lambda_r t+O(\eps)+O\big(\eps(t+t^2)\big),
\end{align*}
which proves \eqref{growth} with an error bounded up
to the final time since $\eps T_\eps^2=c_\eta^2$.
\end{proof}

\section{The retained core and the wake}\label{sec:global}

How can we control the impulse of the core beyond the time
$T_\eps$ of Proposition~\ref{tracking}? If we use
conservation of the total impulse we get
\[
 |I(f(t))-I_*|=|I(\eps M)-I(m(t))|
       \le C\eps\left(1+\sup_{\supp m(t)} Y\right).
\]
There is no reason for the last supremum to remain bounded.
We shall need a bound on the height of a particle only up to the
time it reaches a fixed section behind the pair. Beyond this
section it is the impulse of all particles which have crossed
it that we estimate. We can then apply Lemma~\ref{coercivity}
to the portion of $f$ which still travels with the head.

\subsection{Particles leaving the core}

We use the coordinates $Z=(X,Y)$ moving with $a(t)$ as in
Section~\ref{sec:window}. We take $R_0$ large so that the ball
$B_{R_0}$ contains $\overline U$ and the supports of $Q,M,\chi$.
We place the section at $X=-\Rout$, with $\Rout>R_0+1$
to be chosen below. Following the construction for colliding vortex rings
in \cite[\S\,6.1]{DJMW}, we associate to each particle
the time at which it reaches this section. More precisely, let
$\Phi_{t,s}$ denote the flow of $V$ from time $s$ to time $t$. We
call $\tau(Z_0)$ the first time at which the particle
$\Phi_{t,0}(Z_0)$ meets the section and set $\tau(Z_0)=\infty$ if
there is no such time.

We say that the particle is released at time $\tau(Z_0)$. Denote
by $f_r,m_r$ the restrictions of $f,m$ at time $t$ to particles
for which $\tau(Z_0)>t$, so that the vorticity of the wake is
$w=f+m-f_r-m_r$. Let
\[
 L_c(t)=\norm{f(t)-f_r(t)}_1,\qquad
 \mu_t=\int_{\{\tau\le t\}\cap\Hp}|\omega_0(Z_0)|\dd Z_0 .
\]
Here $L_c(t)$ is the mass lost by the upper core up to time $t$.
Since the initial supports of the core and the marker are disjoint
and the flow preserves area we have
$\norm{w(t)}_1=\mu_t\le L_c(t)+C\eps$.

Suppose that, once released, a particle keeps moving to the left
with speed at least $W/2$. We can then estimate the total change in
its height due to the velocity of the head. As for the velocity of
the wake itself we shall use the fact that
\[
                    \int_{\Hp}w\,u_2[w]=0 .
\]
It is for this reason that we estimate the impulse of the signed
vorticity $w$, even though for the mass we use $|w|$.

\begin{lemma}\label{wakeenergy}
Assume that for $0\le s\le t$ we have
\[
 V_1(s,Z)\le-W/2\quad (|Z|\ge R_0),\qquad
 \norm{f_r(s)-Q}_1\le\delta_0,\qquad 0<\eps\le\delta_0<1 .
\]
Then, for some constants independent of $t$, setting
\[
 \gamma=\frac{C}{\Rout-R_0}
              +C\sqrt{\delta_0}+C_{\Rout}\delta_0,
\]
we have
\begin{align}
 I(w(t))&\ge-C_{\Rout}\eps-\gamma\mu_t,\qquad
 |I(w(t))|\le C_{\Rout}\mu_t,\label{wakeimpulse}\\
 0\le E(w(t))&\le C_{\Rout}\mu_t^{3/2},\label{releasedenergy}\\
 \left|\int_{\Hp} (f_r+m_r)Gw\right|
 &\le\left(\frac{C}{\Rout-R_0}
       +C_{\Rout}\delta_0(1+|\log\delta_0|)\right)\mu_t.
 \label{interaction}
\end{align}
\end{lemma}
\begin{proof}
Let $v=W/2$ and write $(X(s),Y(s))=\Phi_{s,0}(Z_0)$ for the
trajectory of a point in the support of the initial vorticity in
$\Hp$. We have, with $\tau=\tau(Z_0)$,
\[
 -\Rout\le X(s)\le R_0\quad (s\le\tau),\qquad
 X(s)\le-\Rout-v(s-\tau)\quad (s\ge\tau).
\]
We claim that $Y(s)\le C_{\Rout}$ for $s\le\tau$. Indeed
if $Y(s)>R_0$, let $s_0$ be the last time before $s$ at which
$Y(s_0)=R_0$. We have
\[
 v(s-s_0)\le X(s_0)-X(s)\le R_0+\Rout.
\]
This proves the claim since $|V_2|$ is bounded by a constant
depending only on the $L^1$ and $L^\infty$ norms of the initial
vorticity, by Lemma~\ref{reflected}.

For $\tau\le t$ let us show that
\begin{equation}\label{velocity}
 \int_\tau^t |u[f_r+m_r](s,\Phi_{s,0}(Z_0))|\dd s
 \le\gamma .
\end{equation}
Write $f_r+m_r=Q+g$. Estimating the velocity of each half of
the dipole separately would give a bound growing logarithmically
in time. Taking the two halves together we have for $X\ne X'$
\[
 \big|K(X-X',Y-Y')-K(X-X',Y+Y')\big|
 \le\int_{-Y'}^{Y'}|\pa_2K(X-X',Y-b)|\dd b
 \le\frac{CY'}{|X-X'|^2}.
\]
Since $X'\ge-R_0$ on $\supp Q$, we obtain, without any restriction
on $Y(s)$,
\[
 \int_\tau^t |u[Q](X(s),Y(s))|\dd s
 \le C I(Q)\int_\tau^t\frac{\dd s}{(\Rout-R_0+v(s-\tau))^2}
 \le\frac{C I(Q)}{v(\Rout-R_0)}.
\]
For $g$ we only know that $X'\ge-\Rout$, so that
$X'-X(s)\ge v(s-\tau)$. This is of no use
at $s=\tau$, but up to $\tau+1$ we can simply estimate the
velocity in $L^\infty$ as in Lemma~\ref{reflected}. We get
\[
 \begin{aligned}
 \int_\tau^t |u[g](s,X(s),Y(s))|\dd s
 &\le C\sup_{\tau\le s\le t}\bigg\{\norm{g(s)}_1^{1/2}\norm{g(s)}_\infty^{1/2}
      +\norm{Yg(s)}_1\int_1^\infty\frac{\dd b}{v^2b^2}\bigg\}\\
 &\le C\sqrt{\delta_0}+C_{\Rout}\delta_0 ,
 \end{aligned}
\]
by the bound on the heights and $\norm{g(s)}_1\le C\delta_0$.
This proves \eqref{velocity}.

In estimating $I(w)$ and $E(w)$ we have to allow for the
vorticity which enters the wake during the motion. There is a
simple way of doing both computations on a fixed domain. Since
all particles in the initial support start to the right of the
section and can cross it only from right to left we have $w=\omega\one_D$ in $\Hp$,
where $D=\{(X,Y)\in\Hp:X<-\Rout\}$. Let us take
\[
       (F,\varphi)=(I,Y)\quad\hbox{or}\quad (F,\varphi)=(E,Gw).
\]
In either case, integrating by parts in $D$ and recalling that
$V_2=0$ on the axis, we get
\begin{align*}
 \frac{\dd}{\dd s}F(w(s))
 &=\int_D\varphi\,\pa_s\omega\\
 &=-\int_0^\infty(\varphi V_1\omega)(s,-\Rout,Y)\dd Y
             +\int_D\omega V\cdot\nabla\varphi .
\end{align*}
For the first equality in the case of the energy, differentiation
of the two factors $\omega$ in the integral over $D\times D$
gives equal terms by symmetry. This is legitimate since the kernel
is locally integrable and $\omega$ is smooth with support in a
fixed ball on each bounded time interval. Also $Gw$ is $C^1$ up
to the section.

We can drop $u[w]-a'e_1$ from $V$ in the last integral. Indeed
$u[w]\cdot\nabla Gw=0$ and the only other integral to consider is
\[
 \begin{aligned}
 \int_D\omega u_2[w]&=-\int_D\omega\,\pa_X Gw\\
 &=-\frac12\int_{D\times D}\omega(Z)\omega(Z')
       (\pa_X+\pa_{X'})G_H(Z,Z')\dd Z\dd Z'=0 .
 \end{aligned}
\]
This last cancellation accounts also for the translation in
the case of the energy.

We wish to put both integrals in terms of the initial point
$Z_0$. On the section we have $Z_0=\Phi_{0,s}(-\Rout,Y)$,
where $s$ is precisely the time of release. This change of
variables is one-to-one and
\[
 \det\frac{\pa Z_0}{\pa(s,Y)}
 =\det\big(-D\Phi_{0,s}V,D\Phi_{0,s}e_2\big)
 =-V_1(s,-\Rout,Y)>0
\]
by preservation of area. In the integral over $D$ the particle
$Z(s)=\Phi_{s,0}(Z_0)$ occurs just for $s>\tau$. Integrating
in time, since $w(0)=0$, we obtain
\begin{align*}
 F(w(t))={}&\int_{\{\tau\le t\}\cap\Hp}
       \varphi(\tau,Z(\tau))\,\omega_0(Z_0)\dd Z_0\\
 &+\int_{\{\tau\le t\}\cap\Hp}\omega_0(Z_0)
       \int_\tau^t (u[f_r+m_r]\cdot\nabla\varphi)(s,Z(s))\dd s\dd Z_0 .
\end{align*}

For $\varphi=Y$ we conclude from \eqref{velocity} that
\[
 \left|I(w(t))-\int_{\{\tau\le t\}\cap\Hp}
      Y(\tau)\omega_0(Z_0)\dd Z_0\right|\le\gamma\mu_t .
\]
Here $0<Y(\tau)\le C_{\Rout}$ and the negative part of
$\omega_0$ in $\Hp$ comes entirely from the marker, of mass at
most $C\eps$. This gives \eqref{wakeimpulse}.
For $\varphi=Gw$ we have by Lemma~\ref{reflected}
\[
 |\varphi(\tau,Z(\tau))|\le C Y(\tau)\sqrt{\mu_t},\qquad
 \sup_{\tau\le s\le t}|\nabla\varphi(s,Z(s))|\le C\sqrt{\mu_t}
\]
since $\norm{w(s)}_1\le\mu_t$ and $\norm{w(s)}_\infty\le C$. Recalling
\eqref{velocity} we get
\[
 0\le E(w(t))\le C\sqrt{\mu_t}
    \int_{\{\tau\le t\}\cap\Hp}(Y(\tau)+\gamma)|\omega_0(Z_0)|\dd Z_0
 \le C_{\Rout}\mu_t^{3/2}.
\]
The point here is that the height after release never enters
either estimate.

It remains to estimate $\int(Q+g)Gw$. For $Z\in\supp Q$,
$Z'\in\supp w$ we have $|X-X'|\ge \Rout-R_0>1$ and
$Y'\le R_0+|Y-Y'|$, hence
\[
 G_H(Z,Z')\le \frac{C Y Y'}{(X-X')^2+(Y-Y')^2}
 \le \frac C{|X-X'|}, \qquad
 \left|\int QGw\right|\le \frac{C\mu_t}{\Rout-R_0}.
\]
For $Z\in\supp g$ we have $Y\le C_{\Rout}$. Using
$Y'\le Y+|Z-Z'|$ in the Green function gives
$G_H(Z,Z')\le C_{\Rout}(1+\log^+(1/|Z-Z'|))$, uniformly in the
height of the released particle. We integrate in $Z$ against $|g|$.
In the disk of radius $\sqrt{\delta_0}$ about $Z'$ we use
$\norm{g}_\infty\le C$ and
$\int_0^{\sqrt{\delta_0}}r(1+|\log r|)\dd r
\le C\delta_0(1+|\log\delta_0|)$.
Outside we use $\norm g_1\le C\delta_0$. Multiplying the resulting
bound by $\norm w_1=\mu_t$ proves \eqref{interaction}.
\end{proof}

Let us recall that in the definition of $\mathcal H$ we subtracted
the term $\eta\int f$ in addition to $\eta\int C(f)$. On replacing
$f$ by $f_r$ we gain exactly $\eta L_c$ from the first of these
terms. It is important here that in the preceding lemma the
coefficient of $\mu_t$ in the \emph{lower} bound for $I(w)$ can
be made arbitrarily small. We could not use the estimate for
$|I(w)|$ for this purpose.

\begin{proposition}\label{head}
For the initial datum \eqref{data}, let $\Rout$ be
sufficiently large and then $\eps>0$ sufficiently small. The phase
$a(t)$ given by $\int_{\Hp}f\chi=0$ is defined for all $t\ge0$ and
the particles which cross the section move thereafter to the left
with speed at least $W/2$ in the moving frame. We have for $t\ge0$
\begin{align}
 L_c(t)+\mathcal D_{I(f_r(t))}(f_r(t))
       +|I(f_r(t))-I_*|&\le C_{\Rout}\varepsilon,\label{headbounds}\\
 \norm{f_r(t)-Q}_{1}+\norm{f_r(t)-Q}_{2}+|a'(t)-W|
       &\le C_{\Rout}\sqrt{\varepsilon},\nonumber\\
 \norm{w(t)}_{1}&\le C_{\Rout}\varepsilon.\nonumber
\end{align}
In particular, if $V_0=u[Q]-We_1$,
\begin{equation}\label{Czero}
 \norm{f(t)-Q}_1+|a'(t)-W|\le C_{\Rout}\sqrt{\eps},
 \qquad \norm{V(t)-V_0}_\infty\le C_{\Rout}\sqrt{\eps\log(e/\eps)} .
\end{equation}
\end{proposition}
\begin{proof}
Write $I_r=I(f_r)$. For $0<\eps\le\delta_0$ consider the largest
interval starting at $0$ on which $a(t)$ is defined, $I_r$ is in a
small neighborhood of $I_*$ as in Lemma~\ref{coercivity}, and
\[
 \norm{f_r-Q}_1+L_c\le\delta_0 .
\]
Since $\norm{f-Q}_1\le\norm{f_r-Q}_1+L_c$, we get from
Lemma~\ref{reflected} and \eqref{firstphase}
\[
 \norm{V-V_0}_\infty+|a'-W|\le C(\sqrt{\delta_0}+\eps).
\]
We fix $R_0$ large and take $\delta_0$ small so that $V_1\le-W/2$
outside $B_{R_0}$, which is possible since $u[Q](Z)\to0$ as
$|Z|\to\infty$. We can therefore apply Lemma~\ref{wakeenergy}.
Observe that $f_r,m_r$ depend continuously on time in $L^1$, as
the set $\{\tau=t\}$ has area zero for each $t$. The same holds for
their impulses and energies since on finite time intervals the
vorticities are bounded and supported in a fixed ball.

By conservation of the impulse of $f+m$ we have
\[
 I_r-I_*=I(m(0))-I(m_r)-I(w).
\]
The height on the support of $m_r$ is bounded by $C_{\Rout}$,
so that by \eqref{wakeimpulse}
\[
 |I_r-I_*|\le C_{\Rout}(\eps+\mu_t),\qquad
 I_r-I_*\le C_{\Rout}\eps+\gamma\mu_t .
\]
Since $\frac{\dd}{\dd I}\mathcal H(Q_I)=W_I>0$, it follows from
the second inequality that
\[
 \mathcal H(Q_{I_r})-\mathcal H(Q)
    \le C_{\Rout}\eps+C\gamma\mu_t .
\]
Indeed we only have to consider the case $I_r>I_*$.

Before estimating the energy let us observe that
Lemma~\ref{coercivity} applies to $f_r$. Indeed, $0\le f_r\le1$
and
\[
  \int f_r\chi=\int f\chi=0,\qquad
  \norm{f_r-Q_{I_r}}_1\le \delta_0+C|I_r-I_*|
\]
by the choice of the section and \eqref{branch}.
Since $\mu_t\le L_c+C\eps$, the preceding impulse estimate gives
\[
 |I_r-I_*|+\norm{f_r-Q_{I_r}}_1\le C_{\Rout}(\delta_0+\eps).
\]
For each fixed $\Rout$ we may take $\delta_0$ small enough that
this is less than the $\delta$ in Lemma~\ref{coercivity} whenever
$\eps\le\delta_0$. Thus
\[
  \norm{f_r-Q_{I_r}}_1^2+\norm{f_r-Q_{I_r}}_2^2
                      \le C\mathcal D_{I_r}(f_r) .
\]
We claim that this last quantity and $L_c$ can be estimated
simultaneously. In fact, since $f$ is a rearrangement of $Q$ and
$C$ is nonnegative with $C(0)=0$,
\[
 \int_{\Hp}\big(C(Q)+Q-C(f_r)-f_r\big)
       =\int_{\{X\le -\Rout\}\cap\Hp}(C(f)+f)\ge L_c .
\]
Thus, by the definition of $\mathcal H$,
\[
 \mathcal D_{I_r}(f_r)+\eta L_c
 \le \mathcal H(Q_{I_r})-\mathcal H(Q)+E(Q)-E(f_r).
\]
To estimate the last difference let us first remove $m_r$ from
the energy of the head. By Lemma~\ref{reflected},
\[
 |E(f_r+m_r)-E(f_r)|
 =\left|\int m_r G(f_r+\tfrac12 m_r)\right|
 \le C\int Y|m_r|\le C_{\Rout}\eps ,
\]
where we have used the height bound before release and
$\norm{m_r}_1\le C\eps$. At time zero this gives also
$E(Q+\eps M)=E(Q)+O_{\Rout}(\eps)$. Conservation of the
energy of $f_r+m_r+w$ now reads
\[
 E(Q)-E(f_r)=E(w)+\int (f_r+m_r)Gw+O_{\Rout}(\eps).
\]
Since $\mu_t\le L_c+C\eps\le C\delta_0$, the first term on the
right is bounded by $C_{\Rout}\sqrt{\delta_0}\,\mu_t$
by \eqref{releasedenergy}. Combining
\eqref{interaction} with our previous estimate of
$\mathcal H(Q_{I_r})-\mathcal H(Q)$ we get
\begin{equation}\label{absorption}
 \mathcal D_{I_r}(f_r)+\eta L_c
 \le C_{\Rout}\eps+
 \left(\frac{C}{\Rout-R_0}
       +C_{\Rout}\sqrt{\delta_0}
       +C_{\Rout}\delta_0(1+|\log\delta_0|)\right)\mu_t .
\end{equation}
We now fix $\Rout$ so that $C/(\Rout-R_0)<\eta/4$
in \eqref{absorption}, and then take $\delta_0$ so small
that the other two coefficients of $\mu_t$ add up to less than
$\eta/4$. Since $\mu_t\le L_c+C\eps$, we get
\[
 \mathcal D_{I_r}(f_r)+\tfrac{\eta}{2}L_c\le C_{\Rout}\eps,
 \qquad |I_r-I_*|\le C_{\Rout}(\eps+\mu_t)
                   \le C_{\Rout}\eps .
\]
In particular \eqref{branch} gives
$\norm{f_r-Q}_1+\norm{f_r-Q}_2\le C_{\Rout}\sqrt\eps$. Taking
finally $\eps$ small we improve both restrictions defining the
interval. At a finite endpoint, \eqref{firstphase} bounds $a'$,
so $a$ has a limit. Smoothness of the solution in the original
coordinates and compactness of its support on finite time intervals
give an $L^1$ limit for $f$. Since $f_r=f\one_{\{X>-\Rout\}}$
almost everywhere, the retained part has a limit as well.
The denominator in \eqref{phase} stays away from zero. The implicit
function theorem therefore continues $a$ past the endpoint, and
the improved inequalities persist by continuity. This proves
continuation for all positive times. Using \eqref{speed} we find
\[
 |a'-W|\le C\left(\sqrt{\mathcal D_{I_r}(f_r)}+L_c+\eps\right)
                +|W_{I_r}-W|
           \le C_{\Rout}\sqrt\eps .
\]
Finally, let $g=f-Q+m$. Since $0\le f-f_r\le1$ in $\Hp$, we have
$\norm{f-f_r}_2^2\le\norm{f-f_r}_1=L_c$. Thus by \eqref{headbounds} and
\eqref{transport},
\[
 \norm{g}_1+\norm{g}_2\le C_{\Rout}\sqrt\eps,\qquad
 \norm{g}_\infty\le C .
\]
In the Biot--Savart integral for the odd extension of $g$ we
integrate separately at distances less than $\sqrt\eps$, between
$\sqrt\eps$ and one, and greater than one. Using Cauchy--Schwarz
in the annulus we get
\begin{align*}
 \norm{u[g]}_\infty
 &\le C\left(\sqrt\eps\,\norm{g}_\infty+
       \left(\int_{\sqrt\eps}^1\frac{\dd r}r\right)^{1/2}
                \norm{g}_2+\norm{g}_1\right)\\
 &\le C_{\Rout}\sqrt{\eps\log(e/\eps)} .
\end{align*}
Since $V-V_0=u[g]-(a'-W)e_1$, this proves \eqref{Czero}.
\end{proof}

\subsection{The wake in the outer problem}\label{sec:alltime-gluing}

Let us see where the loss of vorticity through the section
enters the inner and outer equations. By
Proposition~\ref{head} we have for all $t$
\[
  f_r=f\one_{\{X>-\Rout\}},\qquad
  m_r=m\one_{\{X>-\Rout\}}.
\]
Differentiating along $V$ we have only to differentiate the
common factor $\one_{\{X>-\Rout\}}$, whose derivative
is $V_1\delta_{\{X=-\Rout\}}$, with $\delta_{\{X=-\Rout\}}$
denoting length measure on the section. We write the resulting
terms as $-J_f$ and $-J_m$, where
\[
 J_f=-V_1f\,\delta_{\{X=-\Rout\}},\qquad
 J_m=-V_1m\,\delta_{\{X=-\Rout\}}.
\]
We shall write $J=J_f+J_m$ and $\dd J(s)=J(s)\dd s$.
In particular $I_r$ is locally absolutely continuous and, since
$\int f_r u_2[f_r]=0$,
\[
 I_r'=\int_{\Hp} f_r u_2[m_r+w]-\langle J_f,Y\rangle .
\]
The equation for $a(t)$ does not change since $f_r=f$ on the
support of $\chi$.

We denote by $P(t,s)$ transport of measures by $\Phi_{t,s}$. We
shall need $P(t,s)$ also for $s>t$. Indeed, consider for instance
a particle crossing the section at time $2t$. To locate its
contribution to the head at time $t$ we have to follow it back
from the section for a time $t$. Let $\wev(t)$ denote the
vorticity carried at time $t$ by all the particles with finite
release time.

\begin{proposition}\label{terminal}
Let $h=f_r-Q_{I_r}$ and define the cutoffs and the inner potential
as in Proposition~\ref{gluing}. Then
\begin{align}
 \phi &= \chiin\phiin+\phiout,\notag\\
 \phiout
 &= (W_{I_r}-a')Y+G(\hout+m_r+\Cin+w).
 \label{alltimematch}
\end{align}
The equation for $\hin$ is the first equation in
\eqref{innerouter} with $I=I_r$ and $\mathcal T=hV\cdot\nabla\vartheta$.
The outer equations hold in the sense of distributions,
\begin{equation}\label{transports}
 \begin{aligned}
 (\pa_t+V\cdot\nabla)\hout&=-\mathcal T-J_f,\\
 (\pa_t+V\cdot\nabla)m_r&=-J_m,\qquad
 (\pa_t+V\cdot\nabla)w=J .
 \end{aligned}
\end{equation}
The part of $\wev(t)$ still in the head is given by
\begin{equation}\label{futureduhamel}
 \wev(t)-w(t)=\int_{(t,\infty)}P(t,s)\dd J(s).
\end{equation}
On any compact set $\mathcal K\subset\{X>-\Rout\}$ the
velocity of the wake satisfies, for $j=1,2,\ldots$,
\begin{equation}\label{wakestrain}
 \int_0^\infty \sup_{Z\in\mathcal K}|\nabla^j u[w](t,Z)|\dd t
 \le C_{j,\mathcal K,\Rout}\eps .
\end{equation}
\end{proposition}
\begin{proof}
In \eqref{matching} we have now to replace $m$ by
$m_r+w$ since $\omega=Q_{I_r}+h+m_r+w$. This gives
\eqref{alltimematch}. In the equation for $h$ the only
additional term is the flux through the section,
\[
 (\pa_t+V\cdot\nabla)h
     =b_{I_r}D_{I_r}\phi-I_r'\pa_I Q_{I_r}-J_f .
\]
Now $\vartheta$ is identically one near the supports of
$b_{I_r},\pa_I Q_{I_r}$ and zero near the section. Thus
multiplying by $\vartheta$ we get the same inner equation as
in \eqref{innerouter}, while for the outer part we get
\[
 (\pa_t+V\cdot\nabla)((1-\vartheta)h)
          =-h V\cdot\nabla\vartheta-J_f=-\mathcal T-J_f .
\]
This proves \eqref{transports}, where the three
measures on the section add up to zero.

We interpret the integrals of transported measures by testing
against a bounded continuous function $\varphi$. Thus the integrand
at time $s$ is $\langle J(s),\varphi\circ\Phi_{t,s}\rangle$.
By the change of variables in Lemma~\ref{wakeenergy} its absolute
integral over $t<s\le T$ in the upper half-plane is at most
$\norm\varphi_\infty(\mu_T-\mu_t)$.
For $T>t$ consider the particles with $t<\tau\le T$. At time
$t$ their vorticity can be computed either by bringing them
back from the section or by subtracting from
$R(t)=\wev(t)-w(t)$ the part still in the head at time
$T$, transported back to $t$. Thus
\[
 \int_{(t,T]}P(t,s)\dd J(s)=R(t)-P(t,T)R(T).
\]
Indeed $\wev$ is transported by $V$, since it corresponds
to the fixed set of initial points with $\tau<\infty$, and
hence $(\pa_t+V\cdot\nabla)R=-J$. By preservation of area
and Proposition~\ref{head},
\[
 \norm{P(t,T)R(T)}_{L^1(\Hp)}
       =\int_{\{T<\tau<\infty\}\cap\Hp}|\omega_0|
       =\lim_{s\to\infty}\mu_s-\mu_T\longrightarrow0
       \quad\hbox{as }T\to\infty .
\]
This gives \eqref{futureduhamel}.

For the estimate on $\mathcal K$ we follow the particles
forward from the section, writing
$w(t)=\int_{[0,t]}P(t,s)\dd J(s)$. Let $d$ be the distance
of $\mathcal K$ to the section and put $v=W/2$. For $t\ge s$
the distance to $\mathcal K$ of any particle released at $s$ is
at least $d+v(t-s)$. Thus for $j\ge1$
\begin{align*}
 \int_0^\infty\sup_{\mathcal K}|\nabla^ju[w](t)|\dd t
 &\le C_j\int_{\{\tau<\infty\}\cap\Hp}|\omega_0(Z_0)|
          \left(\int_\tau^\infty
            \frac{\dd t}{(d+v(t-\tau))^{1+j}}\right)\dd Z_0\\
 &=\frac{C_j}{jvd^j}\lim_{t\to\infty}\mu_t.
\end{align*}
This proves \eqref{wakestrain}.
\end{proof}

\subsection{The wake velocity near a particle on the axis}

For $j=0$ the inner integral in the last calculation diverges.
We can first subtract the velocity at one point of the axis
to the right of the section and apply \eqref{wakestrain}
with $j=1$ along segments issuing from this point. The velocity
we subtract is horizontal, hence can be included in the translation
in \eqref{alltimematch}.

Let us do this at a particle $q(t)$ on the axis. In the original
coordinates the section is at $x_1=a(t)-\Rout$, and in
writing the equation for $z=x-q(t)$ we have to estimate
\[
         U_w(t,z)=u[w](t,q(t)+z)-u[w](t,q(t)),
\]
where $w$ also denotes the wake in these coordinates. By oddness
of $w$ in $x_2$ and incompressibility we have
\[
 D_z U_w(t,0)=S_w(t)D_0,\qquad S_w(t)=\pa_{z_1}U_{w,1}(t,0),
 \qquad D_0=\operatorname{diag}(1,-1).
\]
We shall estimate also the time derivative of $U_w$. For this we
need to take into account the particles entering the wake at time
$t$.

\begin{proposition}\label{wakederivatives}
Let $q(t)$ be a particle on the axis, $\dot q(t)=u(t,q(t))$,
and let $B$ be a ball centered at zero. Assume that $q(t)+B$ lies
to the right of the section at horizontal distance at least $d>0$
for all $t\ge0$. For $k=0,1,\ldots$ we have
\begin{equation}\label{variation}
 \int_0^\infty
 \left(\norm{U_w(t)}_{C^k(B)}
       +\norm{\pa_t U_w(t)}_{C^k(B)}\right)\dd t
 \le C_{k,B}\varepsilon ,
\end{equation}
where the constant may depend on $d$. In particular
$\lim_{t\to\infty}U_w(t)=0$ in $C^k(B)$.

For $\zeta$ in a fixed bounded set and $r>0$ small enough that
$r\zeta\in B$ let
\[
 \mathcal R_w(t,r,\zeta)
   =r^{-1}U_w(t,r\zeta)-S_w(t)D_0\zeta .
\]
For $j,k=0,1,\ldots$ there exists $b_{j,k}\ge0$, independent
of $r$, with $\int_0^\infty b_{j,k}(t)\dd t\le C_{j,k}\eps$,
such that
\begin{equation}\label{wakebound}
 \norm{(r\pa_r)^j\mathcal R_w(t,r)}_{C^k_\zeta}
 +\norm{\pa_t(r\pa_r)^j\mathcal R_w(t,r)}_{C^k_\zeta}
 \le r b_{j,k}(t).
\end{equation}
In differentiating with respect to time we keep $z$ fixed in
the first estimate and $r,\zeta$ fixed in \eqref{wakebound}.
\end{proposition}
\begin{proof}
Let us first write $U_w$ in a form in which we can differentiate
in time. We label a particle by the time $s$ and height $Y$ at
which it crossed the section, now allowing $Y$ to be of either
sign. If $Z(t)$ denotes its position in the original coordinates,
put $\xi=q(t)-Z(t)$, suppressing the dependence on $s,Y$. We
have by the change of variables in Lemma~\ref{wakeenergy}
\[
 U_w(t,z)=-\int_0^t\int_{\R}
   \big(K(\xi+z)-K(\xi)\big)[V_1(f+m)](s,-\Rout,Y)\dd Y\dd s .
\]
Writing $A(s)=\int_\R |V_1(f+m)|(s,-\Rout,Y)\dd Y$,
we have by the same change of variables
\[
 \int_0^\infty A(s)\dd s
       =\int_{\{\tau<\infty\}}|\omega_0(Z_0)|\dd Z_0
       =2\lim_{t\to\infty}\mu_t\le C\eps .
\]

At fixed $s,Y$ the difference of the kernels and its derivative
in $t$ are respectively
\[
 \int_0^1 DK(\xi+\theta z)z\dd\theta,\qquad
 \int_0^1 D^2K(\xi+\theta z)[\dot\xi,z]\dd\theta .
\]
Here $|\dot\xi|\le 2\norm{u}_\infty\le C$ and the whole segment
has distance at least $d+W(t-s)/2$ from zero. By homogeneity
of $K$ these two integrals are bounded in $C^k(B)$ by
$C_k(1+t-s)^{-2}$ and $C_k(1+t-s)^{-3}$ respectively. Taking
into account also the upper limit of integration we obtain
\begin{align*}
 \norm{U_w(t)}_{C^k(B)}
   &\le C_k\int_0^t\frac{A(s)}{(1+t-s)^2}\dd s ,\\
 \norm{\pa_t U_w(t)}_{C^k(B)}
   &\le C_k A(t)+C_k\int_0^t\frac{A(s)}{(1+t-s)^3}\dd s .
\end{align*}
Integration first in $t$ from $s$ to infinity gives
\eqref{variation}. The second bound implies the
existence of a limit in $C^k(B)$ and by the first it must be zero.

Finally $U_w(t,0)=0$ and $D_zU_w(t,0)=S_w(t)D_0$, so that
\[
 \mathcal R_w(t,r,\zeta)
 =r\int_0^1(1-\theta)
           D_z^2 U_w(t,\theta r\zeta)[\zeta,\zeta]\dd\theta .
\]
In applying $r\pa_r$ we retain the factor $r$ and use at
most one more space derivative of $U_w$ each time. The same
holds with $\pa_t U_w$ in place of $U_w$. We may thus take
\[
 b_{j,k}(t)=C_{j,k}\big(\norm{U_w(t)}_{C^{j+k+2}(B)}
                +\norm{\pa_t U_w(t)}_{C^{j+k+2}(B)}\big).
\]
\end{proof}

For instance in computing the derivative of $z_1z_2$ the two terms
$S_w z_1z_2$ and $-S_w z_1z_2$ cancel, so that
\begin{equation}\label{product}
 z_2 U_{w,1}(t,z)+z_1 U_{w,2}(t,z)
 =r^2\bigl(\zeta_2\mathcal R_{w,1}
             +\zeta_1\mathcal R_{w,2}\bigr),
 \qquad z=r\zeta .
\end{equation}
Hence the contribution of the wake divided by $r^2$ is bounded by
$Cr b_{0,0}(t)$. We also have
$\int_0^\infty |S_w(t)|\dd t\le C\varepsilon$. The argument
using distance to the section does not apply to the other two
sources $\hout,m_r$ in the outer equation, since they may
come arbitrarily close to $q(t)$. We shall return to this point in
Appendix~\ref{sec:criterion}.

\section{Vorticity gradient growth in the wake}\label{sec:wake}

Consider a short arc of a level line of the marker passing near
$(x_r,0)$, as in Figure~\ref{fig:wake}. We shall choose it so that one of its points remains
near $(x_r,0)$ for all time while another goes to the left with
speed at least $W/2$ after a fixed time. In estimating the gradient
one could use the whole projection of the arc on the $X$-axis.
It is more useful to keep just the part at distances between
$Wt/8$ and $Wt/4$ to the left of the section $X=-\Rout$.
Indeed, none of the vorticity which had crossed the section by
time $t/2$ can be in the interior of this strip at time $t$.

Let us denote by $\nu(A)$ the mass of vorticity in the upper
half-plane which crosses the section at times in a Borel set
$A\subset[0,\infty)$. Thus in the notation of Section~\ref{sec:global}
\[
  \nu(A)=\int_{\{Z_0\in\Hp:\,\tau(Z_0)\in A\}}
              |\omega_0(Z_0)|\dd Z_0 .
\]
The crossing is transversal so that $\tau$ is measurable, and by
Proposition~\ref{head} we have
$\nu([0,t])=\mu_t\le C_{\Rout}\eps$ for all $t$.

\begin{lemma}\label{strip}
There exist $a_*,c>0$ and $0<\beta<\beta'<1$ such that for all
large $t$ the projection of $\{\omega(t)=a_*,\,Y>0\}$ on the
$X$-axis contains an interval $I_t$ of length at least $ct$ with
\[
 \int_{I_t}\int_0^\infty|\omega(t,X,Y)|\dd Y\dd X
 \le \nu([\beta t,\beta't]).
\]
\end{lemma}
\begin{proof}
Put $x_\pm=x_r\pm d_0$ and $D_r=(x_-,x_+)\times(0,b)$. Since
$Q$ vanishes near $(x_r,0)$, $M_Y(x_r,0)=1$ and
$DV_0(x_r,0)=\operatorname{diag}(\lambda_r,-\lambda_r)$, we may
choose $d_0>0$ small and then $b>0$ small so that
\[
 \begin{aligned}
 Q=0,\quad M_Y\ge1/2,\quad \pa_Y V_{0,2}&\le-\lambda_r/2
                                   &&\hbox{in }\overline D_r,\\
 \pm V_{0,1}(x_\pm,Y)&\ge\lambda_r d_0/2 &&(0\le Y\le b).
 \end{aligned}
\]
Fix for a moment $d_0$ and consider the orbit of $(x_-,0)$
under $V_0$. By Lemma~\ref{rear}, $V_{0,1}(X,0)$ is
strictly negative on $[-\Rout,x_-]$. In particular,
if
\[
           T_*>\int_{-\Rout}^{x_-}\frac{\dd X}{-V_{0,1}(X,0)}
\]
this orbit is strictly to the left of the section at time $T_*$.
We want the same to be true for any point of the left side of
$D_r$ under the actual flow. This is possible since up to time
$T_*$ the distance between the two orbits is at most
\[
 e^{T_*\norm{DV_0}_\infty}
      \big(b+T_*\norm{V-V_0}_{L^\infty([0,T_*]\times\R^2)}\big).
\]
Here we choose first $b$ small and then $\eps$ small, using
\eqref{Czero}.

Now $M(X,0)=0$, $M(X,b/2)\ge b/4$ for $x_-\le X\le x_+$.
Thus $M=b/8$ defines a graph over $[x_-,x_+]$ with $0<Y<b/2$.
On this arc $\omega_0=a_*=\eps b/8$.
Could all its points leave $D_r$? The velocity points
strictly outwards on the two vertical sides and strictly inwards
on the top, since $V_{0,2}(X,b)\le-\lambda_r b/2$ and we may
decrease $\eps$ further in \eqref{Czero}. Thus a first
exit can only take place on one of the vertical sides, the axis
being invariant. Count the two endpoints as exiting at time zero. For each
side, the set of points whose first exit is through that side
is relatively open on the arc. Indeed, continuous dependence up to
a finite exit and strict transversality preserve the side of exit
for nearby initial points. The two sets are disjoint and each
contains an endpoint. By connectedness they cannot cover the arc.
This gives a point which never leaves. Compare the argument in
\cite[Appendix~A]{JYZ}.

Let $v_-$ and $v_+$ be lower and upper bounds for $-V_1$ to
the left of the section, with $v_-=W/2$. For $t\ge2T_*$ the
left endpoint has gone a distance at least $v_-t/2$ past the
section. Thus the projection of the arc at time $t$ covers
\[
 I_t=[-\Rout-v_-t/2,-\Rout-v_-t/4].
\]
For a particle carrying vorticity with $X(t)\in I_t$ we have
\[
 \frac{v_-t}{4v_+}\le
 \frac{-\Rout-X(t)}{v_+}\le t-\tau
 \le\frac{-\Rout-X(t)}{v_-}\le\frac t2 .
\]
Changing variables to initial positions gives the assertion
with $\beta=1/2$ and $\beta'=1-v_-/(4v_+)$.
\end{proof}

\begin{proof}[Proof of Theorem~\ref{singlepair}]
For our smooth initial vorticity of compact support the solution
is smooth for all time. The support of the vorticity remains bounded
on finite time intervals by the estimate of $\norm{u(t)}_\infty$ in terms of
$\norm{\omega_0}_1$ and $\norm{\omega_0}_\infty$. Also, by oddness,
\[
 u(0,x)=\int_{\R^2}\big(K(x-y)-K(x)\big)\omega_0(y)\dd y
             =O(|x|^{-2})\qquad\hbox{as }|x|\to\infty .
\]
Thus the kinetic energy is finite and is conserved.

We use the lemma on the whole interval $2^k\le t\le2^{k+1}$,
writing $\omega$ in the moving coordinates. The horizontal
translation leaves all the norms in the statement unchanged.
The important point is that there is a bound for the area of
\[
 E_t=\{(X,Y)\in I_t\times(0,\infty):\omega(t,X,Y)>a_*/2\}
\]
which is summable in $k$. Indeed $\beta=1/2$ and $\beta'<1$ in
the proof of the lemma, so that
\begin{equation}\label{mass}
 \frac{a_*}2\,\sup_{2^k\le t\le2^{k+1}}|E_t|
 \le \nu([2^{k-1},2^{k+1})).
\end{equation}
On summing over $k$ each particle is counted at most twice,
including those which leave at an endpoint of a dyadic interval.
It follows in particular that $|E_t|=o(1)$ and the mean thickness
$|E_t|/|I_t|$ is $o(1/t)$.

On the other hand, on each vertical line through $I_t$ the
function $(\omega-a_*/2)_+$ starts and ends at zero and takes
the value $a_*/2$ somewhere in between. Its total variation
on that line is at least $a_*$. Integrating in $X$ and using
H\"older's inequality we find
\[
 ct\le a_*|I_t|\le\int_{E_t}|\pa_Y\omega|
                \le |E_t|^{1-1/p}\norm{\pa_Y\omega(t)}_p .
\]
This gives the assertion for $p=1$. For $1<p\le\infty$, putting
$S_k=\sup_{2^k\le t\le2^{k+1}}|E_t|$ we have
$B_{p,k}\ge cS_k^{-(1-1/p)}$, where $c$ may depend on $\eps$ and
$\eta$. Hence
\[
 \sum_{k\ge k_0} B_{p,k}^{-1/(1-1/p)}
 \le C_p\sum_{k\ge k_0}\sup_{2^k\le t\le2^{k+1}} |E_t|
 \le \frac{4C_p}{a_*}\nu([0,\infty))<\infty
\]
for $k_0$ large. In particular $B_{p,k}\to\infty$, proving
\eqref{dyadic}.

Let us apply this for $p=\infty$. If for some $t\in[2^k,2^{k+1}]$
we have $\norm{\pa_Y\omega(t)}_\infty<At\log t$, then
$B_{\infty,k}\le A(k+1)\log 2$. For fixed $A>0$ the set
$\mathcal E$ of all such indices $k\ge k_0$ thus satisfies
\[
 \sum_{k\in\mathcal E}\frac1k
 \le 2A\log 2\sum_{k\ge k_0}\frac1{B_{\infty,k}}<\infty .
\]
In particular $\mathcal E$ has density zero, as is seen by
letting first $n$ and then $m$ tend to infinity in
\[
 \frac1n\#\{k\in\mathcal E:k\le n\}
 \le\frac mn+\sum_{k\in\mathcal E,\,k>m}\frac1k .
\]
Since $\sum_{k\ge2}1/(k\log k)$ diverges, for any $A>0$ we must
have $B_{\infty,k}>Ak\log k$ for infinitely many $k$. This proves \eqref{limsup} since
$\log t\,\log\log t\le Ck\log k$ throughout the $k$-th interval.
\end{proof}

For $p=1$ we can also use the smallness of $|E_t|$ if we
allow a logarithmic weight. In fact, applying Jensen's
inequality to $z\log(1+z)$ on $E_t$, where the mean value
of $|\pa_Y\omega|$ is at least $ct/|E_t|$, gives
\[
 \int_{\R^2}|\pa_2\omega(t)|\log(1+|\pa_2\omega(t)|)\dd x
 \ge ct\log\left(1+\frac{ct}{|E_t|}\right)\ge c't\log t
\]
for all large $t$.

\section{The finite-energy construction}\label{sec:finite-assembly}

In Proposition~\ref{amplification} we can prescribe
how long the growth is to last, at the expense of taking the
perturbation sufficiently small. If we now use infinitely many
such perturbations, how do we choose their sizes so that the
estimate for the next pair already gives a large derivative
when we can no longer use the preceding one?

We fix $\eta$ and denote by $U_\eps,\Omega_\eps$ the velocity and
vorticity corresponding to the initial vorticity $Q_\eta+\eps M$ of
\eqref{data}, in the original coordinates. For any two positive
numbers $a,r$ we have another solution given by
\begin{equation}\label{dilation}
 \omega_{a,r}(t,x)=a\Omega_\eps(at,x/r),\qquad
 u_{a,r}(t,x)=ar U_\eps(at,x/r).
\end{equation}
We take all norms in this section over $\R^2$. Notice that
$\norm{U_\eps(0)}_2$ is bounded independently of $\eps$. In fact
$\Omega_\eps(0)$ is odd in the second variable and supported in a
fixed ball. We can then replace $K(x-y)$ in \eqref{euler} by
$K(x-y)-K(x)$ for $|x|$ large, which gives
$U_\eps(0,x)=O(|x|^{-2})$. A change of variables in
\eqref{dilation} yields
\begin{align}
 \norm{\omega_{a,r}(0)}_1+\norm{u_{a,r}(0)}_2&\le C ar^2,\label{amplitudes}\\
 \norm{D^m\omega_{a,r}(0)}_2^2&\le C_m a^2 r^{2-2m}
 \qquad(m\ge0).\label{radii}
\end{align}
Let us write $\lambda_\eta=\lambda_{r,\eta}$ for the strain at the
rear point to avoid confusion with the radius $r$. Along the curve
$x=rq_\eps(at)$ of the rescaled flow we get from \eqref{growth}
\begin{equation}\label{scaled}
 |\pa_2\omega_{a,r}(t,x)|
 \ge c_1(a/r)\eps e^{\lambda_\eta at}
 \qquad(0\le at\le c_\eta\eps^{-1/2}).
\end{equation}
Indeed, $\eps(at)^2\le c_\eta^2$ in this range. Observe that in
\eqref{scaled} we can decrease $r$ as much as we
please without changing the exponent. The restriction on how small
we may take $r$ comes from \eqref{radii}.

\subsection{Separation of the dipoles}

We now have to place the pairs so that each retains the
estimate \eqref{scaled} during its own time interval. It is
enough to compare the gradients along one curve for each
pair. We use the separation argument of Chen and Zhang
\cite[Lemma~2.4]{CZ}.

\begin{lemma}\label{separate}
Let $U_j$ be smooth solutions of the Euler equations in every
$H^m(\R^2)$, with vorticities $\omega_j$ of compact support at
$t=0$. Assume that
\begin{equation}\label{summability}
 \sum_j\bigl(\norm{U_j(0)}_2+\norm{\omega_j(0)}_1\bigr)<\infty,\qquad
 \sum_j\norm{\omega_j(0)}_{H^m}^2<\infty\quad(m\ge0).
\end{equation}
Given an increasing sequence $S_j>0$ and compact curves
$\mathcal K_j\subset [0,S_j]\times\R^2$, there exist $d_j\to\infty$
such that the functions $\omega_j(0,x-d_je_1)$ have mutually
disjoint supports and the solution with initial vorticity
$\sum_j\omega_j(0,x-d_je_1)$ satisfies
\begin{equation}\label{intervals}
 |\nabla\omega(t,x+d_je_1)-\nabla\omega_j(t,x)|\le1
 \qquad((t,x)\in\mathcal K_j).
\end{equation}
\end{lemma}

\begin{proof}
Fix $S<\infty$ and consider first two solutions $A,B$ as in
the statement. Let $B_d(t,x)=B(t,x-de_1)$ and let $U$ be the
solution with initial value $A(0)+B_d(0)$. We shall use also
in Section~\ref{sec:prescribed-proof} the fact that for all integers $q,m\ge0$
\begin{equation}\label{twopairs}
 \max_{0\le t\le S}\norm{\pa_t^q(U-A-B_d)(t)}_{H^m}\to0
                       \quad\hbox{as }d\to\infty .
\end{equation}
For $q=0$ we shall estimate the difference in $L^2$ and then
interpolate. We first check that the higher norms stay bounded
as $d\to\infty$. The initial vorticity is a sum of two translates,
so its $L^1$ and $L^\infty$ norms and the $L^\infty$ norm
of its gradient are bounded independently of $d$. The argument
leading to \eqref{classical} thus gives a bound for
$\norm{DU}_\infty$ on $[0,S]$, independent of $d$. By the
energy estimate \cite{MB}
\[
 \frac d{dt}\norm{U}_{H^{m+5}}^2\le C_m\norm{DU}_\infty\norm{U}_{H^{m+5}}^2
\]
the same holds for $\norm{U}_{H^{m+5}}$.

Let $w=U-A-B_d$. Subtracting the equations, multiplying by $w$
and integrating, we find
\[
 \frac12\frac d{dt}\int |w|^2
 =-\int w\cdot\big[(w\cdot\nabla)(A+B_d)\big]
   -\int w\cdot\big[(A\cdot\nabla)B_d+(B_d\cdot\nabla)A\big] .
\]
Here we used $\operatorname{div}w=\operatorname{div}U=0$.
The first integral on the right is bounded by $C_S\int|w|^2$.
In the second we can use dominated convergence. For instance
\[
 \int_0^S\int |A|^2\,|DB(t,x-de_1)|^2\dd x\dd t\to0
\]
since $DB(t,\cdot)$ tends to zero at infinity and the integrand
is bounded by $C_S|A|^2$. For the other product we first translate
by $de_1$. Thus \eqref{twopairs} for $q=0$ follows from Gronwall's
inequality, using $w(0)=0$ and Cauchy--Schwarz in the last integral.

Suppose now that \eqref{twopairs} holds up to order $q$ in time
for every $m$. Applying the Leray projection to the equation for
$w$, we see that $\pa_t w$ is the negative of the projection of
\[
 (U\cdot\nabla)w+(w\cdot\nabla)(A+B_d)
            +(A\cdot\nabla)B_d+(B_d\cdot\nabla)A .
\]
Differentiate $q$ times in $t$. In the first two terms write
$U=A+B_d+w$. Each product then contains a derivative of $w$ of
order at most $q$ in time, possibly $w$ itself. It tends to zero
in $H^m$ by the induction hypothesis, applied also with $m$
replaced by $m+2$ and $m+3$.

In the remaining terms we must estimate products of the form
$g(t,x)h(t,x-de_1)$, where $g,h$ are derivatives of $A,B$.
By the projected Euler equations both are continuous in $t$ with
values in every $H^m$. Given $0<\delta<1$, we can thus approximate
all their values on $[0,S]$ in $H^{m+2}$ to within $\delta$ by a
finite collection of smooth functions of compact support. For large
$d$ the products of the approximating functions vanish. Since
$H^{m+2}$ is an algebra, the error in each product is at most
$C_S\delta$ in $H^m$. This proves \eqref{twopairs} at order
$q+1$ by boundedness of the Leray projection in $H^m$.

In adding the $j$-th pair take for $A$ the solution obtained
from the first $j-1$ initial data, $B=U_j$ and $S=S_j$. There
are only finitely many curves to consider, all compact. Besides,
the supports of the two vorticities stay bounded up to time
$S_j$. Hence for $d$ large the vorticity of $A$ vanishes near
the translated $j$-th curve and that of $B_d$ near all previous
curves. On each of them we make at this step an error in the
gradient of at most
\[
       \norm{\nabla\operatorname{curl}w}_\infty\le C\norm{w}_{H^4}.
\]
Take $d_j=d$ so large that this is less than $2^{-j}$ for
$0\le t\le S_j$ and that the new initial support lies outside
$B_j(0)$ and to the right of all preceding ones. The error on
the $i$-th curve is then at most $\sum_{j\ge i}2^{-j}\le1$.

To pass to the limit observe that the initial vorticities converge
in $L^1$ and in every $H^m$ by \eqref{summability}.
Indeed, for integer $m$ the derivatives up to order $m$ of distinct
initial vorticities have disjoint supports, hence are orthogonal
in $L^2$. The remaining orders follow by inclusion. The velocities converge at $t=0$
in $L^2$ by the first condition there, and hence in every $H^{m+1}$
by the identity $\norm{\nabla u}_{H^m}=\norm{\operatorname{curl}u}_{H^m}$
for divergence-free fields. We use global solvability of the
two-dimensional Euler equations and continuous dependence in $H^4$
on each finite time interval \cite{MB}, to conclude
\eqref{intervals}.

For completeness, the limiting velocity is given by \eqref{euler}.
Indeed the vorticity remains in $L^1\cap L^\infty$ by transport.
The Biot--Savart integral is absolutely convergent and goes to zero
as $|x|\to\infty$. To see the latter assertion one first integrates
over a fixed ball and estimates the contribution of the vorticity
$g$ outside it by $C\norm{g}_1^{1/2}\norm{g}_\infty^{1/2}$, which can be
made arbitrarily small by enlarging the ball. The difference of the
two velocities is thus harmonic and vanishes at infinity. We also
have conservation of the kinetic energy.
\end{proof}

\subsection{Choice of the scales and time intervals}

\begin{proof}[Proof of Theorem~\ref{finiteenergy}]
Recall the definition of $B,L$ in \eqref{logscale}.
We intend to use the $j$-th dipole at times $t$ for which $L(t)\ge j$.
Since $B(s)/s$ is decreasing for $s$ large, it will suffice in
\eqref{scaled} to have amplitude $B(j)/j$. We take
for the amplitude and the radius, respectively,
\begin{equation}\label{scales}
 a_j=\frac{B(j)}{j},\qquad
 \rho_j=\bigl[B(j)(\log j)^2\bigr]^{-1/2}.
\end{equation}
The reason for the choice of $\rho_j$ is that, by
\eqref{amplitudes} and \eqref{radii}, the two
quantities we need to sum are
\[
 a_j\rho_j^2=\frac{1}{j(\log j)^2},\qquad
 a_j^2\rho_j^{2-2m}
    =j^{-2}B(j)^{m+1}(\log j)^{2m-2}.
\]
The second is $j^{-2+o(1)}$ for any fixed $m$, since $B(j)=j^{o(1)}$.
Thus \eqref{summability} holds.

Let us now see for how long we can use each pair. A convenient
choice of successive times is
\[
 S_j=E_j^2,\qquad E_0>e,\qquad E_{j+1}=\exp E_j .
\]
We take $j$ large and use the $j$-th pair from $S_{j-1}$ to
$S_j$. Indeed, we have
\[
          L(S_{j-1})\ge2+\log_*E_{j-1}\ge j .
\]
Writing $T_j=a_jS_j$, we choose $\eps_j=(c_\eta/(2T_j))^2$
in \eqref{dilation}. At time $S_j$ we are still within
the range of validity of \eqref{scaled}. At the
other end of the interval we have
\[
 \log\frac{\rho_j}{c_1 a_j\eps_j}
      =4E_{j-1}+O(\log j)=o(a_jS_{j-1}),
\]
since $a_jS_{j-1}\ge E_{j-1}^2/j$. This is the reason for
squaring $E_j$. Thus for all $S_{j-1}\le t\le S_j$ we get
\[
 |\pa_2\omega_{a_j,\rho_j}(t,\rho_j q_{\eps_j}(a_jt))|
 \ge c_1\frac{a_j}{\rho_j}\eps_j e^{\lambda_\eta a_jt}
 \ge e^{\lambda_\eta a_jt/2}.
\]

We apply Lemma~\ref{separate} starting at a sufficiently
large $j_0$, taking
\[
 \mathcal K_j=\big\{(t,\rho_j q_{\eps_j}(a_jt)):
                          S_{j-1}\le t\le S_j\big\}.
\]
This gives us the initial vorticity
\[
 \omega_0(x)=\sum_{j\ge j_0}
  a_j[Q_\eta+\eps_j M]\!\left(\frac{x-d_je_1}{\rho_j}\right),
\]
odd in $x_2$ and of noncompact support. On $[S_{j-1},S_j]$ we have
\[
 \norm{\nabla_x\omega(t)}_\infty
       \ge e^{\lambda_\eta a_jt/2}-1\ge e^{\lambda_\eta a_jt/4}
\]
by \eqref{intervals}, since $a_jS_{j-1}\to\infty$.
Now $a_j\ge B(L(t))/L(t)$, which proves
\eqref{finiterate} for all $t\ge S_{j_0-1}$.
\end{proof}

Observe that the same choice \eqref{scales} works
if $\eps_j$ is of order $T_j^{-\alpha}$ for any fixed $\alpha>0$
for which the estimate holds up to $T_j$. Indeed $\alpha\log T_j=O(E_{j-1})=o(a_jS_{j-1})$.
This applies in particular to the perturbations of the Lamb dipole
in \cite[Proposition~4.1]{CZ}.

\section{The prescribed-rate construction}\label{sec:prescribed-proof}

Let $F$ be as in Theorem~\ref{prescribed} and fix $T\ge4$. We
want to find a perturbation of $Q_\eta$ for which the gradient of
the vorticity is larger than $F(T)$ for $T-\frac12\le t\le T$.
At first sight it would suffice to take $\eta$ sufficiently small
in Proposition~\ref{amplification}, since
$\lambda_{r,\eta}\to\infty$ as $\eta\to0$. The difficulty is that
we would have to take $\eps\le c_\eta^2/T^2$, and we do not know
how small $c_\eta$ becomes as $\eta\to0$.

We shall use here the freedom of taking dipoles of arbitrarily large
size. In the coordinates of $Q_\eta$ we place a marker of amplitude
$A$ in a ball of radius $h$ about the rear stagnation point. We
can make its effect on the motion of the dipole as small as we
please by taking $h$ small, even for $A$ fixed. The initial slope
at the point will be $A/h$. After dilating the dipole by $1/h$
this slope becomes $A$, while the rate at which it grows remains
the same. The estimate which makes this possible is
\eqref{interpolation} below.

\subsection{A dipole with a small marker}

Let $Q=Q_\eta$, $W=W_\eta$ and let $q=z_{r,\eta}$ be the rear
stagnation point. For the velocity $V_0=u[Q]-We_1$ we have
\[
       V_0(q)=0,\qquad DV_0(q)=
       \begin{pmatrix}\lambda&0\\0&-\lambda\end{pmatrix},
       \qquad \lambda=\lambda_{r,\eta}.
\]
We take $b>0$ small enough so that on $B_{4b}(q)$
\[
       Q=0,\qquad |DV_0(x)-DV_0(q)|\le1 ,
\]
using the operator norm for matrices. Let $N$ be a fixed smooth
function vanishing outside the unit disk, odd in $Y$ and positive
in the open upper half-disk, with $N_Y(0)=1$, $\norm{N}_\infty\le1$.
For $0<h<b$ and $0<A\le1$ we take
\begin{equation}\label{smallmarker}
              \omega(0,x)=Q(x)+A N\left(\frac{x-q}h\right).
\end{equation}
As before we write $\omega=f+m$ for the functions obtained by
transporting the two summands by $V=u[f+m]-We_1$.

Notice the distinction between the two errors in the velocity
$V-V_0=u[f-Q]+u[m]$. For $m$ we know at once that
\[
   \norm{m(t)}_p=Ah^{2/p}\norm{N}_p,\quad 1\le p\le\infty,\qquad
   \norm{u[m]}_\infty\le C\norm{m}_1^{1/2}\norm{m}_\infty^{1/2}\le CAh .
\]
For $e=f-Q$ all we use is that
$\norm{u[e]}_\infty\le C(\norm{e}_1+\norm{e}_\infty)$ and
\[
              e_t+V\cdot\nabla e=-(u[e]+u[m])\cdot\nabla Q ,
              \qquad e(0)=0 ,
\]
where we have used that $V_0\cdot\nabla Q=0$.
For $p=1,\infty$ we get
\[
 \norm{e(t)}_p\le \norm{\nabla Q}_p\int_0^t
               \big(\norm{u[e](s)}_\infty+C Ah\big)\dd s .
\]
Adding and using Gronwall's inequality we conclude that
\begin{equation}\label{coreerror}
 \sup_{0\le t\le T}
 \bigl(\norm{e(t)}_1+\norm{e(t)}_\infty+\norm{V(t)-V_0}_\infty\bigr)
 \le C_{\eta,T}Ah .
\end{equation}

Let $x(t)$ be any particle of the flow of $V$. If $x_0(t)$
is a particle of the flow of $V_0$, by \eqref{coreerror}
and the Lipschitz continuity of $V_0$ we find
\[
 |x(t)-x_0(t)|\le C_{\eta,T}\big(|x(0)-x_0(0)|+Ah\big).
\]
We apply this first with $x(0)\in\supp Q$, $x_0(0)=x(0)$,
and then with $|x(0)-q|\le h$, $x_0(0)=q$. Since $\supp Q$
and the point $q$ are invariant under the flow of $V_0$, by
taking $h$ small, independently of $A$, we get
\[
       \supp f(t)\cap B_{3b}(q)=\varnothing,\qquad
       \supp m(t)\subset B_b(q),\qquad 0\le t\le T ,
\]
and $\supp f(t)$ stays a positive distance from the axis.

Here the frame moves at the fixed speed $W$ and $e=f-Q$
need not have zero impulse. To estimate its velocity on the marker
we use the separation just proved. Since
$\supp e(t)\subset\supp f(t)\cup\supp Q$ is disjoint from $B_{3b}(q)$,
we may differentiate the Biot--Savart kernel under the integral for
$x\in B_{2b}(q)$. For $j\ge1$ this gives
\[
 \sup_{B_{2b}(q)}|D^ju[e](t)|
 \le C_j b^{-1-j}\norm{e(t)}_1\le C_{\eta,T,j}Ah .
\]
Taking $h$ small enough for $j=1$ we get on the support of $m$
\[
          |DV_0+Du[e]-DV_0(q)|\le2 .
\]
In particular $|DV_0+Du[e]|\le\lambda+2$ and
$\pa_X(V_0+u[e])_1\ge\lambda-2$ there.

For the other part notice that already at $t=0$ the value of
$\norm{Du[m]}_\infty$ is independent of $h$. We give the estimate
which will determine our choice of $A$. For any smooth function
$g$ of compact support one has
\begin{equation}\label{interpolation}
         \norm{Du[g]}_\infty^2\le C\norm{g}_2\norm{Dg}_\infty .
\end{equation}
Compare \cite[Lemma~5.1, (5.2)]{CZ} for an estimate on the torus.
In the plane let $\chi$ be a smooth radial function equal to one
in the unit disk, vanishing outside the disk of radius two,
and set $\chi_s(x)=\chi(x/s)$. Write
\[
 Du[g]=(\chi_s K)*Dg+D\big((1-\chi_s)K\big)*g .
\]
Since $\chi K$ is integrable and $D((1-\chi)K)$ is square
integrable, scaling gives
\[
 \norm{Du[g]}_\infty
 \le s\norm{\chi K}_1\norm{Dg}_\infty
       +s^{-1}\norm{D((1-\chi)K)}_2\norm{g}_2 .
\]
We get \eqref{interpolation} on taking
$s^2=\norm{g}_2/\norm{Dg}_\infty$ if $g\ne0$.

Let us see how large we can take $A$ if we want
$\norm{Du[m]}_\infty\le1$ up to time $T$. As long as this is the
case we have $|DV|\le\lambda+3$ on $\supp m$, so that by
transport
\[
 \norm{Dm(t)}_\infty\le\frac Ah\norm{DN}_\infty e^{(\lambda+3)t},
 \qquad \norm{m(t)}_2=Ah\norm{N}_2 .
\]
In the product of these two quantities the powers of $h$ cancel
and we obtain
\[
       \norm{Du[m](t)}_\infty\le C A e^{(\lambda+3)t/2},
\]
with $C$ depending only on $N$. Thus we can take
\begin{equation}\label{amplitude}
        A=a_*e^{-(\lambda+3)T/2},\qquad 0<a_*\le1,\quad Ca_*\le\tfrac12 .
\end{equation}
Indeed, by \eqref{interpolation} the norm in question
is at most $1/2$ initially, and were it to reach one for the
first time at some $t\le T$ we would still have the bound $1/2$
at that time.

The factor $1/2$ in the exponent of \eqref{amplitude} is
important. To see this, follow the particle $x(t)$ starting
at $q$. It stays on the axis by symmetry and in $B_b(q)$ by
our choice of $h$. Although $m(0,q)=0$, we have $q\in\supp m(0)$
and hence $x(t)\in\supp m(t)$ by transport. Since
$\norm{Du[m]}_\infty\le1$, we still have
$\pa_X V_1(t,x(t))\ge\lambda-3$. Now $N_Y(0)=1$, so that
\eqref{axis} gives
\[
 \pa_Y\omega(t,x(t))=\frac Ah
  \exp\left(\int_0^t\pa_X V_1(s,x(s))\dd s\right)
     \ge\frac Ah e^{(\lambda-3)t}.
\]
Going back to the fixed coordinates and dilating by $r=h^{-1}$
we obtain a solution with a marker of initial radius one,
\[
 \widetilde\omega(t,x)=\omega(t,hx-Wt e_1),\qquad
 \widetilde u(t,x)=h^{-1}u[\omega](t,hx-Wt e_1).
\]
Since $\pa_2\widetilde\omega(t,x)=h\pa_Y\omega(t,hx-Wt e_1)$
we have
\begin{equation}\label{isolated}
 \pa_2\widetilde\omega\left(t,\frac{x(t)+Wt e_1}{h}\right)
   \ge A e^{(\lambda-3)t}\qquad(0\le t\le T).
\end{equation}
Taking $\lambda\ge36$ and recalling that $T\ge4$, we see that
for $T-\frac12\le t\le T$ the right hand side is at least
\[
 a_*\exp\big((\lambda-3)(T-\tfrac12)-\tfrac12(\lambda+3)T\big)
              \ge a_* e^{\lambda T/4}.
\]

\subsection{Bounds at earlier times}

What happens to the solutions just constructed on a fixed time
interval as $T\to\infty$? Consider the first derivative of the
marker after dilation. For
$0\le t\le T/4$ we have already proved that it is bounded by
\[
       A\norm{DN}_\infty e^{(\lambda+3)t}
          \le a_*\norm{DN}_\infty e^{-(\lambda+3)T/4}.
\]
For higher derivatives we have to shorten this interval. How
much we shorten it will depend only on the order of the
derivatives we want to estimate.

\begin{lemma}\label{derivatives}
Let $k\ge1$ be an integer and consider the solution with initial
datum \eqref{smallmarker} and amplitude
\eqref{amplitude}, after dilation by $h^{-1}$.
Denote the corresponding core and marker vorticities by
$\widetilde f,\widetilde m$. In both estimates below we take
$0<h<h_0(\eta,T,k)$ sufficiently small. Then
\[
 \sup_{0\le t\le T}\norm{D^j\widetilde f(t)}_\infty
 \le C_{\eta,T,j}h^j,\qquad 1\le j\le k.
\]
There is a constant $C_k$ independent of $\eta,T,h$ such that if
\[
 T\ge4C_k k,\qquad C_k a_*e^{-(\lambda+3)T/4}\le\tfrac12,
\]
we have for $0\le t\le k$,
\[
 Y_k(t):=\sum_{j=1}^k
 \big(\norm{D^j\widetilde m(t)}_1+\norm{D^j\widetilde m(t)}_\infty\big)
 \le C_k a_* e^{-(\lambda+3)T/4}.
\]
\end{lemma}
\begin{proof}
Let us first estimate the derivatives of $f$ in the scale of
$Q$. The large derivatives of $m$ near $q$ do not enter this
estimate, since on $\supp f(t)$ we have
\[
 |D^ju[m](t,x)|\le\int_{\supp m(t)} |D^jK(x-y)|\,|m(t,y)|\dd y
     \le C_j b^{-1-j}\norm{m(t)}_1\le C_{\eta,j}Ah^2
\]
by the separation of the two supports. For $Du[f]$ we use the
logarithmic estimate with $\norm{f(t)}_1=\norm{Q}_1$ and
$\norm{f(t)}_\infty=\norm{Q}_\infty$. Writing $\dd^+/\dd t$
for the upper right derivative, we obtain along the flow
\[
 \frac{\dd^+}{\dd t}\log(1+\norm{Df}_\infty)
 \le\norm{Du[f]}_\infty+C_\eta Ah^2
 \le C_\eta\big(1+\log(1+\norm{Df}_\infty)\big),
\]
which bounds both $\norm{Df}_\infty$ and $\norm{Du[f]}_\infty$ on
$[0,T]$ independently of $h$.

For the higher derivatives we need only the elementary estimate
\[
 \norm{D^ju[f]}_\infty
 \le C\big(\norm{D^jf}_1+\norm{D^jf}_\infty\big)
 \le C_\eta\norm{D^jf}_\infty ,
\]
where we have used that the area of $\supp f(t)$ is that of
$\supp Q$. Indeed, for $j\ge2$ the only terms of order $j$ in
the equation along the flow for $D^jf$ are products of $DV$
with $D^jf$ and of $D^jV$ with $Df$. If the derivatives of $f$
up to order $j-1$ are bounded, we thus have
\[
 \frac{\dd^+}{\dd t}\norm{D^jf}_\infty
       \le C_{\eta,T,j}(1+\norm{D^jf}_\infty).
\]
Since $f(0)=Q$, we obtain $\norm{D^jf(t)}_\infty\le C_{\eta,T,j}$
by induction, which gives the first assertion on multiplying
by $h^j$.

In estimating the marker it is convenient to work directly in
the new scale. Since the velocity is multiplied by $1/h$,
we gain a power of $h$ only from the second derivative on.
For the first derivative we use the estimate preceding
\eqref{interpolation} and get on $\supp\widetilde m$
\[
   |Du[\widetilde f]|\le\lambda+2,\qquad
   |D^ju[\widetilde f]|\le C_{\eta,T,j}h^{j-1}\quad (2\le j\le k).
\]
By taking $h$ smaller if necessary, we can thus bound all these
derivatives of order two or more by one. To see which of them
are needed let us write the equation for $D^\alpha\widetilde m$,
$1\le|\alpha|\le k$,
\[
 (\pa_t+\widetilde u\cdot\nabla)D^\alpha\widetilde m
     =-\sum_{0<\beta\le\alpha}\binom{\alpha}{\beta}
          D^\beta\widetilde u\cdot\nabla D^{\alpha-\beta}\widetilde m .
\]
In this sum both factors have at least one derivative. Thus on
the support of the second factor we can estimate the first one by
$\lambda+2+C Y_k$, since
\[
 \norm{K*D^\beta\widetilde m}_\infty
 \le C(\norm{D^\beta\widetilde m}_1+\norm{D^\beta\widetilde m}_\infty).
\]
Summing the $L^1$ and $L^\infty$ estimates we get
\[
     \frac{\dd^+}{\dd t}Y_k\le C_k(1+\lambda+Y_k)Y_k,\qquad
             Y_k(0)\le C_k A ,
\]
since $\widetilde m(0)$ is a translate of $AN$. Up to a first
time $t\le k$ at which $Y_k=1$ we would have
\[
 Y_k(t)\le C_k a_*\exp\left(-\tfrac12(\lambda+3)T+
                            C_k(\lambda+2)k\right)
       \le C_k a_*e^{-(\lambda+3)T/4}\le\tfrac12 ,
\]
which proves the lemma.
\end{proof}

\subsection{The initial data and the Biot--Savart law}

We can now choose the dipoles successively. Each initial vorticity
is nonnegative in $\Hp$, and we translate the dipoles along the
axis. In the separation argument we use compactness of the support
of each initial vorticity and decay of its velocity at infinity.
In particular we do not need the compact support of the initial
stream functions assumed in \cite[Proposition~6.3]{CZ}.

\begin{proof}[Proof of Theorem~\ref{prescribed}]
Let $T_n=(n+n_0)/2$, $n\ge0$, with $n_0$ a large integer.
For fixed $k$ and all large $n$ we have
\[
 4C_k k\le T_n,\qquad C_k a_*e^{-39T_n/4}\le2^{-n-3},
\]
since $39/8>\log 2$. Increasing $n_0$ we may assume this holds
for $k=1$ and all $n\ge1$. Let $k_n$ be the largest integer
$\le T_n$ for which both inequalities hold for $k=1,\ldots,k_n$.
Then $k_n\to\infty$ and for $\lambda\ge36$ we can apply
Lemma~\ref{derivatives} with $k=k_n$.

For comparison with the rate in \cite[(6.5)]{CZ}, put
$F_*(t)=\max\{F(t),\exp(e^{2t/\pi})\}$. For the $n$-th dipole we have to
satisfy two conditions, one at times $t\le k_n$ and the other
at $T_{n-1}\le t\le T_n$. By Proposition~\ref{rearscale}
we can take $\eta_n\to0$ so that $\lambda=\lambda_{r,\eta_n}\ge36$
and $a_*e^{\lambda T_n/4}\ge 8F_*(T_n)$. With $T=T_n$ and $A=A_n$
given by \eqref{amplitude}, for all sufficiently small $h$
we have on the curve in \eqref{isolated}
\[
 \pa_2\widetilde\omega\ge a_*e^{\lambda T_n/4}
              \ge8F_*(T_n),\qquad T_{n-1}\le t\le T_n .
\]
This choice of $\lambda$ also gives
$Y_{k_n}(t)\le C_{k_n}a_*e^{-39T_n/4}\le2^{-n-3}$ for $t\le k_n$.
It remains to make the derivatives of the core equally small.
Here it does not matter how large the constants in the first
part of the lemma are, since with $\eta_n,A_n$ fixed we can
still take $h=h_n$ as small as we please. We take it small
enough for the preceding estimates to hold and for
\[
       C_{\eta_n,T_n,j}h_n^j\le2^{-n-3},\qquad 1\le j\le k_n ,
\]
requiring also $h_n<h_{n-1}/2$ for $n\ge2$. This gives the
increasing radii $r_n=h_n^{-1}$ of Figure~\ref{fig:dipoles}.

Denote by $u_n,\omega_n$ the velocity and vorticity of the
$n$-th pair in fixed coordinates after dilation.
With $q_n=z_{r,\eta_n}$ as in Figure~\ref{fig:dipoles}, we have
\[
      \omega_n(0,x)=Q_{\eta_n}(x/r_n)+A_n N(x-r_nq_n).
\]
In particular all the markers now have radius one.
By \eqref{smallmarker} the two summands in $\omega_n(0)$ have
disjoint supports, are odd in $x_2$ and take values in $[0,1]$
in $\Hp$. In particular the circulation is zero. As in
Section~\ref{sec:finite-assembly}, $u_n(0,x)=O_n(|x|^{-2})$ at
infinity and $u_n$ belongs to every $H^m(\R^2)$ on each finite
time interval. Adding the bounds for the derivatives of the
core and the marker we have
\[
 \norm{D^j\omega_n(t)}_\infty\le 2\cdot2^{-n-3}
        \qquad(1\le j\le k_n,\quad 0\le t\le k_n).
\]
On the curve in \eqref{isolated} we have
$\pa_2\omega_n\ge8F_*(T_n)$ for $T_{n-1}\le t\le T_n$.

We follow the separation argument of \cite[Lemma~2.4]{CZ}.
Besides preserving the estimate on each curve we want the
successive velocities to converge with all their derivatives
on compact sets in space and time.

Let $U^{(0)}=0$ and denote by $U^{(n)}$ the velocity with initial
vorticity $\sum_{i=1}^n\omega_i(0,x-d_i e_1)$. By Sobolev embedding we may fix $C\ge1$ such that
\[
       \norm{v}_\infty+\norm{\nabla\operatorname{curl}v}_\infty
                    \le C\norm{v}_{H^4(\R^2)} .
\]
Suppose we have already chosen $d_1,\ldots,d_{n-1}$. Take
$\rho_n$ such that $\supp\omega_n(0)\subset B_{\rho_n}(0)$.
Writing $M_n=\norm{\omega_n(0)}_1$ we take $d_n>n$ so large that
$B_{\rho_n}(d_ne_1)$ lies to the right of the preceding disks and
\[
            \rho_n<d_n/4,\qquad M_n/d_n\le 2^{-n}.
\]
Put $w_n=U^{(n)}-U^{(n-1)}-u_n(t,\cdot-d_ne_1)$. We also
require, for $0\le t\le T_n$,
\begin{align*}
 C\sum_{q=0}^n\norm{\pa_t^q w_n(t)}_{H^{n+5}}&\le2^{-n},\\
 \sum_{q+|\alpha|\le n}\sup_{|x|\le n}
       |\pa_t^qD^\alpha u_n(t,x-d_ne_1)|&\le2^{-n},\\
 \sup_x\frac{|u_n(t,x-d_ne_1)|}{\log(2+|x|)}&\le2^{-n}.
\end{align*}
The first inequality follows for all sufficiently large $d_n$ by
\eqref{twopairs} with $A=U^{(n-1)}$, $B=u_n$ and $S=T_n$.
For the second, each derivative of $u_n$ in the sum tends to zero
at spatial infinity uniformly in $t$, since its values for
$0\le t\le T_n$ form a compact set in $H^2(\R^2)$.
For the last, according as $|x|\ge d_n/2$ or $|x|<d_n/2$,
we bound the quotient by
\[
 \frac{\norm{u_n(t)}_\infty}{\log(2+d_n/2)}
 \qquad\hbox{or}\qquad
 \frac1{\log 2}\sup_{|z|\ge d_n/2}|u_n(t,z)|.
\]
Both tend to zero uniformly in $t$. Given $H$ as in the
statement, we impose the last inequality also with $H(|x|)$
in the denominator. The same argument applies with $H(d_n/2)$
and $H(0)$ in place of $\log(2+d_n/2)$ and $\log 2$.

In choosing $d_n$ we also take the vorticity supports of the
two solutions away from each other's curves up to time $T_n$,
as in the proof of Lemma~\ref{separate}. Thus
after placing $N$ pairs the error in the gradient on the
$n$-th curve is at most $\sum_{i=n}^N2^{-i}\le1$, see also
\cite[Lemma~2.4, (2.10)]{CZ}.

To pass to the limit write
\[
 U^{(N)}(t,x)=\sum_{n=1}^N\big(u_n(t,x-d_ne_1)+w_n(t,x)\big).
\]
On any fixed compact set in space and time the series converges
with all its derivatives. Indeed, for each fixed $q,\alpha$ the
bounds above and Sobolev embedding give a bound $C_{q,\alpha}2^{-n}$
for $\pa_t^qD^\alpha$ of the $n$-th summand there for all large
$n$. Denote the limit by $u$ and let $\omega=\operatorname{curl}u$.
We have $\operatorname{div}u=0$ and $\pa_t\omega+u\cdot\nabla\omega=0$.
Thus $\pa_tu+(u\cdot\nabla)u$ has zero curl in $\R^2$ and is
equal to $-\nabla p$ for a smooth pressure $p$.

For each finite sum the initial vorticity is odd in $x_2$ and
lies between zero and one in $\Hp$ by disjointness of the
supports. By symmetry the axis is invariant, so these properties
hold for all $t$ by transport and pass to the limit. To bound
$D^j\omega$ on the whole plane for $0\le t\le S$ and $j\ge1$
fixed, we use that $k_n\ge\max\{S,j\}$ for all large $n$. Then
\[
 \norm{D^j\omega_n(t)}_\infty+
 \norm{D^j\operatorname{curl}w_n(t)}_\infty\le C_j2^{-n}
\]
by the early derivative estimate and Sobolev embedding. Summing
gives the first bound in \eqref{regularity}. Letting $N\to\infty$
on the $n$-th curve we find
\[
 \norm{\nabla_x\omega(t)}_\infty\ge8F_*(T_n)-1\ge F(t)
                         \qquad(T_{n-1}\le t\le T_n).
\]
This proves \eqref{anyrate}.

We still have to verify the formula for $u$ in \eqref{euler}.
At time zero it follows from the choice $M_n/d_n\le 2^{-n}$
that the integral converges absolutely. Let us see what becomes
of this estimate in a fixed time $T$. Our choice of $d_n$ gives
\[
 |U^{(n)}(t,x)-U^{(n-1)}(t,x)|
 \le 2^{-n}(1+\log(2+|x|))\qquad (t\le T_n).
\]
Summing first over the $n$ with $T_n\ge T$ and taking into
account the finitely many remaining solutions we get
\[
         |U^{(N)}(t,x)|\le C_T\log(2+|x|),\qquad
                  0\le t\le T,\quad N\ge1 .
\]
The same bound holds for $u$, proving \eqref{regularity}.
Summing in the same way with $H(|x|)$ in place of
$\log(2+|x|)$ gives the additional bound on $u$. The logarithmic bound prevents escape to infinity in either
time direction on $[0,T]$. Thus the finite sums and the limit
generate area-preserving diffeomorphisms, and particles starting
in a fixed ball stay in a common bounded set independently of $N$.

Let $y(t)$ start in the translated initial support of the $n$-th
pair and move with the full velocity $U^{(N)}$, $N\ge n$, or with
$u$. Then
\[
 |y(t)-d_ne_1|\le\rho_n+C_TT\log(2+2d_n)<d_n/2
\]
as long as $|y(t)|\le2d_n$ and $0\le t\le T$, if $n$ is large.
Thus the estimate holds up to time $T$, both for $u$ and for
any of the velocities $U^{(N)}$, $N\ge n$. In particular
$|x-y(t)|\ge d_n/4$ for $|x|\le d_n/4$. Fixing $x$ and taking
$j$ sufficiently large, we see that the contribution of the
pairs with $n\ge j$ to the integral of $|K(x-y)\omega(t,y)|$
is bounded by
\[
                    C\sum_{n\ge j}\frac{M_n}{d_n}\le C2^{-j},
\]
since the flow preserves area. This bound holds uniformly for
the finite sums as well. The first $j-1$ pairs stay in a fixed
ball up to time $T$, independently of $N$. Hence outside this
ball we have the same bound on the integral. Inside it we can
pass to the limit by local uniform convergence of the vorticities
and local integrability of $K$. This proves \eqref{euler}
with absolute convergence.

Finally we claim that
\[
             |\{x:\omega(t,x)>1/2\}|=+\infty,\qquad t\ge0 .
\]
It suffices by transport to consider $t=0$. Since $S=1$ in
$\calP$,
\[
 |\calP\cap\{Q_{\eta_n}\le1/2\}|
       \le 2\norm{Q_{\eta_n}-S}_{L^1(\Hp)}=o(1).
\]
On the rest of $\calP$ the marker vanishes.
Thus after dilation and translation the
$n$-th pair alone gives a set of area at least
$h_n^{-2}(|\calP|-o(1))$ on which $\omega(0)>1/2$.

This already gives infinite mass. To see that the energy is
also infinite, fix $t$ and choose $\rho>0$ so that
$\rho\norm{\nabla_x\omega(t)}_\infty\le1/4$. We can find infinitely
many disjoint disks $B_\rho(x_0)$ centered at points where
$\omega(t,x_0)>1/2$. In each such disk $\omega(t,x)\ge1/4$.
Testing $\operatorname{curl}u=\omega$ against
$(\rho^2-|x-x_0|^2)_+$ we get by integration by parts
\[
 \frac{\pi\rho^4}{8}
 \le\int_{B_\rho(x_0)}(\rho^2-|x-x_0|^2)\omega(t,x)\dd x
 \le (2\pi\rho^4)^{1/2}\norm{u(t)}_{L^2(B_\rho(x_0))}.
\]
Thus every disk contributes at least $\pi\rho^4/128$ to the
integral of $|u|^2$, which proves \eqref{massenergy}.
\end{proof}

If we stop after $n$ pairs the same estimate on the first $n$
curves gives $\norm{\nabla_x\omega(t)}_\infty\ge F(t)$ throughout
$[T_0,T_n]$ for a solution of finite energy with smooth initial
vorticity of compact support.

\appendix

\section{A criterion for exponential growth with one dipole}\label{sec:criterion}

In Proposition~\ref{amplification} we imposed a final
condition at $T_\eps$ to find a particle on the axis close to
the rear point of the dipole. If we leave $\eps$ fixed we can
in fact impose this condition at an arbitrarily large time $T$
and let $T\to\infty$. What happens then to the estimate for
$\pa_Y\omega$ along this particle?

Consider a small amount of vorticity, say of $L^1$ norm $\eps$ and
bounded by one. Its contribution to the velocity is at most
$C\sqrt\eps$. In estimating the derivative of the velocity we
get the same bound from the part at distance greater than
$\eps^{1/4}$ from the particle, since
$\eps/(\eps^{1/4})^2=\sqrt\eps$. For the part closer to the
particle we have to take into account on which side of it the
vorticity lies. Indeed the kernel which occurs in \eqref{axis}
is
\[
            \pa_{x_1}K_1(x,y)=\frac{xy}{\pi(x^2+y^2)^2}.
\]

Write $q(t)=(a(t)+X(t),0)$ for the particle in the original
coordinates. In the moving coordinates of
Proposition~\ref{terminal} let $Z(t)=(X(t),0)$,
$g=\hout+m_r$ and put
$r_\eps=\eps^{1/4}$. Pairing the points $(X(t)\pm x,y)$ and
using oddness in $y$, we are led to consider for $0<\rho\le r_\eps$
\begin{equation}\label{nearstrain}
 S_\rho[g](t)=\frac2\pi
 \int_{\substack{x>0,\ y>0\\x^2+y^2<\rho^2}}
 \frac{xy}{(x^2+y^2)^2}
 \bigl(g(t,X(t)+x,y)-g(t,X(t)-x,y)\bigr)\dd x\dd y .
\end{equation}
We can also keep just the terms of unfavorable sign before
taking the difference. More precisely, for
$e_\theta=(\cos\theta,\sin\theta)$ and $[s]_-=\max\{0,-s\}$ let
\[
 A_\rho(t)=\frac1\pi\int_0^\rho\int_0^\pi
 \bigl[\sin(2\theta)(f_r+m_r)(t,Z(t)+b e_\theta)\bigr]_-
 \dd\theta\,\frac{\dd b}b .
\]
For the particle in the next proposition, $g=f_r+m_r$ in
the ball in question. Both integrals are convergent for finite
$t$ since there the vorticity is smooth and zero on the axis.

\begin{proposition}\label{condition}
For the initial vorticity of Theorem~\ref{singlepair} we can choose
a particle $q(t)=(a(t)+X(t),0)$ with
\[
 |X(t)-x_r|\le C\sqrt{\eps}\quad(t\ge0),\qquad
 \pa_Y\omega(0,q(0))\ge\eps/2 .
\]
For all $t\ge0$ we have
\begin{equation}\label{balance}
 \left|
 \log\frac{\pa_Y\omega(t,q(t))}{\pa_Y\omega(0,q(0))}
 -\lambda_r t-\int_0^t S_{r_\eps}[g](s)\dd s
 \right|\le C_\eta\bigl(\sqrt\eps\,t+\eps\bigr)
\end{equation}
and consequently
\begin{equation}\label{criterion}
 \log\frac{\pa_Y\omega(t,q(t))}{\pa_Y\omega(0,q(0))}
 \ge (\lambda_r-C\sqrt\eps)t-C\eps-\int_0^t A_{r_\eps}(s)\dd s .
\end{equation}
In particular, if $\int_0^t A_{r_\eps}(s)\dd s\le\sigma t+C_0$
for all $t\ge0$, with $\sigma<\lambda_r-C\sqrt\eps$, then
$\pa_Y\omega(t,q(t))$ grows at least exponentially.
\end{proposition}

\begin{proof}
We use here the outer problem of Section~\ref{sec:alltime-gluing}.
The cutoff $\chiin$ vanishes near the axis.
Hence, differentiating $\Psi_{I_r}+\phiout$ in $Y$
in \eqref{alltimematch}, we have
\[
 V_1(t,X,0)=u_1[Q_{I_r}+\Cin](t,X,0)-a'(t)
                         +u_1[g+w](t,X,0).
\]
For the first two vorticities we can estimate the derivative
of the velocity as well. Indeed by \eqref{branch} and
Lemma~\ref{gluingoverlap} we have on the axis
\[
 \begin{aligned}
 \norm{u_1[Q_{I_r}-Q]}_{C^1}&\le C\norm{Q_{I_r}-Q}_1\le C|I_r-I_*|,\\
 \norm{u_1[\Cin]}_{C^1}
   &\le C\sqrt{\calD_{I_r}(f_r)} .
 \end{aligned}
\]
Here we used that the supports of the waves stay a fixed distance
from the axis. The right hand sides are $O(\eps)$ and
$O(\sqrt\eps)$ respectively by \eqref{headbounds}.
Besides, by \eqref{gluingleak} and Proposition~\ref{head}
\[
 \norm{g}_1+\norm{w}_1\le C\calD_{I_r}(f_r)+\norm{m_r}_1+\norm{w}_1\le C\eps,
 \qquad \norm{u[g+w]}_\infty\le C\sqrt\eps ,
\]
where the last estimate follows from Lemma~\ref{reflected}.

Recalling also the bound on $a'-W$, we obtain for small $d>0$
\[
   \pm V_1(t,x_r\pm d,0)\ge\lambda_r d-C(d^2+\sqrt\eps).
\]
Fix $d=C_1\sqrt\eps$ with $C_1>2C/\lambda_r$. Both velocities
point outwards for all $t\ge0$ if $\eps$ is small enough.
Consequently the solution of $\dot X=V_1(t,X,0)$ with
$X(T)=x_r$ stays in $[x_r-d,x_r+d]$ for $0\le t\le T$.
Passing to a subsequence of the initial points as $T\to\infty$
we obtain by continuous dependence the required trajectory.
At $t=0$ we have $\pa_Y\omega(0,q(0))=\eps M_Y(X(0),0)
=\eps(1+O(d))$.

Differentiating our expression for $V_1$ in $X$ at $Z(t)$
we have, by the two $C^1$ estimates and the choice of $d$,
\[
 \pa_X V_1(t,Z(t))=\lambda_r+\pa_Xu_1[g+w](t,Z(t))
                                      +O(\sqrt\eps).
\]
Besides, $\int_0^\infty|\pa_X u_1[w](s,Z(s))|\dd s\le C\eps$
by \eqref{wakestrain}, since $Z(s)$ stays in a compact
set to the right of the section. Inserting in \eqref{axis}
we are left with the integral of $\pa_Xu_1[g]$ along the
trajectory. Its part outside $B_{r_\eps}(Z(s))$ is bounded at
each $s$ by $C\eps/r_\eps^2=C\sqrt\eps$. For small $\eps$ the ball lies to the right of the section
and in a fixed strip about the axis where $\vartheta$ and
$Q_{I_r}$ vanish, uniformly for $I_r$ near $I_*$. Thus in the
ball $g=f_r+m_r$ is the full smooth vorticity. By oddness it
vanishes on the axis, so the differentiated kernel times $g$ is
locally integrable at every finite time. Pairing the two sides
of the particle gives $S_{r_\eps}[g](s)$ by \eqref{nearstrain}.
Hence, in polar
coordinates, for $\rho=r_\eps$,
\[
 S_\rho[g](s)=\frac1\pi\int_0^\rho\int_0^\pi
       \sin(2\theta)g(s,Z(s)+b e_\theta)\dd\theta\,\frac{\dd b}{b}
 \ge-A_\rho(s).
\]
This proves both assertions.
\end{proof}

Each annulus $b_0<b<2b_0\le r_\eps$ in the above integral has
the same weight $\int_{b_0}^{2b_0}\dd b/b=\log 2$. On each
circle, however, the part of $g$ even with respect to the
vertical line through $Z(t)$ contributes zero to $S_{r_\eps}[g]$.
In passing to $A_{r_\eps}$ we lose this cancellation. Keeping
the difference in \eqref{nearstrain}, we see from
\eqref{balance} that it would suffice for
exponential growth to have
\[
 \liminf_{t\to\infty}\frac1t\int_0^t S_{r_\eps}[g](s)\dd s
 >-\lambda_r+C_\eta\sqrt\eps .
\]
We do not know whether this inequality holds for the single
dipole of Theorem~\ref{singlepair}.

\section*{Acknowledgements}

The authors developed the present approach based on their previous
work on the nondegeneracy of the Sadovskii dipole and the construction
of colliding vortex rings. We used ChatGPT (OpenAI) extensively to
explore and develop intermediate arguments, work out estimates,
examine the proofs and draft and revise the manuscript. The authors
take full responsibility for the mathematical results, their proofs
and the final text.


\begin{thebibliography}{99}
\setlength{\itemsep}{3pt plus 0.5pt minus 0.5pt}
\bibitem{AC}
K. Abe and K. Choi,
\emph{Stability of Lamb dipoles},
Arch. Ration. Mech. Anal. \textbf{244} (2022), 877--917.
\href{https://doi.org/10.1007/s00205-022-01782-4}{doi:10.1007/s00205-022-01782-4}.

\bibitem{ACJSW}
K. Abe, K. Choi, I.-J. Jeong, Y.-J. Sim and K. Woo,
\emph{Existence and stability of Sadovskii vortices: from patch to smooth vortices},
\href{https://arxiv.org/abs/2507.00910v3}{arXiv:2507.00910v3} (2026).

\bibitem{Arnold}
V. I. Arnol'd,
\emph{An a priori estimate in the theory of hydrodynamic stability},
Amer. Math. Soc. Transl. (2) \textbf{79} (1969), 267--269.

\bibitem{BC}
H. Bahouri and J.-Y. Chemin,
\emph{\'Equations de transport relatives \`a des champs de vecteurs non-lipschitziens et m\'ecanique des fluides},
Arch. Rational Mech. Anal. \textbf{127} (1994), 159--181.

\bibitem{Burton}
G. R. Burton,
\emph{Compactness and stability for planar vortex-pairs with prescribed impulse},
J. Differential Equations \textbf{270} (2021), 547--572.
\href{https://doi.org/10.1016/j.jde.2020.08.009}{doi:10.1016/j.jde.2020.08.009}.

\bibitem{CZ}
X. Chen and Z. Zhang,
\emph{Double exponential growth for the Euler equation on the whole plane},
\href{https://arxiv.org/abs/2611.11705}{arXiv:2611.11705} (2026).

\bibitem{CJ}
K. Choi and I.-J. Jeong,
\href{https://doi.org/10.1016/j.nonrwa.2021.103470}{\emph{Infinite growth in vorticity gradient of compactly supported planar vorticity near Lamb dipole}},
Nonlinear Anal. Real World Appl. \textbf{65} (2022), 103470.

\bibitem{CJS}
K. Choi, I.-J. Jeong and Y.-J. Sim,
\emph{On existence of Sadovskii vortex patch: a touching pair of symmetric counter-rotating uniform vortices},
Ann. PDE \textbf{11} (2025), Article 18.
\href{https://doi.org/10.1007/s40818-025-00212-4}{doi:10.1007/s40818-025-00212-4}.

\bibitem{DDMW}
J. D\'avila, M. del Pino, M. Musso and J. Wei,
\emph{Gluing methods for vortex dynamics in Euler flows},
Arch. Ration. Mech. Anal. \textbf{235} (2020), 1467--1530.
\href{https://doi.org/10.1007/s00205-019-01448-8}{doi:10.1007/s00205-019-01448-8}.

\bibitem{DDMP}
J. D\'avila, M. del Pino, M. Musso and S. Parmeshwar,
\emph{Global in time vortex configurations for the \(2D\) Euler equations},
J. Eur. Math. Soc. (2026), published online.
\href{https://doi.org/10.4171/jems/1776}{doi:10.4171/jems/1776}.

\bibitem{DMW}
M. del Pino, M. Musso and J. Wei,
\emph{Nondegeneracy of the Sadovskii vortex},
\href{https://arxiv.org/abs/2609.13362}{arXiv:2609.13362} (2026), revised version.

\bibitem{DJMW}
M. del Pino, R. Juneman, M. Musso and J. Wei,
\emph{Colliding Euler vortex rings and optimal vorticity growth},
Preprint, \href{https://arxiv.org/abs/2612.10609v1}{arXiv:2612.10609v1} (2026).

\bibitem{Denisov09}
S. A. Denisov,
\emph{Infinite superlinear growth of the gradient for the two-dimensional Euler equation},
Discrete Contin. Dyn. Syst. \textbf{23} (2009), 755--764.
\href{https://doi.org/10.3934/dcds.2009.23.755}{doi:10.3934/dcds.2009.23.755}.

\bibitem{Denisov15}
S. A. Denisov,
\emph{Double exponential growth of the vorticity gradient for the two-dimensional Euler equation},
Proc. Amer. Math. Soc. \textbf{143} (2015), 1199--1210.
\href{https://doi.org/10.1090/S0002-9939-2014-12286-6}{doi:10.1090/S0002-9939-2014-12286-6}.

\bibitem{HT}
D. Huang and J. Tong,
\emph{Steady contiguous vortex-patch dipole solutions of the 2D incompressible Euler equation},
Arch. Ration. Mech. Anal. \textbf{249} (2025), Article 46.
\href{https://doi.org/10.1007/s00205-025-02113-z}{doi:10.1007/s00205-025-02113-z}.

\bibitem{HTvar}
D. Huang and J. Tong,
\emph{A new variational approach to the Sadovskii vortices},
\href{https://arxiv.org/abs/2612.16441}{arXiv:2612.16441} (2026).

\bibitem{JYZ}
I.-J. Jeong, Y. Yao and T. Zhou,
\emph{Superlinear gradient growth for 2D Euler equation without boundary},
\href{https://arxiv.org/abs/2507.15739}{arXiv:2507.15739} (2025).

\bibitem{KS}
A. Kiselev and V. \v{S}ver\'ak,
\emph{Small scale creation for solutions of the incompressible two-dimensional Euler equation},
Ann. of Math. (2) \textbf{180} (2014), 1205--1220.
\href{https://doi.org/10.4007/annals.2014.180.3.9}{doi:10.4007/annals.2014.180.3.9}.

\bibitem{MB}
A. J. Majda and A. L. Bertozzi,
\emph{Vorticity and Incompressible Flow},
Cambridge Texts Appl. Math. \textbf{27}, Cambridge University Press, Cambridge, 2002.

\bibitem{Norbury}
J. Norbury,
\emph{Steady planar vortex pairs in an ideal fluid},
Comm. Pure Appl. Math. \textbf{28} (1975), 679--700.
\href{https://doi.org/10.1002/cpa.3160280602}{doi:10.1002/cpa.3160280602}.

\bibitem{Sadovskii}
V. S. Sadovskii,
\emph{Vortex regions in a potential stream with a jump of Bernoulli's constant at the boundary},
J. Appl. Math. Mech. \textbf{35} (1971), 729--735.
\href{https://doi.org/10.1016/0021-8928(71)90070-0}{doi:10.1016/0021-8928(71)90070-0}.

\bibitem{ST}
P. G. Saffman and S. Tanveer,
\emph{The touching pair of equal and opposite uniform vortices},
Phys. Fluids \textbf{25} (1982), 1929--1930.
\href{https://doi.org/10.1063/1.863679}{doi:10.1063/1.863679}.

\bibitem{ZTorus}
A. Zlato\v{s},
\emph{Exponential growth of the vorticity gradient for the Euler equation on the torus},
Adv. Math. \textbf{268} (2015), 396--403.
\href{https://doi.org/10.1016/j.aim.2014.08.012}{doi:10.1016/j.aim.2014.08.012}.

\bibitem{ZHalf}
A. Zlato\v{s},
\emph{Maximal double-exponential growth for the Euler equation on the half-plane},
Invent. Math. \textbf{243} (2026), 117--126.
\href{https://doi.org/10.1007/s00222-025-01374-5}{doi:10.1007/s00222-025-01374-5}.
\end{thebibliography}
\end{document}